\documentclass[12pt]{amsart}
\usepackage[T1]{fontenc}
\usepackage{lmodern}
\usepackage{amssymb,mathtools}
\usepackage{array,booktabs}
\usepackage{tikz}
\usepackage{microtype}
\usepackage[unicode,hidelinks,bookmarksnumbered,bookmarksdepth=2,pdfdisplaydoctitle]{hyperref}
\hypersetup{
  pdftitle={Jantzen filtrations and local Lefschetz theory for quantum loop algebras},
  pdfauthor={Haibo Chen, Yucai Su, Ying Xu},
  pdfsubject={Jantzen filtrations and graded multiplicities in standard modules},
  pdfkeywords={Quantum loop algebras, Jantzen filtration, shuffle algebra,local hard Lefschetz theorem, vanishing cycles, geometric representation theory, refined characters}
}

\newtheorem{theorem}{Theorem}[section]
\newtheorem{introthm}{Theorem}

\newtheorem{mainthm}[theorem]{Main Theorem}
\newtheorem{proposition}[theorem]{Proposition}
\newtheorem{lemma}[theorem]{Lemma}
\newtheorem{corollary}[theorem]{Corollary}
\theoremstyle{definition}
\newtheorem{definition}[theorem]{Definition}
\newtheorem{example}[theorem]{Example}
\theoremstyle{remark}
\newtheorem{remark}[theorem]{Remark}
\numberwithin{equation}{section}

\newcommand{\Fil}{\mathcal F}
\newcommand{\C}{\mathbb C}
\newcommand{\N}{\mathbb N}
\newcommand{\Z}{\mathbb Z}
\newcommand{\Q}{\mathbb Q}
\newcommand{\G}{\mathbb G_m}
\newcommand{\U}{U_q(L\mathfrak g)}
\newcommand{\cK}{\mathcal K}
\newcommand{\cA}{\mathcal A}
\newcommand{\cL}{\mathcal L}
\newcommand{\fS}{\mathfrak S}
\newcommand{\vphi}{\widetilde\psi}
\newcommand{\one}{\mathbf 1}
\newcommand{\pH}{{}^{\mathrm p}\!H}
\newcommand{\pr}{\operatorname{pr}}
\newcommand{\Gr}{\operatorname{Gr}}
\newcommand{\BM}{\mathrm{BM}}
\newcommand{\supp}{\operatorname{supp}}
\newcommand{\im}{\operatorname{im}}
\newcommand{\coker}{\operatorname{coker}}
\newcommand{\crit}{\operatorname{Crit}}
\newcommand{\End}{\operatorname{End}}
\newcommand{\Ext}{\operatorname{Ext}}
\newcommand{\Hom}{\operatorname{Hom}}
\newcommand{\tr}{\operatorname{tr}}
\newcommand{\Sym}{\operatorname{Sym}}
\newcommand{\GL}{\operatorname{GL}}
\newcommand{\IC}{\mathrm{IC}}
\newcommand{\rad}{\operatorname{rad}}
\newcommand{\gr}{\operatorname{gr}}
\newcommand{\wt}{\operatorname{wt}}
\newcommand{\rk}{\operatorname{rk}}
\newcommand{\diag}{\operatorname{diag}}
\newcommand{\vb}{\boldsymbol v}
\newcommand{\ub}{\boldsymbol u}
\newcommand{\eps}{\varepsilon}
\newcommand{\negut}{Negu\c{t}}

\allowdisplaybreaks[2]
\begin{document}

\title[Jantzen filtrations and local Lefschetz theory]
  {Jantzen filtrations and local Lefschetz theory for quantum loop algebras}

\author[H. Chen]{Haibo Chen}
\address[H. Chen]{School of Science, Jimei University,
  Xiamen, Fujian, China}
\email{\href{mailto:hypo1025@jmu.edu.cn}{hypo1025@jmu.edu.cn}}

\author[Y. Su]{Yucai Su}
\address[Y. Su]{School of Science, Jimei University,
  Xiamen, Fujian, China}
\email{\href{mailto:yucaisu@jmu.edu.cn}{yucaisu@jmu.edu.cn}}

\author[Y. Xu]{Ying Xu}
\address[Y. Xu]{School of Mathematics, Hefei University of Technology,
  Hefei, Anhui, China}
\email{\href{mailto:xuying@hfut.edu.cn}{xuying@hfut.edu.cn}}

\thanks{This work was supported by the National Natural Science Foundation
of China (Grant Nos.~12671036 and~12171132).}
\date{}

\begin{abstract}
\phantomsection
\addcontentsline{toc}{section}{\protect\tocsection{}{}{Abstract}}%
We give a geometric realization of the Jantzen filtration on standard
modules over quantum loop algebras of arbitrary finite type.
The quantum parameter $q$ may be any complex number of infinite
multiplicative order. For pairwise
distinct deformation slopes, we identify the integral shuffle lattice
with the equivariant costalk cohomology of vanishing cycles on quiver
moduli spaces. Under this identification the residue form, viewed as
a map to the dual lattice, becomes the natural map from the costalk
to the stalk. For generic slopes, the correspondence action and local
hard Lefschetz theorem give semisimple Jantzen layers and determine
the graded multiplicities of their simple constituents.

We compute the maximal order of a representative of each prescribed class in a
quotient of a layer. This proves Negu\c{t}'s composition-series and
purity conjectures and identifies the intrinsic shuffle characters
with the canonical refined characters. For distinct slopes we
characterize purity by a finite set of local Lefschetz conditions.
In type $A_1$ we exhibit irreducible hypersurfaces of arbitrarily
large degree on which both purity and semisimplicity fail.
\end{abstract}
\maketitle
\makeatletter
\@setabstract
\makeatother
\setcounter{tocdepth}{1}
\tableofcontents

\section{Introduction and main results}\label{sec:main}

\subsection{A geometric question about standard modules}
Let $M$ be a standard module over a quantum loop algebra. A
deformation of its fundamental factors gives a contravariant form
over $\C[[t]]$. The powers of $t$ dividing the values of this form
define a Jantzen filtration on $M$. Which geometric map records
these powers, and how does the filtration change as the direction
of deformation varies?

We answer the first question by identifying the map to the dual
lattice defined by the shuffle residue form with a map from
cohomology with supports to ordinary cohomology. The coefficients
are vanishing cycles of a potential on a space of cyclic quiver
representations. The comparison holds over the deformation ring
for every choice of pairwise distinct slopes, including directions
where the Jantzen layers cease to be semisimple. It provides a
single geometric description of both the generic layers and their
degenerations (Theorem~\ref{intA}).

For Verma modules in a regular integral block of category~$\mathcal O$,
Kazhdan--Lusztig polynomials encode the multiplicities in the
Jantzen layers after a change of degree determined by the two
highest weights~\cite{BeBe,Jantzen,KL}.

For quantum loop algebras the $q$-character of Frenkel and
Reshetikhin \cite{FR} records the dimensions of generalized
eigenspaces of the Cartan currents. Nakajima \cite{NakQ,Nak} and
Hernandez \cite{Hernandez} introduced refinements of these characters.
We use $v$ for the refining variable and reserve $t$ for the
deformation parameter. In the shuffle construction of \negut{}
\cite{N}, the $v$-degree is determined by the order of vanishing of
a polynomial. The Jantzen index measures divisibility of all its
pairings. Relating these two integers is the main
representation-theoretic problem.

Consider, for example, two copies of a simple module in the same
layer. A highest vector in a diagonal copy is a linear combination
of two highest vectors. Their lowest Taylor terms may cancel, and
passing to a quotient permits further changes of representative.
A multiplicity formula by itself cannot determine the largest
order attainable in a given coset. We show that, for generic
directions, the entire multiplicity space lies in a single degree.
This gives the exact maximum for every prescribed class and leads
to the composition series sought in \cite[Conj.~1.9]{N}.

\subsection{Two filtrations in the shuffle realization}
Let $\mathfrak g$ be a complex simple Lie algebra of finite type and
$q\in\C^\times$ of infinite multiplicative order. We work with
finite-dimensional type~$1$ modules over $\U$. Order the factors of
a dominant $\ell$-weight and deform them by
\[
 \psi=\prod_{s=1}^N Y_{i_s,c_s},\qquad
 \vphi=\prod_{s=1}^N Y_{i_s,c_s(1+\lambda_s t)},\qquad
 c_s/c_j\notin q^{\Z_{>0}}\quad(s<j).
\]
Thus the exponents increase weakly within each $q^\Z$-orbit.
We write $S=\C[t]$, $R=\C[[t]]$ and $K=\C((t))$. The shuffle
lattice $M_R$ with residue pairing $B_R$ specializes to a standard
module $M=M_R/tM_R$. Write $\bar G$ for the class of $G\in M_R$.
The first filtration and its layers are
\[
 W_k=\{\bar G:G\in M_R,\ B_R(G,M_R)\subseteq t^kR\},
 \qquad Q_k=W_k/W_{k+1}.
\]
This definition allows the lift of $\bar G$ to vary.

A content $y$ is a multiset of coloured spectral parameters.
The corresponding generalized eigenspace $M_y$ has $\ell$-weight
$\psi B(y)$, where $B(y)$ is the product of the inverse simple
$\ell$-roots indexed by $y$. Write $M_y^{\ge d}$ for the classes
admitting a shuffle representative of order at least $d$ at
$(y,0)$ in the slot variables and $t$. We normalize this second
filtration by assigning to order $d$ the degree
$h=2d-\tau(\psi)_y$ of \eqref{taudef}. For a submodule
$W_{k+1}\subseteq P\subseteq W_k$, let $\pi_P:W_k\to W_k/P$.
For $0\ne\xi\in(W_k/P)_y$ put
\[
 d_P(\xi)=\max\{d:\xi\in\pi_P(W_k\cap M_y^{\ge d})\}.
\]
Here the class $\xi$ stays fixed. We can change its lift in $W_k$
only by an element of $P$.

In \cite[Conj.~1.9]{N}, for each $k>0$ one seeks a composition series
$W_{k+1}=V_0\subset\cdots\subset V_m=W_k$. At each step one
maximizes the size of the content of a generator of a simple
submodule in $W_k/V_{j-1}$ and then the order in its coset.
The required normalized order is $k$. Equations~(28)--(29) of
\cite{N} refer to generators, whereas the comparison with the
intrinsic filtration in \cite[Claim~6.17]{N} uses a highest vector.
We treat both choices.

Give a normalized degree $h$ the weight $v^{-h}$. Let $S_\eta(v)$
be the resulting shuffle character of $L(\eta)$ with its own
filtration, and $S_{Q_k}(v)$ that of a layer with the induced
filtration. Write $\eta\le\psi$ if $\eta=\psi B(y)$ for some $y$.
The transition coefficients are defined by
\begin{equation}\label{introtransition}
 \sum_{k\ge0}r^k S_{Q_k}(v)
 = S_\psi(v)+\sum_{\eta<\psi}P_{\vphi,\eta}(v,r)S_\eta(v),
\end{equation}
where the sum runs over dominant $\ell$-weights.
The symmetry $P(v^{-1},r)=P(v,rv^2)$ of \cite[Thm.~1.7]{N} allows,
for example, $r^2(v^{-1}+v^{-3})$. Purity, as formulated in
\cite[(26)]{N}, requires every lower coefficient to be a polynomial
in $rv^{-1}$. We will see the displayed two-term polynomial at a
special direction.

\subsection{The integral comparison}
Assume the slopes are pairwise distinct. For a content of dimension
vector $\nu$, additive coordinates at its spectral points give the
graded free $S$-module $\cA_\nu$ and its residue form $B_\nu$
(Lemma~\ref{compare}). Its completion
$\widehat{\cA}_\nu=\cA_\nu\otimes_S R$ identifies with the
corresponding summand of $M_R$. Write $B^{\rm mult}$ for the
original form on this summand. For either base ring let $L^\vee$
denote the linear dual over that ring and put $B^\sharp(G)=B(G,-)$.

On the geometric side, $\pi_\nu:Y_\nu\to X_0$ is the projective
map from the smooth moduli space of cyclic representations to
the space of invariants. The potential is $F\pi_\nu$.
Write $D_\nu$ for the dimension in \eqref{tau}, taking the
complex to be zero if $Y_\nu$ is empty. For $i:\{0\}\hookrightarrow X_0$ put
\[
 \mathcal D_\nu=\Phi_F R\pi_{\nu *}\C_{Y_\nu}[D_\nu],
 \qquad \Phi_F=\phi_F[-1].
\]
The torus $T$ scaling the framing lines has equivariant parameters
$z_s^0$. Under $z_s^0\mapsto\lambda_s t$ the natural map
$i^!\mathcal D_\nu\to i^*\mathcal D_\nu$ induces
\[
 J_\nu^{\rm loc}:\mathsf H_{\nu,!}\longrightarrow\mathsf H_{\nu,*},
 \qquad
 \mathsf H_{\nu,\diamond}
 =H_T^\bullet(i^\diamond\mathcal D_\nu)
        \otimes_{H_T^\bullet(\mathrm{pt})} S
 \quad(\diamond\in\{!,*\}).
\]
We use the same symbols for the maps after extension to $R$.

\begin{introthm}[Integral realization]\label{intA}
For every finite Dynkin type and every tuple of pairwise distinct
slopes there are graded $S$-isomorphisms
\[
 \iota_\nu:\cA_\nu\xrightarrow{\sim}\mathsf H_{\nu,!},
 \qquad
 \vartheta_\nu:\mathsf H_{\nu,*}\xrightarrow{\sim}\cA_\nu^\vee
\]
such that
\[
 B_\nu^\sharp=\vartheta_\nu J_\nu^{\rm loc}\iota_\nu,
 \qquad
 (B^{\rm mult})^\sharp
 =\mathsf u_\nu^\vee\vartheta_\nu J_\nu^{\rm loc}\iota_\nu .
\]
Here $\iota_\nu$ is given by normalized flags and $\mathsf u_\nu^\vee$
is precomposition with multiplication by the unit in \eqref{unitform}.
For $H=\mathsf H_{\nu,*}\otimes_S R$ and every
$G\in\widehat{\cA}_\nu$ one has
\[
 B^{\rm mult}(G,\widehat{\cA}_\nu)
  =B_\nu(G,\widehat{\cA}_\nu)
  =\{\ell(J_\nu^{\rm loc}\iota_\nu G):\ell\in H^\vee\}.
\]
The divisibility filtration of $J_\nu^{\rm loc}$ gives the Jantzen
filtration. On the special fibre cohomological degree gives the
normalized order filtration.
\end{introthm}

Theorem~\ref{integral} proves the comparison using
Lemma~\ref{compare} and Theorem~\ref{flags}. In particular, the two
maps have isomorphic cokernels after completion and the same ideals
of minors of every size. The geometric map recovers the position
of each filtered subspace inside $M$, since the equality of ideals
holds with the first argument fixed.

There is also a numerical consequence valid at every distinct
tuple. Write $(W_j)_\nu$ for the part of $W_j$ of content $\nu$.
For $b\ge1$ one has
\[
 \dim_\C\coker\bigl(J_\nu^{\rm loc}\bmod t^b\bigr)
       =\sum_{j=1}^b\dim_\C(W_j)_\nu .
\]
Indeed, a Smith block $t^e$ contributes $\min(e,b)$ on the left
and one to each summand with $1\le j\le\min(e,b)$ on the right.
This computation requires neither the Lefschetz property nor
semisimplicity. In Section~\ref{sec:examples} the total valuation
of a determinant stays constant while these truncated dimensions
change.

\subsection{The layers, their characters and the exceptional locus}
For the next three theorems let $\Omega_\psi$ be the nonvanishing
set of the finite product of determinants in \eqref{eq:detopen}.
It contains $(A n_s+B)_s$ for all integers $n_1<\cdots<n_N$,
$A\in\C^\times$ and $B\in\C$. Thus it gives an explicit meaning
to the genericity assumption in \cite[\S6.1, before (179)]{N}.

\begin{introthm}\label{intB}
For $\lambda\in\Omega_\psi$, there are pairwise nonisomorphic
simple modules $V_a=\bigoplus_{\nu,s}V_{\nu,a,s}$ and graded
multiplicity spaces $U_{a,k}$ such that
\[
 \begin{aligned}
 Q_k&=\bigoplus_a V_a\otimes U_{a,k},\qquad \deg U_{a,k}=k,\\
 \im(\U\to\End_\C Q_k)
   &=\bigoplus_{a:\,U_{a,k}\ne0}\End_\C(V_a)\otimes\one_{U_{a,k}} .
 \end{aligned}
\]
The grading satisfies $\dim V_{\nu,a,s}=\dim V_{\nu,a,-s}$.
Every layer is semisimple and every intermediate submodule is graded. Under the vacuum-preserving identification of the standard
modules, the submodules $W_k$ are independent of the direction
in $\Omega_\psi$.
\end{introthm}

In fact, choosing a submodule of $Q_k$ amounts to choosing one
subspace in each $U_{a,k}$. For prescribed multiplicities these
choices form a product of Grassmannians
(Theorem~\ref{fullimage}, Proposition~\ref{submodulevariety}
and Corollary~\ref{independence}).

\begin{introthm}\label{intC}
Suppose $\lambda\in\Omega_\psi$ and $W_{k+1}\subseteq P\subseteq W_k$.
For every prescribed nonzero class $\xi=\sum_h\xi_h\in(W_k/P)_y$,
\[
  2d_P(\xi)-\tau(\psi)_y=\min\{h:\xi_h\ne0\}.
\]
For a highest $\ell$-weight vector this number is $k$. For $k>0$
the composition series of \cite[Conj.~1.9]{N} exists with either
choice of generators described above.
\end{introthm}

The formula includes attainment of the maximum. The passage from a
homogeneous class to a representative of the required order is
proved in Lemma~\ref{anyprefix}. The extremal weight argument is
given in Main Theorem~\ref{main}.

\begin{introthm}\label{intD}
For $\lambda\in\Omega_\psi$ one has
\[
 \begin{aligned}
 S_{Q_k}(v)&=v^{-k}\sum_{\eta\le\psi}[Q_k:L(\eta)]S_\eta(v),\\
 P_{\vphi,\eta}(v,r)&=\sum_{k>0}[Q_k:L(\eta)](rv^{-1})^k
                                   \qquad(\eta<\psi).
 \end{aligned}
\]
For every dominant $\psi$ the intrinsic shuffle character is the
canonical refined character $\chi_{q,v}(L(\psi))$. Its specialization
at $v=1$ is $\chi_q(L(\psi))$.
\end{introthm}

Theorems~\ref{charactermain} and~\ref{canonical} give these
statements. The last two identities are \cite[(12)]{N} and the
specialization conjecture of Hernandez, recorded in
\cite[Conj.~1.2]{N}. They involve no auxiliary direction.

Theorem~\ref{intD} raises a converse question. If a direction
gives pure transition coefficients, must its local maps satisfy
the Lefschetz isomorphisms? The answer is affirmative for every
tuple of pairwise distinct slopes.

\begin{samepage}
\begin{introthm}\label{intE}
On the distinct-slope locus the following conditions are equivalent.
\begin{enumerate}
\item all lower coefficients in \eqref{introtransition} are pure,
\item all unshifted local maps satisfy hard Lefschetz in \eqref{hl},
\item $\mathfrak D_\psi(\lambda)\ne0$.
\end{enumerate}
In type $A_1$, for $\psi=Y_{1,1}^{n}Y_{1,q^2}^{m}$ with $n,m\ge1$,
these are also equivalent to semisimplicity of every layer. For
$n=2$ and $m\ge2$ the exceptional locus is cut out by
\[
 D_m=\frac{\prod_{j=1}^m(a-c_j)-\prod_{j=1}^m(b-c_j)}{a-b}=0,
\]
where $a,b$ are the first two slopes and $c_1,\ldots,c_m$ the
others. Its closure is an irreducible hypersurface of degree
$m-1$. At each point of this hypersurface with distinct slopes,
$Q_m$ is nonsemisimple and, for $\eta=Y_{1,1}Y_{1,q^2}^{m-1}$,
\[
 P_{\vphi,\eta}(v,r)=r^m\bigl(v^{-(m-1)}+v^{-(m+1)}\bigr).
\]
\end{introthm}

\end{samepage}
The general equivalence uses no semisimplicity hypothesis. We keep
the unshifted costalk degree as a second index on $Q_k$. Positivity
then detects every off-diagonal term in the transition matrix
(Theorem~\ref{puritycriterion}). The additional equivalence in
rank one and the formula on the hypersurface are proved in
Theorems~\ref{twostring} and~\ref{ranktwo}.

\subsection{Geometry over the deformation ring}
The spectral quiver has one vertex for each colour and spectral
index. Its arrows record the linear factors in a local shuffle
product. For a cyclic framed representation of this quiver, a
word specifies an ordered flag of one-dimensional kernels. A
polynomial decorating the word becomes a polynomial in the Chern
classes of the flag lines. Composing a flag with a returning flag
gives a scalar endomorphism of the vacuum, and the projective
bundle formula computes this scalar as a residue.

Root lengths enter both the potential and the support estimate.
Consider an edge with short end $i$, long end $j$ and normalized
symmetrizers $(d_i,d_j)=(1,r)$. Here $r=2$ in types $B,C,F_4$
and $r=3$ in type $G_2$. Write $X_{ij}$ for the arrow from $j$
to $i$ and $\theta_i$ for the vertical arrow of colour $i$.
Each crossing raises the spectral index by $r$, whereas a vertical
step lowers it by $2$ at $i$ and $2r$ at $j$. Thus the two cycles
in the edge term of the potential close with different numbers
of vertical steps. Up to an overall sign this term is
\[
 \tr(\theta_i^r X_{ij}X_{ji})-\tr(\theta_j X_{ji}X_{ij}).
\]
Differentiation gives $\theta_i^r X_{ij}=X_{ij}\theta_j$.
Cyclicity and the framing equations then imply
$\theta_i^r=\theta_j=0$ on the critical locus. Consequently
a nonzero path from a long vertex through short vertices and
back to a long vertex gains at least $2r-2(r-1)=2$ in spectral
index. This is the estimate behind contraction on the support
(Lemma~\ref{support} and Example~\ref{doubletriple}).
The same closed paths reappear in the computation of the ambient
images of correspondences in Proposition~\ref{unframed}.

Two integral issues intervene. First, the passage to additive
coordinates changes the two forms by multiplication by a symmetric
unit. Self-adjointness moves that unit to the variable over which
we take all tests. Second, even a full-rank collection of flags
could span a proper sublattice. For instance, on $K$ with pairing
$xy$, the lattices $R$ and $tR$ have Gram matrices $(1)$ and
$(t^2)$ in their respective bases. We compare the degrees of a
family of independent flags with the degrees obtained by
hyperbolic localization. The comparison gives a determinant of
degree zero over $S$. This is where the equality of lattices in
Theorem~\ref{intA} enters.

\subsection{Two Lefschetz symmetries}
Let $\pi_\nu:Y_\nu\to X_0$ be the projective map from the smooth
cyclic moduli space, and write $f_\nu=F\pi_\nu$ for the potential.
We split $\cK_\nu=R\pi_{\nu *}\C_{Y_\nu}[\dim Y_\nu]$ before
taking normalized vanishing cycles $\Phi_F=\phi_F[-1]$.
If $\mathcal I_a$ is a simple perverse summand, set
$\mathcal P_a=\Phi_F\mathcal I_a$ and let $i$ be the origin.
The two gradings are visible in the formulas
\[
 \cK_\nu\simeq\bigoplus_{a,s}\mathcal I_a[-s]\otimes V_{\nu,a,s},
 \qquad U_{a,k}=H^k(i^!\mathcal P_a).
\]
Relative hard Lefschetz pairs $s$ with $-s$. Local hard Lefschetz
concerns the cokernel $C_a$ of the map from the equivariant
costalk of $\mathcal P_a$ to its stalk along a deformation line.
The hard Lefschetz isomorphisms centred at $-1$ force each elementary divisor $t^k$ to
have a source generator of degree $k$. The total degree on the
layer is therefore $s+k$. On a one-dimensional extremal weight
space the first symmetry forces $s=0$.

The support of the vanishing cycles lies in a contracting
subspace. Restricting the potential there at the outset can lose
the variation in the transverse directions. For instance, $xy$
restricts to zero on the $x$-axis, whereas its vanishing cycles
on the plane are supported at the origin. We descend the function
and the complex together before applying hard Lefschetz. The
Hodge-theoretic input in this argument is independent of the
purity of the character coefficients.

\subsection{Exceptional directions}
For two factors every pair of distinct slopes works
(Corollary~\ref{two-slopes}). Already for
$\psi=Y_{1,1}^2Y_{1,q^2}^2$, however, there are distinct slopes
for which purity fails. Set $\eta=Y_{1,1}Y_{1,q^2}$.
The one-slot sector at $q$ gives
\[
\begin{array}{c|c|c}
 \text{Condition}&\text{Smith exponents}&P_{\vphi,\eta}(v,r)\\
 \hline
 a+b\ne c_1+c_2 &(1,3)&rv^{-1}+r^3v^{-3}\\
 a+b=c_1+c_2 &(2,2)&r^2(v^{-1}+v^{-3}).
\end{array}
\]
The valuation of the determinant is four in both cases, whereas
the dimension of the cokernel modulo $t^2$ increases from three
to four. On the hyperplane a Cartan operator acts nilpotently
and nontrivially on a two-dimensional subspace killed by every
raising operator. Its image lies in the radical of $Q_2$
(Example~\ref{hyperplane}).

For $Y_{1,1}^nY_{1,q^2}^m$ all local tests reduce to leading
minors of a single matrix of size $\min(n,m)$. The other local maps
are represented, up to sign, by its exterior powers on small resolutions of
determinantal varieties (Theorem~\ref{twostring}).
Corollary~\ref{realseparated} treats separated real slopes.
Keeping $n=2$ and varying $m$ gives the irreducible hypersurfaces
of unbounded degree in Theorem~\ref{ranktwo} and
Corollary~\ref{nonlinear}.

\subsection{Relation to previous work and new geometric ingredients}
\label{sec:related}

\noindent\emph{Fujita--Hernandez and the local map.}
Fujita and Hernandez \cite{FH} define a monoidal Jantzen filtration
using generic braidings. In simply-laced type their geometric
construction gives a quantum Grothendieck ring and semisimple
layers \cite[Thm.~1.4 and Cor.~6.10]{FH}. Our starting morphism is
the residue form on a shuffle lattice. An identification of these
two filtrations would require comparing the integral morphisms,
including their lattices in the collision limit. We make no such
identification. Theorem~\ref{intA} obtains the local map directly
from intersections of flags.

Two parts of the argument in \cite[\S5]{FH} apply here. Once the
support is contained in a positive weight space, the contraction
isomorphisms of \cite[Prop.~5.4]{FH} apply to our coefficients.
The graded linear algebra of \cite[Lemmas~5.2--5.3]{FH} also
applies once the shifted cokernel satisfies hard Lefschetz. We
give a homogeneous elementary-divisor formulation in
Theorem~\ref{smith}, including the converse needed for the
exceptional locus.

The geometric hypothesis on the cokernel requires a separate proof.
For a contracting cone with intersection-complex coefficients,
\cite[Thm.~5.6]{FH} identifies the cokernel with the shifted
intersection cohomology of its projectivization. For our coefficients
$\Phi_F\mathcal I_a$ no such description is available a priori.
Moreover, contraction holds on their support, while $F$ depends on
transverse coordinates. Proposition~\ref{prop:vandescent} descends
the function and the coefficient complex together. We then apply
the vanishing-cycle hard Lefschetz theorem of
Davison, Maulik, Sch\"urmann and Szendr\H{o}i
\cite[Thm.~3.1]{DMSS} on the projective support. A separate
representation-theoretic step is essential. Theorem~\ref{generate}
realizes the action of correspondences by one-step operators and
diagonal classes. This supplies the matrix units needed to separate
simple constituents in Theorem~\ref{fullimage}.

\smallskip
\noindent\emph{Nakajima and the role of root lengths.}
Nakajima's construction in types $A,D,E$ uses graded quiver
varieties and the intersection complexes of their strata
\cite{NakQ,Nak}. Here $Y_\nu$ parametrizes cyclic representations
of the spectral quiver before the critical equations are imposed.
We use the potential \eqref{potential} on this smooth space, split
the projective direct image and then take vanishing cycles.
The relation to the nonsymmetric quiver geometry of
\cite{GLS,VV} is visible in the powers of the vertical arrows.
The proof uses the symmetrized Cartan data directly in types
$B,C,F_4,G_2$. In particular the same flag calculation gives both
the double and triple edge contributions.

\smallskip
\noindent\emph{Hernandez and the refined character.}
The canonical family is characterized by bar invariance and
triangularity in the quantum Grothendieck ring
\cite[Thm.~6.13]{Hernandez}. Symmetry and rank-one
compatibility \cite[Thm.~1.4]{N} give the first two conditions in
Section~\ref{sec:chars}. Lemma~\ref{gammashift} identifies the
standard character with the normalized ordered product. Setting
$r=1$ in Theorem~\ref{intD} now places each lower coefficient in
$v^{-1}\N[v^{-1}]$, giving the third condition. This determines
the canonical character
with $v$ still an indeterminate. Specialization at $v=1$ is then
a consequence.

\smallskip
\noindent\emph{\negut{} and fixed classes.}
The order of quantifiers in \cite[Conj.~1.9]{N} matters. It asks
for a composition series with a suitable generator at each step.
In Theorem~\ref{intC} both $P$ and the nonzero class $\xi$ are fixed
before the order is maximized. The result therefore applies to
diagonal copies in an isotypic component and to quotients by
arbitrary subspaces of the multiplicity space. The separate
character statement \cite[(26)]{N} follows from comparison of the
induced filtration on each factor with its intrinsic filtration
(Proposition~\ref{factorfil}).

\smallskip
\noindent\emph{Tang and the Jantzen index.}
For specialization at $v=1$ we refer to Nakajima \cite{NakQ,Nak}
in simply-laced type, Fujita, Hernandez, Oh and Oya \cite{FHOO}
in type $B$, and Fujita and Qin \cite{FQ} in the classical types.
Tang's preprint \cite[Thm.~1.1]{Tang} gives the specialization
in all finite types. There are two further points of contact.
Theorems~3.4 and~14.4 of \cite{Tang} concern numerical wheel ideals
and an integral lattice for a decreasingly ordered tensor product.
Proposition~20.1 and Theorem~20.2 of \cite{Tang} give a positive
graded triangular expansion and identify the intrinsic graded
characters in types $G_2$ and $F_4$.

For the residue filtration one must identify the degree in a
triangular expansion with the divisibility index of a specified
form. Our formula retains both indices until this identification
has been proved. In particular
\[
 [r^kv^{-k}]P_{\vphi,\eta}(v,r)=[Q_k:L(\eta)]
 \qquad (\eta<\psi,\ \lambda\in\Omega_\psi).
\]
The two polynomials for $Y_{1,1}^2Y_{1,q^2}^2$ in
Example~\ref{hyperplane} agree at $r=1$ as
Laurent polynomials in $v$. Thus even the full one-variable
transition cannot distinguish the two distributions of Jantzen
indices. Theorem~\ref{puritycriterion} detects the difference by
the failure of a local Lefschetz map.

\smallskip
\noindent\emph{Beilinson--Bernstein and the two gradings.}
In the geometric proof of the classical Jantzen conjectures
\cite{BeBe}, a filtration defined by divisibility is compared
with a weight filtration. In our setting, after removing the
perverse shift, the corresponding identity is
\eqref{eq:intrinsictrunc}. It identifies the image of the $k$th
divisibility submodule with the sum of ordinary costalk degrees
at least $k$. The perverse shift $s$ then gives total degree $s+k$.
The distinction between $k$ and $s+k$ explains why the grading
can vary within a simple constituent even when its multiplicity
space is concentrated in degree $k$.

Williamson \cite{Will} gives examples in the local Hodge theory
of Soergel bimodules where the Jantzen filtration varies with
the regular direction outside the dominant chamber. Here the
directions are the slopes of the individual framing lines.
Theorem~\ref{intE} detects their effect on purity by minors of
equivariant local maps.

\subsection{Organization of the proof}
Sections~\ref{sec:local}--\ref{sec:several} give the integral
comparison. Section~\ref{sec:matrix} proves a generation theorem
for the \emph{action} of correspondences on the costalk. The
conclusion concerns this action and requires no presentation of
the full convolution algebra. Section~\ref{sec:lefschetz} determines
the local elementary divisors. The following diagram records how
these inputs enter Sections~\ref{sec:finish}--\ref{sec:examples}.

\begin{center}
\begin{tikzpicture}[x=.066\linewidth,y=.90cm,
 every node/.style={font=\footnotesize,align=center,inner sep=2pt},
 arrowline/.style={->,>=stealth,thin,shorten >=1pt,shorten <=1pt}]
\node (int) at (0,0) {Integral comparison\\Theorem~\ref{integral}};
\node (perv) at (6.8,0) {Perverse splitting and relative Lefschetz\\
   \eqref{dec} and \eqref{relative}};
\node (gen) at (-1.55,-1.65) {Separation of summands\\Corollary~\ref{sepoperators}};
\node (loc) at (4,-1.65) {Local Lefschetz\\Lemma~\ref{localhl}};
\node (shift) at (9,-1.65) {Opposite shifts\\$s\leftrightarrow-s$};
\node (img) at (-1.55,-3.35) {Full matrix action\\Theorem~\ref{fullimage}};
\node (deg) at (4,-3.35) {Degree of $U_{a,k}$\\Theorem~\ref{smith}};
\node (ext) at (9,-3.35) {Extremal lines\\$s=0$};
\node (order) at (4,-5) {Fixed classes and composition series\\Main Theorem~\ref{main}};
\node (pure) at (0,-6.7) {Pure and canonical characters\\Theorems~\ref{charactermain} and~\ref{canonical}};
\node (bad) at (8,-6.7) {Converse and exceptional directions\\Theorems~\ref{puritycriterion} and~\ref{twostring}};
\draw[arrowline] (int)--(gen);
\draw[arrowline] (int)--(loc);
\draw[arrowline] (perv)--(shift);
\draw[arrowline] (perv)--(loc);
\draw[arrowline] (gen)--(img);
\draw[arrowline] (loc)--(deg);
\draw[arrowline] (deg)--(img);
\draw[arrowline] (shift)--(ext);
\draw[arrowline] (deg)--(order);
\draw[arrowline] (ext)--(order);
\draw[arrowline] (img)--(order);
\draw[arrowline] (order)--(pure);
\draw[arrowline] (order)--(bad);
\end{tikzpicture}
\end{center}

\begin{samepage}
\subsection{Notation and grading conventions}
We take $\N=\{0,1,\ldots\}$. Dimension vectors have finite support.
Cohomology is over $\C$ unless a rational structure is specified.
Our $t,v$ correspond respectively to $\eps,t$ in \cite{N}.

\begin{center}
\footnotesize
\renewcommand{\arraystretch}{1.04}
\begin{tabular}{@{}>{\raggedright\arraybackslash}p{.285\linewidth}
                  >{\raggedright\arraybackslash}p{\dimexpr.715\linewidth-2\tabcolsep\relax}@{}}
\toprule
\multicolumn{2}{@{}l}{\textit{Representation theory}}\\
$\psi,\vphi,\eta$ & Highest $\ell$-weight, deformation and lower dominant weight\\
$Y_{i,c},A_{i,c},B(x)$ & Fundamental weight, simple $\ell$-root and inverse root product\\
$M_R,M,L(\psi)$ & Standard lattice, special fibre and simple head\\
$W_k,Q_k,P$ & Jantzen submodule, layer and intermediate submodule\\
\midrule
\multicolumn{2}{@{}l}{\textit{Shuffle algebras}}\\
$S,R,K$ & $\C[t],\C[[t]],\C((t))$\\
$x,\nu,\vb$ & Content, spectral dimension vector and ordered word\\
$R_\nu,\mathfrak I_\nu,\cA_\nu$ & Invariant polynomial ring, word ideal and additive lattice\\
$B^{\rm mult},B_\nu,\mathsf u_\nu$ & Multiplicative and additive forms and the unit relating them\\
\midrule
\multicolumn{2}{@{}l}{\textit{Geometry}}\\
$Y_\nu,\pi_\nu,X_0$ & Cyclic moduli space, projective map and affine target\\
$D_\nu,f_\nu,F$ & Dimension of $Y_\nu$, potential and its function on $X_0$\\
$\cK_\nu,\mathcal D_\nu$ & Shifted direct image and its normalized vanishing cycles\\
$\mathcal I_a,\mathcal P_a$ & Simple perverse sheaf and $\Phi_F\mathcal I_a$\\
$J_\nu^{\rm loc},J_a,C_a$ & Local map, unshifted summand map and its cokernel\\
$\Omega_\psi,\mathfrak D_\psi$ & Lefschetz locus and its determinant test\\
\midrule
\multicolumn{2}{@{}l}{\textit{Degrees and filtrations}}\\
$u_a,t,z_s^0$ & Ordinary degree one, cohomological degree two\\
$d,h,\Fil^b$ & Vanishing order, $2d-\tau(\psi)_x$ and filtration by $h\ge b$\\
$[-s],\langle s\rangle$ & Cohomological and graded shifts, both raising degrees by $s$\\
$V_{\nu,a,s},U_{a,k}$ & Shift space and ordinary costalk in degree $k$\\
$T_{a,k}^{d}$ & Degree-$d$ part of the unshifted divisibility layer at $k$\\
$v,r$ & Variables recording normalized degree and Jantzen index\\
\bottomrule
\end{tabular}
\end{center}
\end{samepage}

\section{Shuffle lattices and the two filtrations}\label{sec:local}

\subsection{Weights and deformation parameters}
Let $\mathfrak g$ be a finite-dimensional complex simple Lie algebra
and let $q\in\C^\times$ have infinite order. We consider finite-dimensional
type~$1$ modules over $\U$.
Let $I$ index the simple roots and $C=(c_{ij})$ be the Cartan matrix.
Choose relatively prime positive integers $d_i$ such that
$b_{ij}=d_ic_{ij}=b_{ji}$ and put $q_i=q^{d_i}$. Following \cite[(1)--(3)]{N}, set
\[
 (Y_{i,c})_j(z)=\left(\frac{zq_i-c}{z-q_i c}\right)^{\delta_{ij}},
 \qquad (A_{i,c})_j(z)=\frac{zq^{b_{ij}}-c}{z-cq^{b_{ij}}}.
\]
Here $Y_{i,c}$ is a fundamental $\ell$-weight and $A_{i,c}$ a simple
$\ell$-root. The simple modules $L(\psi)$ are indexed by dominant
$\ell$-weights, that is, monomials in the $Y_{i,c}$
with nonnegative exponents. Put $S=\C[t]$, $R=\C[[t]]$ and
$K=\C((t))$. Our $t$ is the deformation parameter $\eps$ of \cite{N}.
In a single $q^\Z$-orbit, after a common rescaling, take
\begin{equation}\label{weights}
 \psi=\prod_{s=1}^N Y_{i_s,q^{k_s}},\qquad
 \vphi=\prod_{s=1}^N Y_{i_s,q^{k_s}(1+\lambda_st)},\qquad
 k_1\le\cdots\le k_N .
\end{equation}
Each factor has its own slope $\lambda_s\in\C$. For several orbits
multiply $q^p$ by the chosen orbit representative and order the
factors within each orbit. We take $N>0$, since the empty product
gives the trivial module.

\subsection{The standard lattice and the tests}
A slot is a variable with a specified colour. Fix an order on $I$.
Write $\mathcal S^-$ for the sum, over all finite colour degrees, of
the separately symmetric Laurent polynomials satisfying the following
wheel conditions. For $i\ne j$ and $r=-c_{ij}$ the substitution
\begin{equation}\label{multwheel}
 (z_{i,1},\ldots,z_{i,r+1},z_{j,1})
   =(w,wq_i^2,\ldots,wq_i^{2r},wq_i^r)
\end{equation}
must give zero whenever the slots exist. Any slots of these colours
may be used. In particular $r=0$ imposes a diagonal zero.
The kernel of \cite[(31)]{N} is
\begin{equation}\label{zetaoriginal}
 \zeta_{ij}(z)=(-z)^{-\mathbf1_{\{i>j\}}}
 \frac{z-q^{-b_{ij}}}{(z-1)^{\delta_{ij}}}.
\end{equation}
The negative shuffle product $E*F$ sums
\[
 E(z_B)F(z_A)\prod_{a\in A,\,b\in B}\zeta_{i_ai_b}(z_a/z_b)
\]
over allocations of the labelled slots to the two factors, with
the required colours, each counted once. The vacuum $\one$ is the
empty word. We use $f_{i,h}$ both for the one-slot monomial $z^h$
of colour $i$ and for left multiplication by it. Thus in
$f_{i_n,h_n}*\cdots*f_{i_1,h_1}$ the slot numbered $1$ acts first.

\begin{definition}\label{def:tests}
For a rational function $H$ of $z$ put
$\mathcal R_z H=([z^0]_\infty-[z^0]_0)H$, where the two expansions
are taken with the other variables fixed. For an ordering
$i_1,\ldots,i_n$ of the colours and integers $h_1,\ldots,h_n$ let
$G=f_{i_n,h_n}*\cdots*f_{i_1,h_1}$. The test of $F$ against this
word, for $\Psi=\vphi$ or $\psi$, is
\begin{equation}\label{multword}
 B^{\rm mult}(F,G)=\mathcal R_{z_1}\cdots\mathcal R_{z_n}
 \left(\frac{F(\boldsymbol z)}{\prod_{a<b}\zeta_{i_bi_a}(z_b/z_a)}
       \prod_a\frac{z_a^{h_a}\Psi_{i_a}(z_a)}{q_{i_a}-q_{i_a}^{-1}}\right).
\end{equation}
Operators on the right act first. Different colour degrees pair
to zero and the vacuum pairs with itself to one. With $\Psi=\vphi$
take the common kernel $\mathcal J_R$ in $\mathcal S^-\otimes R$
of all these tests, and set
\[
 M_R=(\mathcal S^-\otimes R)/\mathcal J_R,\qquad M=M_R/tM_R .
\]
We denote the descended form by $B_R$.
\end{definition}

The tests are those of \cite[Def.~6.2]{N} up to invertible constants.
Every endpoint expansion of a framing factor has coefficients in
$R$ since the moving parameters are units. A fixed coefficient of a
kernel expanded at an endpoint is a Laurent monomial in the other
variable times a scalar. Successive extractions thus take values in
$R$. We prove descent and the adjoint formulas below. The quotient
by the common kernel at $\Psi=\psi$ gives the simple module $L(\psi)$.
In general this differs from first taking the quotient over $R$ and
then reducing modulo $t$.

\begin{definition}\label{def:jan}
The Jantzen filtration and its layers are
\begin{equation}\label{jan}
 \begin{aligned}
 W_k^R&=\{F\in M_R:B_R(F,M_R)\subseteq t^kR\},\\
 W_k&=(W_k^R+tM_R)/tM_R,\qquad Q_k=W_k/W_{k+1}
 \quad(k\ge0).
 \end{aligned}
\end{equation}
\end{definition}
The valuation belongs to the ideal of all tests on a fixed lift.
One may vary the lift by $tM_R$ before taking this ideal.

\subsection{Order at a content}
A \emph{content} $x$ is a multiset of pairs
$(j_\alpha,c_\alpha)\in I\times\C^\times$, $1\le\alpha\le n$.
Put $|x|=n$ and $B(x)=\prod_\alpha A_{j_\alpha,c_\alpha}^{-1}$. Then $M_x$
denotes the generalized eigenspace of $\ell$-weight $\psi B(x)$.
A highest vector is a nonzero Cartan eigenvector killed by all
$e_{i,h}$. With $p_i(c)$ the signed pole order of $\psi_i$ at $c$,
interchanging indices and including diagonal pairs in \cite[(79)]{N} gives
\begin{equation}\label{taudef}
 \tau(\psi)_x=\sum_\alpha p_{j_\alpha}(c_\alpha)+
 \sum_{\alpha,\beta}
 \big(\mathbf1_{\{c_\beta=c_\alpha q^{-b_{j_\alpha j_\beta}}\}}
  -\mathbf1_{\{(j_\alpha,c_\alpha)=(j_\beta,c_\beta)\}}\big).
\end{equation}
\begin{definition}\label{def:order}
Write $z_\alpha=c_\alpha(1+u_\alpha)$ and $\ub=(u_1,\ldots,u_n)$.
The images in $M_x$ of shuffle representatives in the ideal
$(\ub,t)^d$ of the labelled local ring form $M_x^{\ge d}$, with
specialization taken last \cite[(202)--(203)]{N}.
On $L(\psi)$ use $(\ub)$ alone. For $d\le0$ take the whole space.
\end{definition}

\begin{definition}\label{def:coset}
For a submodule $W_{k+1}\subseteq P\subseteq W_k$ let
$\pi_P:W_k\to W_k/P$ be the projection. For a fixed nonzero
$\xi\in(W_k/P)_y$ the largest order of a representative is
\begin{equation}\label{fixed}
 d_P(\xi)=\max\{d\ge0:\xi\in\pi_P(W_k\cap M_y^{\ge d})\}.
\end{equation}
\end{definition}
For any lift $w\in W_k\cap M_y$, membership at level $d$ in
\eqref{fixed} means
\[
             (w+(P\cap M_y))\cap M_y^{\ge d}\ne\varnothing .
\]
Thus all corrections to $w$ must lie in the specified submodule.
A single lift yields only a lower bound. For example, if a vector
space has basis $e_0,e_1$ of orders $0,1$, the class of $e_0$
modulo $\C(e_0-e_1)$ has order one. The intersection followed by
the projection records this possible cancellation. Finiteness of
the order for a nonzero class follows from Lemma~\ref{compare}.

\subsection{The spectral quiver and its words}
In each orbit the spectral quiver $\Gamma$ has vertices
$v=(i,r)\in I\times\Z$ with parameters $x_v=q^r$ in the chosen orbit.
Its arrows are $(i,r)\to(j,r-b_{ij})$ for $b_{ij}\ne0$.
Different orbits are disjoint, since all kernels between them are units. Write $E(v,w)$
for the number of arrows from $v$ to $w$ and $e(\nu,\mu)=\sum_{v,w}E(v,w)\nu_v\mu_w$.
Identify vertices with unit vectors and write $\nu$ for the multiplicity
vector of a content $x$. Set
\[
 a_s=(i_s,k_s+d_{i_s}),\quad b_s^-=(i_s,k_s-d_{i_s}),\qquad
 m=\sum_s a_s,\quad l=\sum_s b_s^-,\quad p=m-l .
\]
With the usual dot product, put
\begin{equation}\label{tau}
 \tau_\nu=p\cdot\nu+e(\nu,\nu)-\nu\cdot\nu,\quad
 D_\nu=\tau_\nu+2l\cdot\nu,\quad
 p_v(\nu)=p_v+e(\nu,v)-e(v,\nu).
\end{equation}
\begin{lemma}\label{orthored}
For every pair of orthogonal colours $i<j$, divide out $z_i-z_j$
for each pair of their slots. Let $c(x)$ be the number of such
unordered pairs at equal parameters in the content $x$. If $d_0$
is the order after division, then
\[
 d=d_0+c(x),\qquad \tau(\psi)_x=\tau_\nu+2c(x).
\]
The reduced test has the same value if both the tested polynomial
and the kernel in its denominator are reduced.
\end{lemma}
\begin{proof}
The condition \eqref{multwheel} with $r=0$ gives divisibility by
each of the distinct irreducible factors in question, hence by
their product. The product restricts to a nonzero polynomial on
every remaining wheel, since only two adjacent colours are prescribed
there. Its removal therefore preserves all those substitution kernels.
For $i<j$ with $b_{ij}=0$, both orientations of the kernel equal
$(z_i-z_j)/z_j$. Thus a word and the denominator of its test
contain the same common product, independently of the ordering.
A difference at coincident parameters has order one and at distinct
parameters it is a unit. Each removed coincidence contributes one
in each orientation to \eqref{taudef}. The other ordered pairs give
$e(\nu,\nu)-\nu\cdot\nu$. This proves the assertions.
\end{proof}

Our normalized degree and decreasing filtration are consequently
\begin{equation}\label{norm}
 \begin{aligned}
 h&=2d_0-\tau_\nu=2d-\tau(\psi)_x,\\
 \Fil^b X_x&=X_x^{\geq\lceil(\tau(\psi)_x+b)/2\rceil}.
 \end{aligned}
\end{equation}
On subquotients of $M$ we retain the ambient weight $\psi$ and use
intersection followed by image. A simple module considered on its own
uses its own highest weight. We will compare these two conventions in
Section~\ref{sec:chars}. Each $u_a$ and $t$ has cohomological degree
two before the shift by $-\tau_\nu$.

\begin{example}\label{oneslotshift}
In type $A_1$ take two factors $Y_{1,1}$ and a single slot at
$v=(1,1)$. Then $m_v=2$, $l_v=0$, $e(v,v)=0$ and $\tau_v=1$.
The local classes $1,u$ have orders $0,1$ and normalized degrees
$-1,1$. Indeed the specialized test below is
$[u^{-1}]G(u)g(u)/u^2$, with radical $(u^2)$. Geometrically, the
slot is a quotient line of $\C^2$. The corresponding classes in
$H^\bullet(\mathbb P^1,\C[1])$ are the unit and the first Chern
class of the quotient line, in precisely those two degrees.
\end{example}

For a word $\vb=(v_1,\ldots,v_n)$ in order of application to the vacuum,
write $v_a=(i_a,r_a)$, $z_a=x_{v_a}(1+u_a)$ and $\fS_\nu=\prod_v\fS_{\nu_v}$. Put
\begin{equation}\label{words}
 [\vb;g]=\Sym_{\fS_\nu}\left(g(\ub)
   \prod_{a<b}(u_a-u_b)^{E(v_b,v_a)-\delta_{v_av_b}}\right).
\end{equation}
Here $\Sym$ is a sum. Alternation cancels the Vandermonde denominators.
The span for all words of content $\nu$ and all polynomials $g$ is an
ideal $\mathfrak I_\nu$ of $R_\nu=\C[\ub]^{\fS_\nu}$, since symmetric multipliers
enter the decoration $g$. Appending a letter gives left multiplication.

\subsection{Local coordinates and completion}
Let $D_\nu^{\rm wh}\subseteq R_\nu$ be the intersection of the
substitution kernels that identify all the variables in a labelled
wheel
\begin{equation}\label{addwheel}
 (i,r),(i,r+2d_i),\ldots,(i,r-2b_{ij}),\ (j,r-b_{ij}),
 \qquad c_{ij}<0 .
\end{equation}
The vertical arrows go down the string and the two cross-colour
arrows close it to an oriented cycle. If several slots have the
same vertex, each choice of a label gives one substitution.

\begin{proposition}\label{completedideals}
At a multiplicative configuration $x$ with spectral data $\nu$,
the completed reduced wheel ideal is $\widehat D_\nu^{\rm wh}$
and the completed reduced word ideal is $\widehat{\mathfrak I}_\nu$. Both
ideals before completion on the additive side are homogeneous and
defined over $\Q$ by the labelled spectral data.
\end{proposition}
\begin{proof}
\emph{The local ring.}
Fix the colour degree and take the Laurent polynomial ring on
labelled variables. It is finite over its colour-symmetric subring.
After completing the latter at the orbit of $x$, the labelled ring
is the product of the complete local rings at the distinct labellings
of $x$. This follows by comaximality of the different maximal ideals
and cofinality of their product powers with the extended adic
filtration. The averaging idempotent commutes with base change.
Taking invariants of the product amounts to taking invariants of
one factor under its stabilizer $\fS_\nu$. In that factor the
parameters are $u_a=z_a/x_{v_a}-1$.

\emph{Substitution kernels.}
A wheel missing the chosen point imposes no local condition. On a
wheel through it, a defining relation $z_b=q^h z_a$ becomes
$x_{v_b}(u_b-u_a)=0$. Thus the kernel is generated on labelled
coordinates by differences. Local completion, being flat, preserves
the finite intersection of these kernels. Taking the invariant
part gives exactly the first assertion.

\emph{Words.}
Both the reduced word span and the reduced wheel space are ideals
of the symmetric ring. A symmetric multiplier enters the
unsymmetrized decoration and the result is a finite sum of Laurent
monomials. Since the symmetric Laurent ring is Noetherian, the
ideal spanned by \emph{all} words in this colour degree is already
generated by finitely many of them. Its completion is therefore
the ideal generated by those same words in the completed ring.
The same argument applies to the additive word ideal. In a fixed ordering the reduced kernels have
the form
\begin{equation}\label{unit}
 \zeta^{\rm red}_{i_ai_b}(z_a/z_b)
 =(u_a-u_b)^{E(v_b,v_a)-\delta_{v_av_b}}U_{ab},
 \qquad U_{ab}\in\C[[u_a,u_b]]^\times .
\end{equation}
For a zero the numerator is a nonzero constant times $u_a-u_b$
up to a unit. A pole occurs precisely for equal vertices. The
two possibilities are disjoint since $q$ has infinite order.
All other factors, including the reduced orthogonal kernels, are units.

Let $b_\nu=\sum_v\binom{\nu_v}{2}$. Multiplying a labelled term
by the product of all same-vertex Vandermondes clears its denominators.
Changing the decoration by an element of $(\ub)^{D+b_\nu+1}$ thus
changes the regular symmetrized expression by an element of
$(\ub)^{D+1}$. Regularity follows from divisibility of the alternating
numerator by the Vandermondes. To realize a given decoration $g$ in
\eqref{words}, prescribe the jet of $g\prod_{a<b}U_{ab}^{-1}$
through degree $D+b_\nu$ at the selected labelled point and zero
jets at the other points. The Chinese remainder theorem supplies a
Laurent polynomial before symmetrization. The stabilizer then gives
exactly the sum in \eqref{words}. Conversely, absorbing the units
in any multiplicative decoration and truncating gives additive
words to the same precision. Ideals in a complete Noetherian local
ring are closed, so coincidence of these jets for every $D$ gives
the second assertion.

Finally, equality substitutions use integer coefficients. The
operation \eqref{words} on a monomial uses only signs, integral
powers of differences and a finite sum. Clearing the Vandermondes
and dividing back is defined over $\Q$. The shift of ordinary degree
for a fixed ordering is
$\sum_{a<b}(E(v_b,v_a)-\delta_{v_av_b})$.
Thus in each output degree only a finite-dimensional space of
decorations is required. This proves the rationality and homogeneity
assertions.
\end{proof}

\subsection{Shuffle generation at numerical parameters}
\begin{proposition}\label{wheel}
One has $\mathfrak I_\nu=D_\nu^{\rm wh}$. Multiplicative words span the
wheel space at every complex $q$ of infinite order, for every
Cartan matrix of finite type.
\end{proposition}
\begin{proof}
The inclusion $\mathfrak I_\nu\subseteq D_\nu^{\rm wh}$ also follows directly.
In every ordering of the vertices of a directed cycle at least one
arrow points from a later to an earlier slot. The corresponding
difference occurs in the numerator of \eqref{words}. At a generic
point of the labelled wheel no same-vertex denominator vanishes,
since the wheel uses only one slot at each of its vertices. Each
summand vanishes there and regularity extends the vanishing to the
whole diagonal.

For the reverse inclusion choose an indeterminate $Q$ and a distinct independent
indeterminate $c_{\mathcal O}$ for each orbit used by $x$. Over
$F=\Q(Q,(c_{\mathcal O})_{\mathcal O})$ place a slot with index $r$
at $c_{\mathcal O}Q^r$. This configuration has exactly the old
arrows, equalities and wheels. Apply the shuffle generation theorem
of \negut{} and Tsymbaliuk \cite[Thm.~1.7]{NT} over $\Q(Q)$,
then extend scalars to $F$. Their theorem concerns the untwisted
loop algebra of a finite root system, including types $B,C,F_4,G_2$.
Their symmetrized entries are our $b_{ij}$. In the positive product
of \cite{NT} the earlier factor supplies the numerator variable
of the kernel argument. Thus the word to compare with
$f_{i_n,h_n}*\cdots*f_{i_1,h_1}$ is the positive product of
$z_1^{h_1},\ldots,z_n^{h_n}$ in that order. The factorials in their
product remove the permutations within each input, so each
allocation has coefficient one in both conventions.
For $i<j$ the quotient of our kernel by their rational kernel
$(z-Q^{-b_{ij}})/(z-1)$, with the argument in the corresponding
order, is
\[
 \frac{z_i}{z_j}-1=\frac{z_i-z_j}{z_j}
 \quad\text{or}\quad
 -\frac{z_i}{z_j}\left(\frac{z_j}{z_i}-1\right)
     =\frac{z_i-z_j}{z_j}.
\]
For equal colours the ratio is one. Thus the common multiplier
clears the cross-colour denominator of \cite[Def.~5.2]{NT} up to a
Laurent unit. Orthogonal factors are accounted for by
Lemma~\ref{orthored} and \cite[Rem.~5.3]{NT}. This identifies both
word spans and both wheel conditions after the change of convention.
In particular, the wheel with repeated colour $i$ has
$1-c_{ij}$ slots of that colour in either notation. In type $G_2$
the strings have lengths four and two in the two orientations.

Proposition~\ref{completedideals} now gives equality of the two
completed additive ideals over $F$. For a homogeneous ideal, the
degree-$d$ projection of the completion is its degree-$d$ part.
Indeed, the positive-degree maximal ideal of $R_\nu$ is generated by
the elementary symmetric functions at the vertices, whose degrees
range from one to at most $|\nu|$. Its powers and the total-degree
filtration are cofinal for nonempty content.
One may thus truncate any expression in homogeneous generators
modulo $(\ub)^{d+1}$ before projecting. Hence in every degree we have
equality after extending two rational subspaces to $F$. The quotient
of their sum by their intersection already vanishes over $\Q$, by
faithfulness of field extension. Extending to $\C$ gives the asserted
additive equality. This argument never evaluates a rational expression
in $Q$ at the chosen numerical parameter.

For the original $q$ apply Proposition~\ref{completedideals} at
every closed point of the colour-symmetric torus, using the orbit
data at that point. The completions now agree everywhere. The
quotient of the sum of the two ideals by their intersection would,
if nonzero, have a maximal ideal in its support and a nonzero
completion there by faithful flatness.
Restoring the common orthogonal factors proves the claim.
\end{proof}

\begin{example}\label{wheelB}
Take $d_1=1,d_2=2,c_{12}=-2,c_{21}=-1$. The wheel for $(1,2)$ is
the cycle
\[
 (1,r)\longrightarrow(2,r+2)\longrightarrow(1,r+4)
 \longrightarrow(1,r+2)\longrightarrow(1,r).
\]
For $(2,1)$ it has three vertices, $(2,r),(1,r+2),(2,r+4)$.
Thus the two wheel lengths are four and three, even though the
cross-colour increment is two in either direction.
\end{example}

\subsection{Residue order and the adjoint operators}
Our endpoint convention in \eqref{multword} introduces $(-1)^n$
relative to \cite[(61)]{N}. This unit does not change any pairing
ideal. For a rational function, $\mathcal R_y$ is the sum of the
residues at nonzero finite poles of the logarithmic differential
$H\,dy/y$.

\begin{lemma}\label{annuli}
The tests \eqref{multword} descend in both entries and give a
symmetric form. A symmetric Laurent multiplier is self-adjoint.
The endpoint extraction in the order $n,\ldots,1$ equals the sum
of local residues in the order $1,\ldots,n$, in which each successive
pole is a framing pole or a translate inherited from a preceding slot.
\end{lemma}
\begin{proof}
Expand the first entry as a word using Proposition~\ref{wheel}. A summand
is indexed by a colour-preserving matching of its slots with those
of the test word. If two slots occur in opposite orders their
numerator and denominator kernels cancel. If the orders agree, the
remaining factor is the ratio of the two orientations, unchanged
when the words are exchanged and the matching inverted. The two
extraction orders are related by adjacent swaps of inverted pairs.
There is no mixed factor for a swapped pair, so the two extractions
commute. This proves symmetry on formal words. A relation in the
first entry pairs to zero by the formula, hence so does a relation
in the second. Multiplying the test decoration by a symmetric
polynomial multiplies the entire word by it, proving self-adjointness.

To compare extraction orders, start with Laurent polynomial
decorations and small nonzero numerical $t$. For two variables take
annuli with radii $r_2\ll r_1<R_1\ll R_2$. Integrate on each outer
circle minus its inner circle with measure $dz/(2\pi\mathrm i z)$.
Include all framing poles and all relevant translates in the first
annulus. For a mixed pole $z_2=\gamma z_1$, choose
$r_2<|\gamma|r_1$ and $R_2>|\gamma|R_1$ for each of the finitely many
$\gamma$. For fixed $z_1$ on either boundary, this pole is inside
the second annulus. Integrating $z_2$ first therefore gives its
endpoint difference. For fixed $z_2$ on the inner or outer boundary,
$z_1=z_2/\gamma$ lies respectively inside the hole or outside the
outer circle of the first annulus. Integrating $z_1$ first picks up
only its framing poles. If $z_1$ is set to $a$, the subsequent
$z_2$ integral includes the inherited pole $\gamma a$. The same
product of compact contours computes both expressions.

For $n$ variables choose successively larger annuli with the same
separation for every pair. The innermost one contains all framing
poles translated along chains of at most $n$ kernels. Descending
integration leaves Laurent polynomials from each endpoint expansion.
Ascending integration gives precisely the indicated recursion,
including derivatives at multiple poles. The resulting sums are
rational in $t$ for monomial decorations. Equality on a punctured
neighbourhood gives equality of Laurent expansions, and $R$-linearity
allows arbitrary coefficients. This argument compares the sums even
when individual residues have poles in $t$.
\end{proof}

\begin{lemma}\label{modes}
On the shuffle lattice and the undeformed simple quotient we have
\begin{align}
 e_{j,d}F&=\frac{1}{q_j-q_j^{-1}}\mathcal R_y
 \left(\frac{y^d\Psi_j(y)F(\boldsymbol z,y)}
 {\prod_a\zeta_{ji_a}(y/z_a)}\right),\label{positiveformula}\\
 B^{\rm mult}(F,f_{j,d}*G)&=B^{\rm mult}(e_{j,d}F,G).\label{modeadj}
\end{align}
The right side of \eqref{positiveformula} is zero if there is no
slot of colour $j$.
\end{lemma}
\begin{proof}
Denote the proposed operator by $D$. Extraction in the last variable of
\eqref{multword} gives adjunction on words. In $D(f_{i,m}*F)$ choosing
an old slot for $y$ cancels its kernel with the new slot and gives
$f_{i,m}*DF$. Choosing the new slot gives
\[
 [D,f_{i,m}]F=\frac{\delta_{ij}}{q_j-q_j^{-1}}
 \mathcal R_y\left(y^{m+d}\Psi_j(y)
 \prod_a\frac{y-q^{b_{i_aj}}z_a}{q^{b_{i_aj}}y-z_a}\right)F .
\]
Each factor in the product is
$\zeta_{i_aj}(z_a/y)/\zeta_{ji_a}(y/z_a)$, so this is
the mixed relation for the Cartan currents of \cite[(38),(57)]{N}.
Their coefficients preserve words by symmetric multiplication.
Since $D\one=0$, induction proves preservation by $D$ as well.

Triangular decomposition gives a map from the induced highest
weight module of weight $\Psi$ to shuffle words. Indeed the negative
relations follow from \cite{NT} by the reversal and common multiplier
in Proposition~\ref{wheel}. After clearing Vandermondes the current and
Serre relations specialize at $q$ since quantum binomials are Laurent
polynomials. For negative-first order apply
$e_i(x)\leftrightarrow f_i(x^{-1})$,
$\phi_i^\pm(x)\mapsto\phi_i^\mp(x^{-1})$ to \cite[(41)]{N}.
The commutator calculation gives intertwining, and
Proposition~\ref{wheel} gives surjectivity. The radical is stable by
adjunction and symmetry. For $\Psi=\psi$ its quotient is simple.
Cartan zero modes separate colour degrees, and the adjoint of a word
pairing nontrivially with a homogeneous class takes it to a nonzero
multiple of the vacuum.
\end{proof}

For the sign in \eqref{positiveformula}, the residue of $H(y)\,dy/y$
at infinity is $-[y^0]_\infty H$. Thus the sum of the ordinary
residues at zero and infinity is $-\mathcal R_y H$. The opposite
denominator $q_j^{-1}-q_j$ in \cite[(58),(138)]{N} compensates for
this sign.

It follows from \eqref{modeadj} and symmetry that each $W_k^R$ is
preserved by the positive and negative modes. The Cartan modes
preserve it by self-adjointness of the symmetric multipliers.
Consequently the images $W_k$ and their successive quotients are
$\U$-modules.

\subsection{The integral comparison of residue forms}
Set $z_s^0=\lambda_st$, $M_v(u)=\prod_{a_s=v}(u-z_s^0)$ and
$L_v(u)=\prod_{b_s^-=v}(u-z_s^0)$. For $G\in \mathfrak I_\nu\otimes S$ define
\begin{equation}\label{res}
 B_\nu(G,[\vb;g])=[u_1^{-1}\cdots u_n^{-1}]\,
 Gg\prod_a\frac{L_{v_a}(u_a)}{M_{v_a}(u_a)}
 \prod_{a<b}(u_b-u_a)^{\delta_{v_av_b}-E(v_a,v_b)}
\end{equation}
in the region $|t|\ll|u_1|\ll\cdots\ll|u_n|$. Thus we first take
the coefficient in $u_1$ around its moving poles, keeping the
remaining variables outside its contour. For ordinary homogeneous
degrees $d_1,d_2$ of the two arguments, counting $t$ once, the degree
of the answer is
\[
 d_1+d_2+n-p\cdot\nu+\sum_{a<b}
 (2\delta_{v_av_b}-E(v_a,v_b)-E(v_b,v_a))=d_1+d_2-\tau_\nu .
\]
Only nonnegative powers of $t$ occur, so the values lie in $S$.

\begin{lemma}\label{jet}
Assume $n>0$ and write
\[
 D=nN+\binom n2,\qquad N_{\rm jet}=nD+1,\qquad A(X)=\prod_{s=1}^N(X-\lambda_s t).
\]
For a fixed list of vertices, the local tests in \eqref{res}
factor in the polynomial $G$ and the labelled decoration $g$ through
\begin{equation}\label{jetring}
 \mathcal T_S=S[\ub]/(A(u_1)^{N_{\rm jet}},\ldots,A(u_n)^{N_{\rm jet}}),\qquad
 \mathcal T_R=\mathcal T_S\otimes_S R .
\end{equation}
The same bound applies in the presence of regular units at the
centres, after completion. Both rings are free over the respective
coefficient rings.
\end{lemma}
\begin{proof}
Work first over $K$ and evaluate one summand of the successive
residue calculation. Initially there are at most $nN$ framing
denominators and at most one mixed denominator per unordered pair.
An inner variable can have a pole inside its contour only at some
$\lambda_s t$, including poles inherited from previously evaluated
variables. A pole of multiplicity $m'$ is evaluated by removing its
$m'$ copies and differentiating the remaining expression $m'-1$
times, with the usual factorial. Each derivative creates at most
one extra denominator. After substitution, different factors may
become equal, but their total multiplicity is unchanged by this
coalescence. In each term there are therefore at most
$D-m'+(m'-1)=D-1$ remaining factors after the first step, and the
bound decreases at each subsequent step. Factors depending only on
$t$ may be kept in the count. Units of the completed ring remain
regular after substitution and differentiation.

In particular the total number of derivatives hitting either
polynomial is less than $N_{\rm jet}$. A multiple of $A(u_a)^{N_{\rm jet}}$ retains a
zero on setting $u_a=\lambda_s t$ in every resulting term. This
proves the factorization for both inputs. The summed tests have
values in $S$ by the expansion in \eqref{res}, so the vanishing
over $K$ is valid over $S$. Monic division in each variable gives
the basis $\prod u_a^{j_a}$, $0\le j_a<N N_{\rm jet}$. Modulo $t$ all variables
are nilpotent, and hence substitution of formal series converges in
$\mathcal T_R$. This proves the completed assertion.
\end{proof}

\begin{lemma}\label{pairunits}
Let $L$ be a module over a commutative ring $A$, let $B$ be a
symmetric $A$-bilinear form on $L$, and let $U$ be a self-adjoint
automorphism of $L$ for $B$. Then $B'(x,y)=B(Ux,y)$ is symmetric,
has the same radical as $B$, and satisfies
\[
                        B'(x,L)=B(x,L)\qquad(x\in L)
\]
as ideals of $A$. The same assertions hold on the radical quotient.
\end{lemma}
\begin{proof}
Since $B(Ux,y)=B(x,Uy)$ and $UL=L$, the two sets of values agree
for fixed $x$. They are ideals by linearity. Equality of their zero
sets as functions of $x$ gives equality of radicals. The radical
is stable under both $U$ and $U^{-1}$ by adjunction.
\end{proof}

\begin{lemma}\label{jetimage}
Fix a nonempty content and let $L$ be the image of
$\mathfrak I_\nu\otimes R$ in $\mathcal T_R$. The completed reduced
shuffle ideal has the same image, and invariant formal units act
on $L$ by automorphisms. In each colour degree the multiplicative
tests split orthogonally over the finitely many contents occurring
in their residues. Modulo $t$ the corresponding projectors induce
the generalized $\ell$-weight projections on the quotient.
\end{lemma}
\begin{proof}
The image $L$ is a finite submodule of a free $R$-module. In a basis
adapted to the embedding, its nonzero elementary divisors are
$t^{c_1},\ldots,t^{c_m}$. Hence, for $c=\max(\{0\}\cup\{c_i\})$,
\begin{equation}\label{latticetop}
 L\cap t^{a+c}\mathcal T_R\subseteq t^a L\qquad(a\ge0).
\end{equation}
In particular $L$ is closed. The $(\ub,t)$-adic and $t$-adic
topologies on the jet ring agree since its reduction has nilpotent
variables. By Proposition~\ref{completedideals} and Proposition~\ref{wheel}
the completed reduced shuffle ideal has image exactly $L$.
Multiplication by any invariant formal series acts on $L$ by
approximation. An invariant unit acts invertibly.

Only finitely many centres occur in a fixed colour degree by
Lemma~\ref{annuli}. For two distinct centres $\xi,\xi'$ the monic
polynomials
\[
            \prod_s (Z-\xi(1+\lambda_s t))^{N_{\rm jet}}
\]
and the corresponding polynomial for $\xi'$ have unit resultant,
as seen by reduction modulo $t$. The Chinese remainder projectors
in each labelled variable can be summed over labellings of a
content. These sums are symmetric, mutually orthogonal, and
self-adjoint by Lemma~\ref{annuli}. The Cartan eigenvalue on the
corresponding jets is $\psi B(x)$ modulo the nilpotent ideal at
$t=0$, by the current formula in Lemma~\ref{modes}. This also
holds on $L/tL$, even if $L$ is not saturated in $\mathcal T_R$.
Indeed a multiplier with zero constant term has a power in
$t^{c+1}\mathcal T_R$ and that power sends $L$ into $tL$ by
\eqref{latticetop}. These labels
are distinct. Indeed the coefficients of the logarithms of the
currents recover the sufficiently high power sums of each colour
by the determinant calculation in \eqref{cartan}. At distinct
nonzero points those power sums recover the multiplicities by
Vandermonde inversion. This identifies the projectors on the
special fibre with the generalized $\ell$-weight projectors.

For each content the Chinese remainder projectors allow us to
isolate its image. Indeed, global reduced words are dense there
by Proposition~\ref{completedideals}. Their image in $\mathcal T_R$
is an $R$-submodule of a finite free module and is therefore closed,
as in \eqref{latticetop}. Thus the entire local image is attained.
After multiplying by the projectors and restoring the removed
factors we obtain the required global representatives.
\end{proof}

For pairwise distinct slopes the points $\lambda_s t$ are
distinct over $K$. Interpolation in the test decoration therefore separates
their jets, so vanishing of all summed tests is equivalent to
vanishing of every individual test of \cite[(192)]{N}. Both kernels over $R$ are obtained by intersecting the
corresponding $K$-kernels with the jet image $L$ of
Lemma~\ref{jetimage}, since the targets are torsion free.
This comparison of kernels says nothing about valuations. For
instance, the individual residues of
\[
              \frac{t\,du}{(u-at)(u-bt)}\quad(a\ne b)
\]
are $(a-b)^{-1}$ and $(b-a)^{-1}$, while the sum is zero. For
the Jantzen filtration we keep the sums throughout.

\begin{lemma}\label{localunit}
On the local jet image the additive tests descend to a symmetric
form, and invariant multiplication is self-adjoint. For a single
invariant unit $\mathsf u_\nu$ independent of the word ordering,
the multiplicative form is $B_\nu(\mathsf u_\nu\,\cdot,\cdot)$.
\end{lemma}
\begin{proof}
Write $\vphi_i(x_v(1+u))/((q_i-q_i^{-1})(1+u))=(L_v/M_v)\mathsf j_v$
for $v=(i,r)$. The numerator and denominator of each fundamental
factor show that $\mathsf j_v$ is a unit at the origin. To realize $[\vb;g]$,
use the decoration $g/\prod_{a<b}U_{ab}$ from \eqref{unit}, interpolating
to arbitrarily high order. The reverse kernels of \eqref{multword}
supply the other ordered pairs. Ascending integration now gives
\begin{equation}\label{unitform}
 B^{\rm mult}(G,[\vb;g])=B_\nu(\mathsf u_\nu G,[\vb;g]),\qquad
 \mathsf u_\nu=\frac{\prod_a \mathsf j_{v_a}(u_a,t)}{\prod_{a\ne b}U_{ab}} .
\end{equation}
In this formula both entries on the left are read in reduced local
coordinates. For two letters the word decoration is $g/U_{12}$
and the reciprocal test kernel contributes $U_{21}^{-1}$ in
addition to its linear factor. The logarithmic measures and framing
functions give $\mathsf j_{v_1}\mathsf j_{v_2}$. Their combined unit is thus
\[
        \frac{\mathsf j_{v_1}(u_1,t)\mathsf j_{v_2}(u_2,t)}
             {U_{12}(u_1,u_2)U_{21}(u_2,u_1)} .
\]
Exactly one factor of each orientation occurs per unordered pair.
Consequently $\mathsf u_\nu$ and its inverse are invariant under the
stabilizer of the content, even though a single $U_{ab}$ need not
be invariant.

At this stage the right side of \eqref{unitform} is evaluated on
the specified \emph{expression} in decorated words. Lemma~\ref{jet} gives continuity in the polynomial
slot and in a labelled decoration. Symmetry of the multiplicative
form gives continuity in its second polynomial slot as well.
Realize the chosen decorations by the interpolation of
Proposition~\ref{completedideals}, to increasing precision in
\eqref{latticetop}. If a sum of additive words is zero in $L$, the corresponding
second arguments on the left of \eqref{unitform} tend to zero
in $L$.
Since $\mathsf u_\nu L=L$, the sum on the right vanishes for
every first argument. Thus the additive test factors through the second jet image as
well. In particular, every relation among word expressions pairs
to zero. Equivalently on
the image we have
$B_\nu(G,G')=B^{\rm mult}(\mathsf u_\nu^{-1}G,G')$.
Self-adjointness of invariant multiplication and symmetry now
give the two assertions for $B_\nu$ over $R$. For polynomial
arguments the values are in $S$, so the assertions hold over $S$.
\end{proof}

\begin{lemma}\label{compare}
For distinct slopes, \eqref{res} is a well-defined symmetric form with
self-adjoint $R_\nu$-action. The quotient
$\cA_\nu=(\mathfrak I_\nu\otimes S)/\rad B_\nu$ is finite graded free over $S$.
Its completion $\widehat{\cA}_\nu$ identifies with the local standard
lattice, preserving every ideal of pairing values. On the special fibre
$\Fil^b$ is the sum of the degrees $h\ge b$. The same description holds
for $L(\psi)$ with the radical taken after specialization.
\end{lemma}
\begin{proof}
For the empty content both forms are the unit pairing. Otherwise,
by Lemma~\ref{localunit} the polynomial form is symmetric and
invariant multipliers are self-adjoint. The quotient is finite by \eqref{jetring}, torsion free by its
$S$-valued tests and graded by homogeneity. To see graded freeness,
lift a homogeneous basis modulo $t$. The lifts generate by
induction on degree, since degrees are bounded below, and they are
independent by dividing any relation by the largest common power
of $t$ and reducing.
The tests span a finite submodule of the dual of the polynomial
jet image, since $S$ is Noetherian. We may therefore take the
common kernel of a finite list before flat base change to $R$.
By Lemmas~\ref{pairunits} and~\ref{localunit}, the completed
radical is exactly the radical of the local multiplicative form.
The orthogonal projectors of Lemma~\ref{jetimage} identify the
resulting quotient with the corresponding summand of $M_R$.
For every fixed first argument $G$, Lemma~\ref{pairunits} gives
\begin{equation}\label{divcompare}
 B^{\rm mult}(G,\widehat{\cA}_\nu)
 =B_\nu(G,\mathsf u_\nu\widehat{\cA}_\nu)
 =B_\nu(G,\widehat{\cA}_\nu).
\end{equation}
Thus a fixed lift satisfies the divisibility in \eqref{jan}
for one form exactly when it does for the other.

\emph{Order on the special fibre.}
Every polynomial representative of ordinary order at least $d_0$
has homogeneous terms only in degrees $h\ge 2d_0-\tau_\nu$.
The same holds for formal representatives by \eqref{latticetop}.
Conversely, lift each homogeneous class homogeneously and realize its
jet by Proposition~\ref{wheel}, keeping lower terms zero and taking enough
terms to determine the class modulo $t$ in $L$. Restore orthogonal
factors by \eqref{norm}. For the simple quotient the same calculation
uses one fixed point per slot and the specialized radical. In
particular $M_x^{\ge d}=0$ for large $d$, by finite graded
freeness before reduction. For any nonzero $\xi$ in
\eqref{fixed}, the set being maximized contains $0$ and is bounded
above by the last nonzero order in $M_y$. Its maximum is attained,
even before any assertion about graded submodules.
\end{proof}

\section{Quiver geometry and vanishing cycles}\label{sec:geom}

The geometry will be used in two stages. We first compute an ordinary
intersection number on a smooth framed representation space. The
intersection is a morphism from the vacuum to itself. Applying
vanishing cycles preserves this morphism, and the potential restricts
the supports on which we must study the resulting operators.

\subsection{Cyclic representations and the potential}

A representation of $\Gamma$ of content $\nu$ has spaces $V_v$ of
dimension $\nu_v$ and a linear map for each arrow. We use left
modules, so $X_{\gamma_2\gamma_1}=X_{\gamma_2}X_{\gamma_1}$ means
that $\gamma_1$ is traversed first. At the framing lines $\mathbf W_s$
we introduce the maps
\[
 A_s:\mathbf W_s\longrightarrow V_{a_s},\qquad
 B_s:V_{b_s^-}\longrightarrow\mathbf W_s .
\]
Call the data \emph{cyclic} if the vectors $X_\gamma A_s(1)$ span
each space at the end of the path, allowing paths of length zero
and choosing a basis of each $\mathbf W_s$. The span of paths of
length at most $h$ stabilizes as soon as it equals the span for
$h+1$. Thus lengths at most $|\nu|$ suffice. This gives an open
condition and shows that $G_\nu=\prod_v\GL(V_v)$ acts freely there.
Choosing path bases trivializes the principal bundle over the
quotient $Y_\nu$. In particular $Y_\nu$ is smooth and, if nonempty,
has dimension
\[
 e(\nu,\nu)+(m+l)\cdot\nu-\nu\cdot\nu=D_\nu .
\]

We use a common target $X_0$ for any finite collection of dimension
vectors. Its affine coordinates are a finite generating list of
invariants
\begin{equation}\label{invs}
 \tr X_c,\qquad B_t X_\gamma A_s ,
\end{equation}
where $c$ is a nonempty directed cycle and $\gamma$ may have length
zero. The list includes all terms needed in the potential below.
Indeed, one can add a frozen vertex of dimension one and use cycle
traces \cite{LBP}. The extra change of basis is redundant because
simultaneous scalar changes at all vertices act trivially. Cutting
a cycle at every visit to the frozen vertex gives products of framed
paths. Choose generators at a componentwise upper bound for the
dimensions. Restricting to the direct sum with zero representations
expresses every smaller trace or path in the same generators.

The resulting map $\pi_\nu:Y_\nu\to X_0$ is projective. For the
character $\prod_v\det(g_v)$ the products of path determinants are
semi-invariants nonzero on the corresponding path charts. Conversely,
if the generated subrepresentation is proper, scale a complement by
$s^{-1}$ and let $s\to0$. The limit exists since the blocks from the
generated spaces to their complements vanish. The character has a
pole, so every positive semi-invariant vanishes at that point.
Within the cyclic locus two orbits related by specialization coincide,
as can be seen in a path chart at the limit. The character quotient
is therefore geometric and is projective over the affine quotient
by the relative Proj construction \cite{King}.

Let $\theta_i$ denote the sum of the vertical arrows of colour $i$,
and $X_{ij}$ the sum of the arrows from colour $j$ to colour $i$
when $i\sim j$. These operators act on the direct sums over all
spectral indices of the given colours. Put $r_{ij}=-c_{ij}$ on edges
and choose $o_{ij}=-o_{ji}\in\{1,-1\}$. Summing over \emph{ordered} adjacent
pairs, we define
\begin{equation}\label{potential}
 f_\nu^0=\sum_{i\sim j}o_{ij}\tr(\theta_i^{r_{ij}}X_{ij}X_{ji}),
 \qquad f_\nu=f_\nu^0+\sum_s\tr(B_s\theta_{i_s}A_s)=F\pi_\nu .
\end{equation}
The paths in the first trace close since $d_ir_{ij}=|b_{ij}|$.
We take $F$ linear in the chosen coordinates. The framing torus
$T=(\C^\times)^N$ changes bases in the lines, with
$z_s^0=c_1^T(\mathbf W_s)$. The weight of $B_tX_\gamma A_s$ is
$z_t^0-z_s^0$ in additive notation, so $F$ is invariant.
A second torus $D=\C^\times$ scales all outputs and all translates
of one chosen direction on each Dynkin edge, fixing the other maps.
Each summand in \eqref{potential} has $D$-weight one. In particular,
the Euler vector field for $D$ gives $f_\nu=0$ on $\crit f_\nu$.

\subsection{Jacobian relations and critical support}

Since the quotient map on the cyclic open is smooth, we may
differentiate before taking the quotient. The full equations, read
block by block in the spectral grading, are
\begin{align}
 \theta_i^{r_{ij}}X_{ij}&=X_{ij}\theta_j^{r_{ji}}
                                      &&(i\sim j),\label{sliding}\\
 \theta_{i_s}A_s&=0,\qquad B_s\theta_{i_s}=0
                                      &&(1\le s\le N),\label{frameder}\\
 \sum_{j\sim i}o_{ij}\sum_{a=0}^{r_{ij}-1}
       \theta_i^a X_{ij}X_{ji}\theta_i^{r_{ij}-1-a}
       +\sum_{s:i_s=i} A_s B_s&=0 &&(i\in I).\label{mesh}
\end{align}
For instance, variation of $X_{ji}$ pairs with
$o_{ij}\theta_i^{r_{ij}}X_{ij}+o_{ji}X_{ij}\theta_j^{r_{ji}}$.
In varying $\theta_i$ we cyclically move the varied factor to the
last position in each trace. Its $r_{ij}$ possible positions give
the inner sum in \eqref{mesh}.

\begin{lemma}\label{support}
On $\crit f_\nu$ all nonempty traces vanish, and
\begin{equation}\label{spectralbound}
 X_\gamma A_s\ne0,\quad\gamma:a_s\to(i,p)
                           \quad\Longrightarrow\quad p\ge k_s+d_i .
\end{equation}
For one framing line the critical locus is contained in the zero
fibre and is empty for all but finitely many $\nu$.
\end{lemma}
\begin{proof}
Write $d_*=\max_i d_i$ and $h_i=d_*/d_i$. The finite Dynkin types
have $|b_{ij}|=\max(d_i,d_j)$ on edges. Iterating \eqref{sliding}
$d_*/|b_{ij}|$ times gives
$\theta_i^{h_i}X_{ij}=X_{ij}\theta_j^{h_j}$.
Thus $\bigoplus_i\theta_i^{h_i}$ commutes with the path operators.
It kills the inputs by \eqref{frameder}, and cyclicity gives
\begin{equation}\label{verticalzero}
                         \theta_i^{h_i}=0 .
\end{equation}

Within any segment of constant root length, \eqref{sliding} moves
all vertical steps to the beginning. There can be none in the initial
segment of a nonzero path from an input. Horizontal steps increase
the spectral index by $|b_{ij}|$, proving the bound for such a
segment. If there are two lengths write $d_*=r d_{\rm sh}$ with
$r=2$ or $3$. The first long vertex has index at least $k_s+d_*$
and no long vertical step survives. At most $r-1$ vertical steps
survive in any short segment. A passage from a long vertex through
short vertices back to a long vertex thus increases the index by
at least
\[
                 2d_*-2(r-1)d_{\rm sh}=2d_{\rm sh}>0 .
\]
If instead the path ends in the short segment, the lower bound is
$k_s+d_*+d_*-2(r-1)d_{\rm sh}=k_s+2d_{\rm sh}$.
These estimates cover all possible terminal vertices. Rotating a
cycle that changes length to a long vertex shows that its trace
vanishes, since each excursion has strictly positive increment.
A cycle of constant length must contain a vertical step. After
sliding, a sufficiently high power of this cycle vanishes by
\eqref{verticalzero}, so its trace is zero as well.

For one line cyclicity and \eqref{spectralbound} imply
$V_{b_1^-}=0$. Thus $B_1=0$ and every coordinate of \eqref{invs}
vanishes. To prove the finiteness assertion we spell out the algebra
of the remaining equations. With $C'=C^{\mathsf T}$ we have
\[
 h_i c'_{ij}=h_j c'_{ji},\qquad
 g'_{ij}=\gcd(|c_{ij}|,|c_{ji}|)=1,\qquad
 f'_{ji}=|c'_{ji}|/g'_{ji}=r_{ij}.
\]
The correspondence with \cite[\S1.4]{GLS} is therefore
\[
\begin{array}{c|c|c}
 \text{relation} & \text{data for }(C',\diag(h_i))
                      &\text{equation here}\\ \hline
 \mathrm{(P1)}& \epsilon_i=\theta_i,\quad \epsilon_i^{h_i}=0
                      &\eqref{verticalzero}\\
 \mathrm{(P2)}& \alpha_{ij}=X_{ij}:V_j\to V_i,\quad f'_{ji}=r_{ij}
                      &\eqref{sliding}\\
 \mathrm{(P3)}& \operatorname{sgn}(i,j)=o_{ij}
                      &\eqref{mesh}\text{ with }B_1=0 .
\end{array}
\]
Here $V_j$ in the table is the sum over colour $j$. Choose the
orientation containing $(i,j)$ when $o_{ij}=1$. The exponents in
the second row explain why the transpose occurs.

Let $\Lambda$ be this generalized preprojective algebra. It is finite
dimensional by \cite[Thm.~1.7]{GLS}, since $C'$ is Dynkin. For the
input of colour $i$ use the reversed spectral grading of
\cite[\S\S3.1--3.2]{VV}, given by
\begin{equation}\label{regrade}
 V^\circ_{j,a}=V_{j,k_1+d_i-a},\qquad
 \deg X_{jh}=b_{jh},\qquad \deg\theta_j=2d_j .
\end{equation}
All relations are homogeneous. The input has degree zero and is
annihilated by $\epsilon_i$, so evaluation gives a graded surjection
of left modules
\[
    \Lambda e_i/\Lambda\epsilon_i\twoheadrightarrow V^\circ,
               \qquad [ae_i]\longmapsto aA_1(1).
\]
Its source bounds every graded dimension and has finite support.
This proves finiteness. The one-line critical locus is projective
as a closed subvariety of $\pi_\nu^{-1}(0)$.
\end{proof}

\begin{example}\label{doubletriple}
Let $i$ be short, $j$ long and $(d_i,d_j)=(1,r)$ on a rank two
diagram, $r=2$ or $3$. Take $o_{ij}=1$, $X=X_{ij}$, $Y=X_{ji}$.
Then
\[
 C=\begin{pmatrix}2&-r\\-1&2\end{pmatrix},\quad
 (h_i,h_j)=(r,1),\qquad
 f^0=\tr(\theta_i^rXY)-\tr(\theta_jYX).
\]
In the one-line case the horizontal derivatives give
$\theta_i^rX=X\theta_j$ and $Y\theta_i^r=\theta_jY$.
The long mesh term is $-YX$, and the short mesh term is
\[
 \begin{cases}
 XY\theta_i+\theta_iXY,&r=2,\\
 XY\theta_i^2+\theta_iXY\theta_i+\theta_i^2XY,&r=3.
 \end{cases}
\]
We differentiate before using $\theta_i^r=\theta_j=0$.
In type $G_2$ the most costly short segment of a nonzero excursion
has two downward steps. The spectral indices starting at a long
vertex are then $p,p+3,p+1,p-1,p+2$. In type $B_2$ the corresponding
list is $p,p+2,p,p+2$. Both attain the lower bound on the increment
allowed by the step count.
\end{example}

\subsection{Local cohomology and one-step correspondences}

We use rational constructible complexes and then extend scalars to
$\C$. Write $\Phi_f=\phi_f[-1]$ extended by zero from $f^{-1}(0)$,
so $\Phi_0$ is the identity. Put
\[
 \cK_\nu=R\pi_{\nu *}\C_{Y_\nu}[D_\nu],\quad
 \mathcal D_\nu=\Phi_F\cK_\nu,\quad
 \mathcal P_\nu=\Phi_{f_\nu}\C_{Y_\nu}[D_\nu].
\]
Here $\phi_f$ denotes ordinary Betti vanishing cycles with all
monodromy eigenspaces retained. We forget the monodromy operator.
The shift $[-1]$ makes $\Phi_f$ perverse exact and compatible with
Verdier duality on constructible complexes. Proper base change
for restriction and nearby cycles, applied to their specialization
triangle, gives
\[
       R\pi_{\nu *}\mathcal P_\nu\simeq\mathcal D_\nu,\qquad
       \supp\mathcal P_\nu\subseteq\crit f_\nu .
\]
The support assertion follows from local acyclicity at smooth
points of the function. For the framing torus the same formulas
hold on the mixed spaces, by smooth base change. For
$i:\{0\}\hookrightarrow X_0$ and a subtorus $H\subseteq T$ consider
\begin{equation}\label{cost}
 J_\nu^{\rm loc}:\mathsf H_{\nu,!}=H_H^\bullet(i^!\mathcal D_\nu)
          \longrightarrow \mathsf H_{\nu,*}=H_H^\bullet(i^*\mathcal D_\nu).
\end{equation}
By proper base change the source is cohomology with support in the
zero fibre and the target is cohomology of the restriction to that
fibre, both with coefficients in $\mathcal P_\nu$. This description
is independent of the generating list.

Order the lines as in \eqref{weights} within each orbit and choose
strictly increasing integral weights $w_s$ in a compatible total
order. On the critical locus a nonzero $B_tX_\gamma A_s$ requires
$k_t-d_{i_t}\ge k_s+d_{i_t}$ in the same orbit, by
\eqref{spectralbound}. Its weight $w_t-w_s$ is positive. The other
coordinates are zero there, so this cocharacter contracts
$\supp\mathcal D_\nu$ to zero. The contraction isomorphisms identify
\eqref{cost} with compactly supported cohomology mapping to ordinary
cohomology on $Y_\nu$ with coefficients in $\mathcal P_\nu$. They
apply equivariantly as the tori commute. Write $\mathsf H_!$ for
the direct sum over all contents.

We first construct operators on the complexes $\cK_\nu$, using the
convolution identification \cite[\S8.6]{CG}
\begin{equation}\label{ext}
 H^{\BM,H}_{D_\mu+D_\nu-j}(Y_\mu\times_{X_0}Y_\nu)
                        \simeq\Ext^j_H(\cK_\nu,\cK_\mu).
\end{equation}
On a mixed space over a smooth base of dimension $b$, both shifts
increase by $b$ and the homological index increases by $2b$.
We compose even classes on the unshifted direct images and then
shift the objects, so intermediate shifts cancel. Applying $\Phi_F$
and taking stalks or costalks gives operators compatible with
\eqref{cost}. The vacuum $\cK_0=\C_{\{0\}}$ and its equivariant
endomorphisms are fixed by $\Phi_F$.

At $v$ use the bundles
\[
 I_v=\bigoplus_{a_s=v}\mathbf W_s\oplus\bigoplus_{w\to v}V_w,\qquad
 O_v=\bigoplus_{b_s^-=v}\mathbf W_s\oplus\bigoplus_{v\to w}V_w .
\]
There is no loop at $v$. By cyclicity the incoming map $I_v\to V_v$
is onto. The incidence $P(v,\nu)$ records a cyclic extension of an
object of content $\nu$ by a kernel line $\cL$ at $v$, killed by
all outgoing arrows and outputs. Its points over $Y_\nu$ are quotient
lines of $\ker(I_v\to V_v)$. In fact, quotient $I_v$ by the kernel
of such a line quotient and let the outgoing maps factor through
$V_v$. The new path vectors span the unchanged spaces since the
extension is an isomorphism there. The incoming map then generates
the enlarged space. This construction and the inverse work over
families. Traces and framed paths are unchanged, so the incidence
defines a correspondence over $X_0$.

Write $F_{v,a}$ for this correspondence decorated by $c_1(\cL)^a$,
$a\ge0$, and $E_{v,a}$ for its transpose. Put $c=\rk I_v$,
$o=\rk O_v$ and $n=\nu_v$. The dimension increment is
$c+o-2n-1$ and the projective fibre has dimension $c-n-1$ when
nonempty. Thus both operators have degree
\[
 D_{\nu+v}-D_\nu-2(c-n-1)+2a=1-p_v(\nu)+2a .
\]
Together with tautological Chern classes and content projections
they generate the algebra denoted by $\mathcal B$.

\subsection{The intersection formula}

\begin{theorem}\label{flags}
For a decorated word $(\vb,g)$ with polynomial $G=[\vb;g]$, let
$\mathsf F_{\rm bare}(G)$ be the successive creations applied to
the vacuum with decoration $g$ in the line classes. Extend this
notation linearly, retaining the chosen word expression. The flag
is proper over zero. Put
$\mathsf F_{\rm norm}(G)=(-1)^{l\cdot\nu}\mathsf F_{\rm bare}(G)$.
After $z_s^0=\lambda_s t$ one has, before and after applying $\Phi_F$,
\begin{equation}\label{flagsign}
 \mathsf F_{\rm bare}(G')^{\rm tr}\mathsf F_{\rm norm}(G)
                         = B_\nu(G,G')\,\one_0 .
\end{equation}
For a homogeneous word polynomial of ordinary degree $d$ the corresponding flag has
degree $2d-\tau_\nu$.
\end{theorem}
\begin{proof}
The tower of projective bundles starting at the vacuum is proper.
In a splitting of its flag, arrows carry slot $b$ only to slots
later than $b$ and every output is zero. In particular all the
invariants \eqref{invs} vanish.

\emph{Pushforward of the first flag.}
Use $u_a$ for the first Chern class of the line in slot $a$.
On the full flag bundle before imposing the arrow conditions, the
normal and relative tangent factors are given by
\[
\begin{array}{l|c|c}
 \text{block or direction}&\text{condition}&\text{Euler factor}\\ \hline
 b\to a\text{ along an arrow}&a<b&(u_a-u_b)^{E(v_b,v_a)}\\
 a\to\mathbf W_s&b_s^-=v_a&z_s^0-u_a\\
 \text{relative flag tangent}&a<b,\ v_a=v_b&u_a-u_b .
\end{array}
\]
The first two rows give independent linear conditions in an adapted
basis before cyclic open restriction. The last row follows by moving
the later subline towards the earlier quotient. Integration along
the full flags divides by this last Euler class and sums over all
assignments of the roots at each vertex. There are
$\prod_v\nu_v!$ assignments, one per permutation, with no averaging.
Slots of the same colour at different spectral indices belong to
different flag varieties. The sign $(-1)^{l\cdot\nu}$ changes every
output factor to $u_a-z_s^0$. Thus, forgetting support, we obtain
\begin{equation}\label{flagpoly}
                       G(\ub)\prod_a L_{v_a}(u_a)
\end{equation}
in $H_H^\bullet(Y_\nu)$ by \eqref{words}.

\emph{Integration on the second flag.}
Relabel the roots in the order of the second word. For a quotient
line with Chern class $u$ of a bundle with roots $\xi_j$, integration
of $h(u)$ gives $[u^{-1}]_\infty h(u)/\prod_j(u-\xi_j)$, by the
projective bundle formula. At stage $b$ the bundle is the kernel of
the incoming surjection on the previous stage. Its inverse Chern
polynomial is
\[
 \frac{\prod_{a<b,\,v_a=v_b}(u_b-u_a)}
 {M_{v_b}(u_b)\prod_{a<b}(u_b-u_a)^{E(v_a,v_b)}} .
\]
The numerator comes from the old quotient and the denominator
from the framing inputs and incoming arrows. If the kernel has
rank zero the coefficient of $u_b^{-1}$ vanishes, as required.
Integrating from the last stage back makes each $u_b$ large relative
to the preceding roots. The resulting nested expansion is precisely
\eqref{res}. Both pushforwards are polynomial over $S_T$.
For the first, alternating the numerator cancels each same-vertex
Vandermonde. For the second, expansion at infinity of a monic
Chern polynomial uses only its coefficients. Thus the computation
takes place in $\End_T^\bullet(\cK_0)=S_T$, and substitution
$z_s^0=\lambda_s t$ gives the equality over $S$ without inverting
$t$ or any difference of framing classes. The vacuum is supported
on $F^{-1}(0)$, where applying $\Phi_F$ to a complex supported
there acts as the identity. This proves the asserted equality of
the two composites.

Finally, let $\nu_{<b}=\sum_{a<b}v_a$. The degree contribution of
the undecorated steps is
$|\nu|-p\cdot\nu+\sum_{a<b}(E(v_b,v_a)-E(v_a,v_b))$,
by summing $1-p_{v_b}(\nu_{<b})$. Adding $2\deg g$ and using
$2\sum_{a<b}\delta_{v_av_b}=\nu\cdot\nu-|\nu|$
gives $2d-\tau_\nu$.
\end{proof}

\begin{example}\label{twostep}
Take two inputs at the same vertex $v$, no outputs there, and
$\nu=2v$. Write $M(u)=(u-z_1^0)(u-z_2^0)$. There is no arrow from
$v$ to itself. The first quotient line varies in $\mathbb P^1$
and the second is forced. For $g=1$ the pushforward is zero,
whereas for $g=u_1$ it is
\[
  \frac{u_1}{u_1-u_2}+\frac{u_2}{u_2-u_1}=1.
\]
Pairing the latter word with itself gives
\[
 [u_1^{-1}u_2^{-1}]\frac{u_1(u_2-u_1)}{M(u_1)M(u_2)}
             =[u_1^{-1}]\frac{u_1}{M(u_1)}=1 .
\]
In particular a division by $2!$ in the symmetrization would give
the wrong intersection number.
\end{example}

\section{The integral geometric realization}\label{sec:several}

Our aim is to identify a map of free modules over $S=\C[t]$.
For a fixed sector the two modules on the geometric side are
the costalk and the stalk of the same vanishing-cycle complex.
On the shuffle side they are the additive lattice and its dual.
Theorem~\ref{integral} identifies the two maps for every direction
with distinct slopes. In particular it applies at the exceptional
directions of Section~\ref{sec:examples}, before any Lefschetz
condition is imposed.

There are two issues of rank and index. A summand invisible to the
flags would obstruct equality of ranks. We exclude this for one
framing line by a commutator calculation, and pass to several lines
by hyperbolic localization. To compute the index, we compare the
degrees of an explicit family of integral flags with the degrees
of generators of the equivariant costalk.

\subsection{The local commutator}

We compute with bare correspondences before taking vanishing cycles.
The local model for varying $\dim V_v$ uses fixed vector spaces
$I,O$ of dimensions $c,o$ and the affine space $A_v=\Hom(I,O)$.
For $0\le n\le c$ put
\[
 T_n=\{(D',K)\in A_v\times\Gr(c-n,I):D'(K)=0\}.
\]
Take $T_n=\varnothing$ otherwise. This is a vector bundle over the
Grassmannian, projective over $A_v$. The elementary incidence
records $K_{n+1}\subset K_n\subset\ker D'$ with line $K_n/K_{n+1}$.
Use $G=\GL(I)\times\GL(O)$, and denote the roots of its diagonal
torus by $x_1,\ldots,x_c$ and $y_1,\ldots,y_o$.

\begin{lemma}\label{detectgrass}
The $G$-equivariant Borel--Moore homology of
$T_n\times_{A_v}T_n$ is torsion free over $H^\bullet(BG)$.
A convolution class there is determined by its matrix on localized
torus-equivariant cohomology of $T_n$.
\end{lemma}
\begin{proof}
Stratify pairs by $\dim(K_1\cap K_2)$. Over each orbit of pairs
of subspaces the fibre is $\Hom(I/(K_1+K_2),O)$. Splitting $I$ into
the intersection, two complements in the $K_i$ and a complement of
their sum exhibits the stabilizer as an extension of a product of
general linear groups by a unipotent group. It contains a maximal
torus of $G$. The equivariant homology of the stratum, up to an
even shift by smooth duality, is the cohomology of this stabilizer.
It embeds in the polynomial ring of the maximal torus with the
usual $H^\bullet(BG)$-action. Thus each stratum is even and torsion
free. Upper bounds on the codimension of the intersection give a
closed filtration, and the localization sequences split into short
exact sequences by parity. This proves the first assertion by
induction. Restriction to the torus is injective over characteristic
zero, and passage to its fraction field loses no class by torsion
freeness and change of groups. The fixed pairs have $D'=0$ and
are indexed by two coordinate quotients. After localization their
classes act as matrix units times nonzero tangent Euler factors,
proving the assertion.
\end{proof}

\begin{lemma}\label{comm}
For $w\ne v$, $[E_{w,a},F_{v,b}]=0$. On content $\nu$, with
$n=\nu_v$ and $o=\rk O_v$, one has
\begin{equation}\label{com}
 [E_{v,a},F_{v,b}]
  =(-1)^{n+o}[u^{-1}]_\infty\,u^{a+b}
   \frac{\prod_{\eta\in O_v}(u-\eta)}{\prod_{\xi\in I_v}(u-\xi)} .
\end{equation}
The products run over Chern roots and the right side acts by
multiplication.
\end{lemma}
\begin{proof}
\emph{Different vertices.}
In the upper convolution the middle object contains kernel lines
at $v$ and $w$. The two end objects are its quotients by the separate
lines. Quotienting by their direct sum gives the common quotient
of the lower convolution. Conversely, form the fibre product of
the end objects over the common quotient. Path vectors span this
product since they span both end objects and, at each vertex, at
least one projection is an isomorphism. These operations commute
with base change since the maps are vector bundle quotients.
They identify the two incidence schemes and their decorated lines.

For the lower convolution both projections to the common quotient
are smooth projective bundles wherever nonempty. For the upper
convolution first choose the two lines in the middle object. In
bases adapted to the lines, incidence at a vertex $z$ sets to zero
the columns of the maps from its chosen line to $O_z$. These are
$\rk O_z$ independent scalar equations. The two sets use disjoint
columns because their sources differ. For an arrow $v\to w$ all
entries from the $v$-line, including its component in the $w$-line,
are imposed once, in the $v$-equations alone. Thus the codimensions
add, even along flags containing both lines. This computation takes
place before restriction to a cyclic open and free quotient, which
preserve the regular intersections. Both refined intersections
give the fundamental class of the identified scheme.

\emph{The same vertex in the local model.}
At a fixed point of $T_n$ write $A$ for the set of $n$ indices of
the quotient $I/K_n$. For $j\notin A$ the matrix entries for
creation from $A$ to $A\cup\{j\}$ and the reverse return are
\begin{equation}\label{grassentries}
 x_j^b\frac{\prod_h(y_h-x_j)}{\prod_{i\in A}(x_i-x_j)},
 \qquad
 \frac{x_j^a}{\prod_{m\notin A\cup\{j\}}(x_j-x_m)} .
\end{equation}
Indeed, over the larger quotient the incidence chooses a subline
and kills its map to $O$. The normal roots are $y_h-x_j$, while
the tangent roots for moving the subline are $x_i-x_j$. Over the
smaller quotient one chooses a quotient line of $K_n$, with tangent
roots $x_j-x_m$. This accounts for both denominators.

For an exchange $i\in A$, $j\notin A$, put
$A'=A\setminus\{i\}$ and $B'=\{1,\ldots,c\}\setminus(A\cup\{j\})$.
The two products of entries are both
\[
 \frac{x_i^a x_j^b\prod_h(y_h-x_j)}
 {(x_i-x_j)\prod_{k\in A'}(x_k-x_j)\prod_{m\in B'}(x_i-x_m)} .
\]
For a diagonal term with $j\notin A$ creation comes first and the
sign after reordering the factors is $(-1)^{n+o}$. For $j\in A$
return comes first and the sign is $(-1)^{n-1+o}$. Subtracting
therefore gives, independently of $A$,
\[
 (-1)^{n+o}\sum_{j=1}^c
 \frac{x_j^{a+b}\prod_h(x_j-y_h)}{\prod_{m\ne j}(x_j-x_m)} .
\]
Indeed the summands above are the residues at $u=x_j$ of the
rational function on the right of \eqref{com}, with the common
sign taken out. The polynomial part at infinity contributes nothing
to $[u^{-1}]_\infty$. At $n=0$ only creation followed by return
occurs, and at $n=c$ only return followed by creation occurs,
with the minus sign from the commutator. If $c=0$, both sides
vanish.
Lemma~\ref{detectgrass} proves the identity of convolution classes
before localization.

\emph{Compression of a vertex.}
Fix bases away from $v$. The incoming surjection identifies
$V_v=I_v/K_n$, and its composite with the outgoing map is
$D':I_v\to O_v$. A block of $D'$ records one passage through $v$,
including passages beginning at an input or ending at an output.
Keep all coordinates not incident to $v$. Replacing each passage
by the corresponding block gives the path vectors at the remaining
vertices, and expands back uniquely at the level of path expressions.
Generation there imposes an open condition on $D'$ and the remaining
coordinates, independent of $n$. Together with incoming surjectivity
it is equivalent to cyclicity.

Denote this open by $\widetilde B$ and the remaining change-of-basis
group by $H'=\prod_{w\ne v}\GL(V_w)$. Compressed path bases show
that the action is free. Its quotient $B$ is separated by the
same cyclic quotient construction as above, now allowing direct
framing blocks. With $\nu_v=n$ we obtain
\[
 Y(n)=(\widetilde B\times_{A_v}T_n)/H'\longrightarrow B .
\]
This is projective, being a closed subvariety of a relative
Grassmannian. The incidence is the pullback and descent of the
local incidence. The projection $\widetilde B\to A_v$ is smooth,
since it is the restriction of an affine-space projection to an
open subset. In particular the transition to the compressed model
introduces no excess intersection class. Each trace and framed path factors through $B$
by compression, rotating a cycle to start away from $v$ if necessary.
As $B$ is separated over $X_0$, products over $B$ embed as closed
subvarieties in products over $X_0$.

\emph{Descent of the intersection.}
Restriction of equivariance, adjoining the remaining affine
coordinates and restricting to the open commute with convolution
by smooth base change for the diagonal intersection and proper
base change for the end projection. To see the free descent
explicitly, take an open free approximation $E$ for $H'$ and put
$B'=E\times^{H'}\widetilde B$. For a middle variety $Y(m)$ the
square
\[
 \begin{array}{ccc}
 Y'(m)=B'\times_B Y(m)&\xrightarrow{\rho_m}&Y(m)\\
 \downarrow&&\downarrow\\
 B'&\xrightarrow{\rho}& B
 \end{array}
\]
is Cartesian. The horizontal maps are smooth with fibre $E$ and
the vertical maps are projective. The same square holds for all
products over the base. For consecutive classes $b,b'$ use
$\rho^*$ also for the induced smooth pullbacks on the products.
The refined diagonal pullback satisfies
\[
 \Delta_{Y'(m)}^!(\rho^*b\boxtimes\rho^*b')
       =\rho^*\Delta_{Y(m)}^!(b\boxtimes b').
\]
Indeed, factor the diagonal first over $Y(m)$. Smooth base change
gives the pulled-back intersection, followed by the fibre diagonal
which takes $[E]\boxtimes[E]$ to $[E]$. Factoring instead over
$E/H'$ gives the equivariant intersection, by functoriality of
refined pullbacks for the two diagonal factorizations. Proper
pushforward to the end factors commutes with these pullbacks.
The homological shift is $2\dim E$ before the Borel normalization
and $2\dim E-2\dim(E/H')=2\dim H'$ afterwards, exactly the
dimension change for the free quotient. The same argument works
over a framing torus approximation. Finally the proper inclusions
of the products over $B$ into those over $X_0$ preserve the
composites by the projection formula. This proves \eqref{com}
in \eqref{ext} and therefore after $\Phi_F$.
\end{proof}

\subsection{One framing line and singular vectors}

Work nonequivariantly with one input. Lemma~\ref{support} gives
finite total dimension, and $J^{\rm loc}$ is an isomorphism since
the support on $X_0$ is contained in the origin. When applying
\eqref{com} successively we can choose a single ambient target by
including all the finitely many contents with nonzero vanishing
cycles and their one-step neighbours. Every composite through a
zero sector vanishes after applying $\Phi_F$. We call a vector in one sector
\emph{singular} here if it is nonzero and all $E_{v,a}$ kill it.
The argument uses no identification of the geometric operators
with quantum loop generators.

\begin{lemma}\label{singdom}
The monomial $\psi\prod_v A_{i,x_v}^{-\nu_v}$, with $v=(i,j)$,
of every singular sector is dominant.
\end{lemma}
\begin{proof}
Let $n_{i,a}$ be the exponent of $Y_{i,q^a}$ in the monomial.
On a fixed colour and residue class modulo $2d_i$ put
$S_j=\sum_{h\ge0}p_{(i,j-2hd_i)}(\nu)$. Then
\begin{equation}\label{telescopesing}
 p_{(i,j)}(\nu)=n_{i,j-d_i}-n_{i,j+d_i},
 \qquad S_j=-n_{i,j+d_i}.
\end{equation}
For clarity, $A_{h,q^a}^{-1}$ contributes negative factors at
$(h,a\pm d_h)$ and, for $i\sim h$, positive factors at the indices
$a-|b_{ih}|+d_i,a-|b_{ih}|+3d_i,\ldots,a+|b_{ih}|-d_i$.
Taking the difference of exponents leaves the incoming and outgoing
endpoints in \eqref{tau}. The framing factors give $p_v$.
The second equality follows by telescoping from below.

If some exponent is negative, choose the first $j$ in this class
with $S_j>0$. Put $v=(i,j)$ and $b_0=p_v(\nu)=S_j-S_{j-2d_i}>0$.
The rational function in \eqref{com} starts with $u^{-b_0}$,
with coefficient one. This remains true after each creation at
$v$, since $I_v,O_v$ do not involve $V_v$. Starting with the
singular vector $\xi_0$, put $\xi_h=F_{v,h-1}\xi_{h-1}$ for
$1\le h\le b_0$. Then
\[
 E_{v,b_0-h}\xi_h=(-1)^{\nu_v+h-1+\rk O_v}\xi_{h-1}.
\]
For $0\le b\le h-1$ the series in the commutator with
$F_{v,b}$ starts in degree
$(b_0-h)+b-b_0=b-h$ in $u$, and the subsequent powers are lower.
Thus only $b=h-1$ contributes at $u^{-1}$. The remaining return kills $\xi_0$.
Consequently each $\xi_h$ is nonzero.

At $\nu'=\nu+b_0v$ the entry $p_{(i,j-2d_i)}$ increases by $b_0$
and the entries strictly below it are unchanged. In particular
\[
 S_{j-2d_i}(\nu')=S_{j-2d_i}(\nu)+b_0=S_j(\nu)>0 .
\]
All returns at indices at or below $j-2d_i$ on this colour still
kill $\xi_{b_0}$, by the different-vertex commutator. These are
all the returns needed for the next step. The first positive sum
therefore moves down by $2d_i$ at each iteration, while the total
dimension of the content strictly increases. This contradicts
finite support. Only nonzero sectors and their one-step neighbours
enter the calculation.
\end{proof}

\begin{lemma}\label{onlyvacuum}
With $\psi=Y_{i_0,q^k}$, the vacuum is the only nonzero sector
with dominant monomial.
\end{lemma}
\begin{proof}
For $\nu\ne0$ cyclicity requires the input vertex to occur, so
$M_0=\max_{\nu_{(i,j)}>0}(j+d_i)\ge k+2d_{i_0}>k$.
At a vertex attaining this maximum there is a negative factor
at index $M_0$. No positive neighbour factor can cancel it, since
the greatest possible index contributed by $A_{h,q^a}^{-1}$ to a
neighbour $i$ satisfies
$a+|b_{ih}|-d_i<a+d_h\le M_0$.
The framing factor has smaller index as well.
\end{proof}

\begin{proposition}\label{fundamental}
For one framing line the nonequivariant costalk is generated by
flags. It is the graded simple quotient of Lemma~\ref{compare}
and has parity $\tau_\nu$ on content $\nu$.
\end{proposition}
\begin{proof}
Verdier duality pairs the costalk with the stalk, identified here
by $J^{\rm loc}$. The transpose of a creation is its return up to
a shift sign. Thus the orthogonal complement of the span of flags
is stable under all returns and splits by content. It contains no
vacuum vector, since the empty flag pairs with itself to one.
A nonzero component of least size would be singular, contradicting
Lemmas~\ref{singdom} and~\ref{onlyvacuum}. Hence flags span.
Theorem~\ref{flags} at $t=0$ and nondegeneracy now identify the
relations among the flags with the radical of the specialized
form. The degree $2d-\tau_\nu$ gives the parity.
\end{proof}

\subsection{The attracting decomposition}

Keep the parameters independent in
$S_T=H_T^\bullet(pt)=\C[z_1^0,\ldots,z_N^0]$. A superscript $(s)$
denotes the one-line construction for the $s$th input and output.
In \eqref{bb} and \eqref{split} the factors
$\mathsf H^{(s)}_{\nu^s,!}$ are ordinary, nonequivariant costalks.
For $\nu=\sum_s\nu^s$ put
$p^{(s)}=a_s-b_s^-$, $e_{sr}=e(\nu^s,\nu^r)$ and
\begin{align}
 \sigma(\nu^\bullet)&=\sum_{s<r}
      (p^{(s)}\cdot\nu^r+e_{sr}-\nu^s\cdot\nu^r),\label{sigma}\\
 \Delta(\nu^\bullet)&=2\sigma(\nu^\bullet)-\tau_\nu+
                       \sum_s\tau^{(s)}_{\nu^s}.\label{delta}
\end{align}
A grading shift $\langle h\rangle$ raises degrees by $h$.

\begin{lemma}\label{hyperbolicbetti}
Let $Y$ be a smooth quasi-projective complex variety with a
$\G$-action, covered near its fixed locus by invariant linear
charts. Let $f:Y\to\mathbb A^1$ be invariant. For an open and
closed part $Y^0$ of the fixed locus, let $A$ be its locally closed
attracting set, with inclusion $j^+$ and limit map $q^+$.
Write $f_{\rm fix}=f|_{Y^0}$ and use a subscript $0$ for the
restriction of a map to zero fibres. For all integers $d$ there
is an isomorphism of rational constructible complexes
\[
 Rq^+_{0!}(j^+_0)^*\Phi_f\Q_Y[d]
 \simeq \Phi_{f_{\rm fix}} Rq^+_!(j^+)^*\Q_Y[d].
\]
Here we view both sides on $f_{\rm fix}^{-1}(0)$.
\end{lemma}
\begin{proof}
We apply \cite[Thm.~3.7, (3.24)]{Des} to the morphism
$[Y/\G]\to\mathbb A^1$ induced by $f$, with trivial action
on the target. This is a finite-type quotient stack over $\C$
with affine stabilizers and a separated variety atlas. The constant complex
has a genuine equivariant structure and hence descends to the
stack. The specialization system here is ordinary vanishing
cycles, as specified before \cite[Lem.~3.8]{Des}. More precisely,
\cite[(4.10)--(4.11)]{Des} identifies the Betti nearby cycles on
schemes and constructs the specialization triangle
$i_0^*\to\psi_f\to\phi_f\to i_0^*[1]$, with $i_0$ the zero-fibre
inclusion. The extra normalization $[-1]$ occurs on both sides.
We take Betti coefficients and forget monodromy.

The component of the graded stack labelled by
the identity homomorphism $\G\to\G$ over $Y^0$ is $[Y^0/\G]$.
The corresponding filtered stack is $[A/\G]$. In fact a filtered
point consists of an equivariant line bundle on $\mathbb A^1$
with the specified character at zero and an equivariant map from
its frame bundle to $Y$. Locally on the parameter base, a frame
at zero lifts to a homogeneous frame by graded Nakayama. Indeed,
over an affine parameter space the cokernel of a homogeneous lift
is finitely generated and graded over a polynomial ring in the
coordinate of $\mathbb A^1$. Its reduction at zero vanishes, so
the extremal-degree argument forces the cokernel to vanish. The
surjection between line bundles is an isomorphism. A change
of homogeneous frame is constant along $\mathbb A^1$, since an
invertible function of degree zero comes from the base. In such a
frame the map is determined by its value at one, whose orbit must
have a limit at zero. In an invariant chart about the limit, a
coordinate of weight $m$ along the orbit is $a z^m$, with $z$ the
coordinate on $\mathbb A^1$. Extension over zero forces $a=0$
for $m<0$, also over a nonreduced parameter base. The condition
therefore cuts out the attracting scheme in families. Evaluation
at one gives $j^+$ and evaluation at zero gives $q^+$.

The inverse image of the specified graded component under the
limit map is exactly this filtered component. The square formed
by $q^+:A\to Y^0$ and $[A/\G]\to[Y^0/\G]$ with their atlases is
Cartesian, and remains so on the zero fibres. Pull back the first
isomorphism of \cite[(3.24)]{Des} along the atlas of the graded
component. Base change for $!$ and smooth pullback of vanishing
cycles give the two sides of the assertion. Ordinary pullbacks
along both atlases introduce no dimension shift.
\end{proof}

\begin{proposition}\label{attract}
The nonequivariant costalk has the graded dimensions of
\begin{equation}\label{bb}
 \bigoplus_{\sum_s\nu^s=\nu}
 \left(\bigotimes_s\mathsf H^{(s)}_{\nu^s,!}\right)
                                   \langle\Delta(\nu^\bullet)\rangle .
\end{equation}
Only finitely many contents occur. The cohomology in content $\nu$
is concentrated in degrees congruent to $\tau_\nu$ modulo two.
\end{proposition}

\begin{proof}
\emph{Fixed points and their attracting sets.}
Use the cocharacter $\chi$ with strictly increasing integral weights
$w_s$ introduced after \eqref{cost}. This cocharacter is chosen
independently of the deformation direction. At a fixed point the
compensating change of basis is unique by cyclicity. It gives
weight $w_s$ to each path vector from $\mathbf W_s$. Since these
weights are distinct, all maps split by the input labels, and each
summand is cyclic with its own input. Conversely a direct sum of
such data is fixed. The fixed part with labelled dimensions
$\nu^\bullet$ and the potential on it are
\[
 Y^0=\prod_sY^{(s)}_{\nu^s},\qquad f_{\rm fix}=\sum_s f_s .
\]
The locus $Y_\nu^+$ admitting a limit as the cocharacter tends to
zero is the inverse image under $\pi_\nu$ of the nonnegative
weight subspace of $X_0$. One implication follows from equivariance,
the other from properness applied to the orbit map.
Lemma~\ref{support} gives $\supp\mathcal P_\nu\subseteq Y_\nu^+$.

For each fixed point choose path bases closed under initial
subpaths. Start with independent input vectors and repeatedly
adjoin independent images of already chosen vectors under arrows.
The associated chart is invariant, and if a limit lies in it then
so does the original point. Each chosen vector specifies an input
or arrow column in this basis. Conversely once these columns have
their prescribed entries the remaining matrix entries are free.
An entry from label $s$ to label $r$ has weight $w_r-w_s$, where
the source or target may be a framing line. Thus the attracting
stratum $j^+:A\hookrightarrow Y_\nu$ over $Y^0$ is given locally
by setting all negative entries to zero. The limit map
$q^+:A\to Y^0$ retains only the weight zero entries. Its fibres
are affine spaces of dimension
\begin{equation}\label{attractrank}
 r_+=\sum_{s<r}
 (a_s\cdot\nu^r+b_r^-\cdot\nu^s+e_{sr}-\nu^s\cdot\nu^r).
\end{equation}
The first three terms count input, output and arrow coordinates.
For each selected path vector of label $s$ at $v$ its prescribed
column removes $\nu_v^r$ entries of label $r$, giving the subtraction.
No critical equation has been imposed in this count.

At vertex $v$ the path vectors from inputs with labels $r\ge s$
span a space of dimension $\sum_{r\ge s}\nu_v^r$. Indeed the
triangular form prevents these paths from acquiring lower labels,
and the chosen basis realizes the stated rank. The tuple of ranks
determines the labelled dimensions. Componentwise upper bounds on
these ranks are closed conditions, by the finite path bound.
There are finitely many rank tuples. Each lower set is a finite
union of principal lower sets, hence defines a closed subset of
$Y_\nu^+$. A linear ordering extending the componentwise order,
smaller ranks first, thus gives a closed filtration. By the
contraction description following \eqref{cost} and the support
in $Y_\nu^+$, its compactly supported cohomology with coefficients
in $\mathcal P_\nu$ computes the ordinary costalk. The contribution
of $A$ to the first page is
\[
 H_c^\bullet\bigl(f_{\rm fix}^{-1}(0),
                 Rq^+_{0!}(j^+_0)^*\mathcal P_\nu\bigr).
\]

\emph{Hyperbolic localization.}
The identity $f_\nu j^+=f_{\rm fix}q^+$ follows from invariance and
passage to the limit. Subscripts zero in the next display denote
the restrictions to the respective zero fibres of the functions.
We use
\begin{equation}\label{hyperbolic}
 \begin{aligned}
 Rq^+_{0!}(j^+_0)^*\mathcal P_\nu
 &\simeq \Phi_{f_{\rm fix}}Rq^+_!(j^+)^*\C_{Y_\nu}[D_\nu]\\
 &\simeq \Phi_{f_{\rm fix}}\C_{Y^0}[D_\nu-2r_+] .
 \end{aligned}
\end{equation}
For the first isomorphism apply Lemma~\ref{hyperbolicbetti}
to $Y_\nu$ and $f_\nu$. The path charts give the invariant linear
charts required there, and the filtration by ranks gives the
locally closed attracting strata. The second isomorphism follows
by compact integration along the locally trivial affine fibres.
Their complex orientation trivializes the top compact cohomology.
In Hodge notation this step also contributes a Tate twist
$(-r_+)$. Here we use only Betti degrees and parity. The weight
arguments in Sections~\ref{sec:matrix} and~\ref{sec:lefschetz}
are applied independently of this decomposition.

\emph{Degrees and parity.}
Each $f_s$ is of weight one for $D$. Thus all its critical values
are zero. The critical locus of the sum lies in the product of the
individual zero fibres, where the Sebastiani--Thom isomorphism
\cite{Massey} for $\Phi=\phi[-1]$ identifies the last complex of
\eqref{hyperbolic} with
\[
 \left(\boxtimes_s\mathcal P^{(s)}_{\nu^s}\right)
                [D_\nu-2r_+-\textstyle\sum_s D^{(s)}_{\nu^s}] .
\]
Compact cohomology and the K\"unneth formula give the tensor
product in \eqref{bb}. Expanding the quadratic terms in $D_\nu$
yields the degree shift
\[
 \begin{aligned}
 2r_+-D_\nu+\sum_s D^{(s)}_{\nu^s}
 &=\sum_{s<r}\bigl(p^{(s)}\cdot\nu^r-p^{(r)}\cdot\nu^s
                                     +e_{sr}-e_{rs}\bigr)\\
 &=\Delta(\nu^\bullet).
 \end{aligned}
\]
By Proposition~\ref{fundamental} the parity of this summand is
$\Delta(\nu^\bullet)+\sum_s\tau^{(s)}_{\nu^s}\equiv\tau_\nu\bmod 2$.
Every differential for the closed filtration raises total degree
by one. Thus the spectral sequence degenerates and the graded
dimensions add. Finiteness follows from Lemma~\ref{support}
applied to each factor.
\end{proof}

\begin{corollary}\label{formality}
The equivariant costalk and stalk in \eqref{cost} are graded free
over $S_T$. They commute with restriction to a cocharacter and to
the origin.
\end{corollary}
\begin{proof}
The stalk has the same parity as the costalk by Verdier duality.
For either functor the Borel spectral sequence has second page
the tensor product of $S_T$ with the corresponding nonequivariant
group, since $BT$ is simply connected. This page is concentrated
in one total parity and hence equals the limiting page. Lift
homogeneous fibre bases via the edge map. Their $S_T$-multiples
give a free basis because the induced filtered map is an isomorphism
on associated gradeds and the filtration in each degree is finite.
On restriction to a cocharacter the same lifts again restrict to
the chosen fibre bases, so the identical argument proves base
change. At the origin one recovers the fibre bases themselves.
\end{proof}

For arbitrary complex slopes, restriction to a line will mean
extension of scalars $S_T\to S$, $z_s^0\mapsto\lambda_s t$.
This is a definition for nonintegral slopes. By
Corollary~\ref{formality} it agrees with the geometric restriction
for integral weights. In the rest of this section
$\mathsf H_{\nu,!}$ and $\mathsf H_{\nu,*}$ denote the two graded
free $S$-modules so obtained. Their natural map is denoted by
$J_\nu^{\rm loc}$ as in \eqref{cost}.

\subsection{Separation of the moving points}

Assume from now on that the slopes are pairwise distinct and put
$K_0=\C(t)$. A cluster assignment attaches a label $s$ to every
slot $a$ and expands it at $u_a=\lambda_s t$ in the coordinate
$\xi_a=u_a-\lambda_s t$. Two assignments related by permutations
at each vertex give the same tuple of contents $\nu^\bullet$.

\begin{lemma}\label{sep}
Expansion at the moving points followed by the one-line radical
quotients gives an isomorphism
\begin{equation}\label{split}
 \cA_\nu\otimes_S K_0\simeq
 \bigoplus_{\sum_s\nu^s=\nu}
 \bigotimes_s\big(\mathsf H^{(s)}_{\nu^s,!}\otimes_\C K_0\big).
\end{equation}
\end{lemma}
\begin{proof}
In the finite jet ring \eqref{jetring} over $K_0$, the distinct
linear factors of $A(X)$ are comaximal. We can thus prescribe test
decorations independently for all labelled assignments. For a
fixed assignment the wheel substitutions through the chosen
centres lie wholly inside one cluster. Proposition~\ref{wheel} identifies
the local wheel conditions with the corresponding one-line
conditions in the variables $\xi_a$. More explicitly, for a wheel
in one block expand the polynomial in the remaining variables.
Each coefficient satisfies that wheel. Doing this successively in
all blocks gives the tensor product of their wheel spaces, with
symmetry at each vertex inside each block.

In the nested residue computation of \eqref{res} each slot takes
a framing pole or a pole inherited from an earlier slot. Group
these choices by the resulting centres. Within a cluster the
relative order of the iterated residues is unchanged by translation.
Between two distinct clusters every difference has nonzero constant
term over $K_0$, and the framing factors from the other lines are
units as well. Absorb their product into the test decoration by
finite Taylor expansion. The tests are then linear combinations
of products of the one-line tests. Indeed, after expanding all cross-cluster
units, each term up to the jet bound is a product of polynomials
in the separate clusters. Residues involving disjoint sets of
variables then commute. Conversely any product occurs
by concatenating the test words, using interpolation to cancel
the units and to suppress all other assignments. Since the
one-line pairings are nondegenerate on their radical quotients,
the common kernel of all these expansions is exactly the radical
of $B_\nu$ over $K_0$.

To prove surjectivity choose one word in each factor and concatenate
the words. Before symmetrizing, prescribe at the chosen labelled
assignment the product of the decorations divided by the
cross-cluster factors of \eqref{words}. Prescribe zero at the other
assignments. If jets through $\xi_a^{h-1}$ in each slot suffice for
the one-line quotients, interpolate through total degree
$|\nu|(h-1)+\sum_v\binom{\nu_v}{2}$. The extra degrees compensate
for all possible Vandermonde divisions. The surviving terms give
exactly the internal symmetrizations, hence the desired pure tensor.
Proposition~\ref{fundamental} identifies the one-line quotients
with the indicated costalks.
\end{proof}

\subsection{The index of the flag lattice}

\begin{lemma}\label{latticebasis}
Let $L$ be a finite graded free $S$-module with a homogeneous basis
of degrees $h'_1,\ldots,h'_m$. Suppose $x_1,\ldots,x_m\in L$
are homogeneous of degrees $h_1,\ldots,h_m$, form a basis over
$K_0$, and satisfy $\sum_j h_j=\sum_i h'_i$. Then the $x_j$ form
an $S$-basis of $L$.
\end{lemma}
\begin{proof}
The coefficient in row $i$ and column $j$ has degree $h_j-h'_i$
when nonzero. The determinant is nonzero over $K_0$ and homogeneous
of degree $\sum_jh_j-\sum_i h'_i=0$ over $S$. Hence it belongs to
$\C^\times$.
\end{proof}

For each tuple with nonzero summand in \eqref{bb} choose homogeneous
polynomial word lifts $G_s$ of a one-line basis in each block,
allowing linear combinations of words. For the factors with
$\nu^s=0$ take the empty word. The remaining basis elements can be
chosen homogeneous in the slot variables alone, since the
one-line quotient here is taken at the origin. Translate their variables
to $u-\lambda_s t$ and apply the blocks in the order $N,\ldots,1$,
keeping their internal orders. Multiply the decoration of block $s$
by
\begin{equation}\label{block}
   \prod_{a\ \mathrm{in\ block}\ s}
             \prod_{\substack{r<s\\a_r=v_a}}(u_a-\lambda_r t).
\end{equation}
This uses only polynomials over $S$.

\begin{lemma}\label{clustertri}
Order the tuples $\nu^\bullet$ by increasing $\sum_s s|\nu^s|$,
breaking ties arbitrarily. In the expansion of the preceding
vectors under \eqref{split}, a nonzero component can occur only
in the original tuple or one of strictly larger sum. The diagonal
blocks are invertible over $K_0$.
\end{lemma}
\begin{proof}
For a target tuple in \eqref{split}, group the symmetrization by
the cluster assigned to each slot of the original word. Each group
is the symmetrization within the target clusters of their ordered
subwords, with an extra product of cross-cluster factors. Over
$K_0$ these factors are regular units in the local variables,
even when they come from denominators for equal vertices.
Expand them into a finite sum of products of decorations, taking
enough Taylor terms for the internal Vandermondes as in
Lemma~\ref{sep}.

Suppose a slot from block $s$ goes to cluster $r<s$. The first
slot assigned to $r$ then belongs to a block numbered at least
$s$, by the reverse block order. Its one-line creation from the
vacuum is zero unless its vertex is $a_r$. At $a_r$ the incidence
over the vacuum is a point, with quotient line $\mathbf W_r$.
The additional factor in \eqref{block} is $u_a-\lambda_r t=\xi_a$,
whose value on that line is zero. More explicitly, let $\rho$ project the internal flag to its
first stage. After the translation to the one-line model that
stage is a point, and
\[
 \xi_a=c_1(\cL_a)-c_1(\mathbf W_r)
      =\rho^*c_1(\mathbf W_r\otimes\mathbf W_r^\vee)=0
\]
on the internal flag. The extra factor remains outside the Taylor
expansion of the cross-cluster units. Each expanded term therefore
vanishes before any flag pushforward, and hence in the one-line
radical quotient by Proposition~\ref{fundamental}. Thus internal Vandermonde division cannot cancel the
vanishing. It would be insufficient to substitute $\xi_a=0$ into
an individual unsymmetrized rational expression.

Every surviving slot therefore goes to a cluster with index at
least its block index. The sum of target indices, counted with
multiplicities, is at least $\sum_s s|\nu^s|$, with equality only
when each slot stays in its own block. This gives a triangular
matrix, including when several tuples have the same sum.

For $s<r$, \eqref{spectralbound} gives $b_s^-\cdot\nu^r=0$
because in the same orbit $k_s-d_{i_s}<k_r+d_{i_s}$, and different orbits
are disjoint. Nonzero one-line cohomology ensures that the
corresponding critical locus is nonempty. Consequently
\[
 \begin{aligned}
 C_{sr}&=a_s\cdot\nu^r+e_{sr}-\nu^s\cdot\nu^r\\
 &=\sum_v\nu_v^r\dim\ker(I_v^{(s)}\twoheadrightarrow V_v^{(s)})
 \ \ge0,\qquad
 \sum_{s<r} C_{sr}=\sigma(\nu^\bullet).
 \end{aligned}
\]
With the diagonal assignment, block $r$ precedes block $s$.
The extra decoration in block $r$ contributes $a_s\cdot\nu^r$
copies of $(\lambda_r-\lambda_s)t$ at $\boldsymbol\xi=0$.
The factors between these two blocks in \eqref{words} have the
same ordered difference and total exponent
$e_{sr}-\nu^s\cdot\nu^r$. Their product with the decorations is
symmetric in each vertex of each cluster, independent of the
internal word order, and has constant term
\begin{equation}\label{diagcluster}
     t^{\sigma(\nu^\bullet)}
               \prod_{s<r}(\lambda_r-\lambda_s)^{C_{sr}} .
\end{equation}
Each internal word contributes its original symmetrization once.
By Lemma~\ref{compare} the symmetric multiplier acts on the tensor
product of one-line radical quotients. The latter has only finitely
many degrees in the variables $\xi_a$, with $K_0$ treated as scalars.
After dividing by \eqref{diagcluster} we obtain the identity plus
an operator strictly raising this finite grading. Its inverse is
a finite geometric sum. This proves invertibility of each diagonal
block and hence independence over $K_0$.
\end{proof}

\begin{theorem}\label{integral}
Suppose the slopes are pairwise distinct. For a finite free module
write $(-)^\vee$ for its dual over the coefficient ring, with the
dual grading in the graded case. Put $B^\sharp(G)=B(G,-)$.
Normalized outgoing flags give a graded $S$-isomorphism
\begin{equation}\label{iso}
          \iota_\nu:\cA_\nu\xrightarrow{\sim}\mathsf H_{\nu,!}.
\end{equation}
There is a unique graded $S$-isomorphism
$\vartheta_\nu:\mathsf H_{\nu,*}\xrightarrow{\sim}\cA_\nu^\vee$
such that
\[
 B_\nu^\sharp=\vartheta_\nu J_\nu^{\rm loc}\iota_\nu .
\]
Using the same notation for scalar extensions to $R$, one has
\[
 (B^{\rm mult})^\sharp
    =\mathsf u_\nu^\vee\,\vartheta_\nu J_\nu^{\rm loc}\iota_\nu ,
 \qquad
 \mathsf u_\nu^\vee(\ell)(G')=\ell(\mathsf u_\nu G'),
\]
where $\mathsf u_\nu$ is the unit in \eqref{unitform}, taken to be
one on the vacuum.

Write $\mathfrak c_H(w)=\{\ell(w):\ell\in H^\vee\}$ for the ideal
of coordinates of $w$ in a finite free module $H$. For $H=\mathsf H_{\nu,*}\otimes_S R$
and $G\in\widehat{\cA}_\nu$ one has
\begin{equation}\label{contentideal}
 \mathfrak c_H(J_\nu^{\rm loc}\iota_\nu G)
     =B_\nu(G,\widehat{\cA}_\nu)
     =B^{\rm mult}(G,\widehat{\cA}_\nu).
\end{equation}
Consequently the divisibility filtration of $J_\nu^{\rm loc}$
is the shuffle Jantzen filtration. On the special fibre the normalized order
filtration is the filtration by degrees in \eqref{norm}.
\end{theorem}
\begin{proof}
\emph{Injectivity.}
Use the free $S$-module $\mathcal W$ of formal words with monomial
decorations. Let $P:\mathcal W\to\mathsf H_{\nu,!}$ be the normalized
outgoing map and let $L:\mathcal W\to\mathsf H_{\nu,*}^\vee$ be the
bare returning map. For the word polynomial $G_x$ of $x\in\mathcal W$,
equation~\eqref{flagsign} gives
\[
 B_\nu(G_x,G_y)=L(y)\bigl(J_\nu^{\rm loc}P(x)\bigr).
\]
Over $K_0$ the rank of this pairing is the dimension of the
right side of \eqref{split}. By \eqref{bb}, Corollary~\ref{formality}
and duality, both geometric modules have this same rank. Thus
$P,L$ are onto over $K_0$ and $J_\nu^{\rm loc}$ is invertible there.
In particular $x$ belongs to the left radical over $K_0$ precisely
when $P(x)=0$. For $x$ defined over $S$, vanishing of all tests
can be checked over $K_0$, and $P(x)$ vanishes over $K_0$ only if
it vanishes over $S$, since its target is free. This proves that
$P$ descends to the injection in \eqref{iso}. The degree formula
in Theorem~\ref{flags} gives homogeneity.

\emph{Surjectivity.}
The integral vectors constructed in \eqref{block} have independent
images over $K_0$ by Lemma~\ref{clustertri} and injectivity.
If $G_s$ has ordinary degree $\delta_s$, the count in
\eqref{diagcluster}
gives the concatenated flag degree
\[
  2\Big(\sum_s\delta_s+\sigma(\nu^\bullet)\Big)-\tau_\nu
    =\sum_s(2\delta_s-\tau^{(s)}_{\nu^s})+\Delta(\nu^\bullet).
\]
By Proposition~\ref{attract} and Corollary~\ref{formality} these
degrees $h_j$ form the same multiset as the degrees $h'_i$ of a
homogeneous $S$-basis of the costalk. Lemma~\ref{latticebasis} now gives an $S$-basis of the
costalk in the image, proving surjectivity.

\emph{The full ideal of tests.}
The equivariant evaluation pairing of the costalk with the stalk
reduces to perfect Verdier duality by Corollary~\ref{formality}.
Indeed the natural evaluation uses self-duality of the shifted
constant sheaf, proper direct image and normalized vanishing
cycles. On mixed spaces it is relative to the smooth base, so
there is no remaining shift from the base. Its matrix in homogeneous
bases is invertible modulo $t$, hence over $S$ by graded Nakayama.
Under this duality the transpose of a bare creation flag gives
its return, up to the orientation sign of the shifted objects.
The normalized flags span over $S$ by surjectivity in \eqref{iso}.
All sign factors are units, so the returns span the entire dual
of $\mathsf H_{\nu,*}$ over $S$. Consequently, writing
$A=J_\nu^{\rm loc}\iota_\nu$, we have for each $G\in\cA_\nu$
\[
 B_\nu(G,\cA_\nu)
   =\{\ell(AG):\ell\in\mathsf H_{\nu,*}^\vee\}
   =\mathfrak c_{\mathsf H_{\nu,*}}(AG),
\]
where the ideal on the right is taken over $S$. The same spanning
argument over $R$, followed by \eqref{divcompare}, proves
\eqref{contentideal} for every completed vector.

\emph{Identification of the maps.}
Here is an integral argument which requires no choice of signs for
the individual transposes. Over $K_0$ the only possible map is
$\vartheta_\nu=B_\nu^\sharp A^{-1}$. Both $A$ and $B_\nu^\sharp$
are homogeneous of degree zero. For the second map this follows
from the degree calculation after \eqref{res}, since $t$ has
cohomological degree two. Their nonzero determinants in homogeneous
bases are therefore scalar multiples of powers of $t$. In particular
$\vartheta_\nu$ and its inverse are defined over $S[t^{-1}]$.
For $w\in\mathsf H_{\nu,*}$ choose $n\ge0$ with
$G=t^n A^{-1}w\in\cA_\nu$. Equality of the two ideals over $S$
gives
\[
 AG=t^nw\quad\Longrightarrow\quad
    B_\nu^\sharp G\in t^n\cA_\nu^\vee .
\]
Hence $\vartheta_\nu w=t^{-n}B_\nu^\sharp G$ is integral.
Conversely for $\ell\in\cA_\nu^\vee$ take
$G=t^n(B_\nu^\sharp)^{-1}\ell\in\cA_\nu$ for sufficiently large
$n$. The same equality gives $AG\in t^n\mathsf H_{\nu,*}$, so
$\vartheta_\nu^{-1}\ell$ is integral as well. This proves the
graded isomorphism over $S$. Finally \eqref{unitform} and
self-adjointness of the multiplier give
$B^{\rm mult}(G,G')=B_\nu(G,\mathsf u_\nu G')$, proving the second
factorization. Thus the two local pairing maps have isomorphic
cokernels after completion, including at exceptional slopes.

Testing in a dual basis gives
\[
 \begin{aligned}
 J_\nu^{\rm loc}\iota_\nu(G)\in t^k(\mathsf H_{\nu,*}\otimes_S R)
 &\Longleftrightarrow B_\nu(G,\widehat{\cA}_\nu)\subseteq t^kR\\
 &\Longleftrightarrow B^{\rm mult}(G,\widehat{\cA}_\nu)\subseteq t^kR .
 \end{aligned}
\]
Taking images modulo $t$ identifies $W_k$. Homogeneity of
\eqref{iso} and Lemma~\ref{compare} identify the order filtration.
\end{proof}

\smallskip
\noindent\emph{The two bases.}
The powers of $t$ in \eqref{diagcluster} occur in coordinates
obtained by separating moving points over $K_0$. Those coordinates
involve divisions by $(\lambda_r-\lambda_s)t$. The determinant
in Lemma~\ref{latticebasis} uses a homogeneous basis of the geometric lattice over
$S$. For example, evaluating $1,u-\lambda_1t$ at two distinct
moving points gives determinant $(\lambda_2-\lambda_1)t$, although
$1,u-\lambda_1t$ is a basis over $S$ of
$S[u]/((u-\lambda_1t)(u-\lambda_2t))$. This is precisely why
independence after separation has to be supplemented by the
degree calculation.

\subsection{The loop action and the algebra of correspondences}

Via \eqref{iso} work on $L=\bigoplus_\nu\widehat{\cA}_\nu$ over
$R$. The sum is finite by \eqref{bb}, so $L$ is finite free.
All operator algebras in the next three lemmas are unital
$R$-subalgebras of $\End_R(L)$. Each such algebra $A$ is closed
for the $t$-adic topology. Indeed, the $R$-module $\End_R(L)/A$
is finitely generated, so Krull intersection gives
$\bigcap_m(A+t^m\End_R(L))=A$. This allows a separate finite
interpolation at each precision.

Let $D_L$ be generated by the content projections $p_\nu$ and
symmetric multiplications in the local variables at each vertex.
The projection formula on the flag bundle identifies these
multipliers with polynomials in the Chern classes of the tautological
bundles. Series give the same algebra by closure and the nilpotence
of the local variables modulo $t$ in \eqref{jetring}.

\begin{lemma}\label{diagoperators}
The Cartan currents generate $D_L$ over $R$.
\end{lemma}
\begin{proof}
First project onto ordinary weights. The zero modes distinguish the
finitely many weights because $q$ has infinite order, and polynomial
interpolation gives their projections. Divide the Cartan series in
\cite[(57)]{N} by the highest scalar series and normalize its leading
constant to one on each ordinary weight. For example, a slot of
colour $i$ in the $j$th current then supplies a ratio of linear
factors in the inverse current variable with coefficients
$q^{b_{ij}}z_{i,a}$ and $q^{-b_{ij}}z_{i,a}$. Taking the logarithm
at infinity gives, up to a nonzero common scalar in each order,
\begin{equation}\label{cartan}
   \sum_i(q^{rb_{ij}}-q^{-rb_{ij}})\sum_a z_{i,a}^r,\qquad r>0 .
\end{equation}
Each coefficient of the logarithm is a polynomial in finitely
many normalized coefficients.

In $\det(X^{b_{ij}}-X^{-b_{ij}})_{i,j\in I}$ the identity permutation
has leading exponent $2\sum_i d_i$. Each nonidentity permutation
contributes strictly smaller exponents, by
$|b_{ij}|<d_i+d_j$ for $i\ne j$. The determinant is a nonzero Laurent
polynomial and the numbers $q^r$ are distinct. We thus recover all
colour power sums for sufficiently large $r$.

Modulo $t^m$ only finitely many jets at finitely many nonzero points
are needed by \eqref{jetring}. Any prescribed jets can be realized
by a polynomial divisible by a fixed large power of $z$, since that
power is invertible at every centre. Summing over the slots of
colour $i$ the jet equal to one at $x_v$ and zero elsewhere gives
the occupation number $\nu_v$. Interpolation in these commuting
integers gives $p_\nu$. The jet of $(z/x_v-1)^a$ at that point,
zero elsewhere, gives the local power sum. Newton identities give
all symmetric multipliers. The reverse inclusion follows by expansion
of the currents on each content. Closedness removes the precision
bound.
\end{proof}

\begin{lemma}\label{createoperators}
With $D_L$ adjoined, the operators $f_{i,r}$ and the operators
$F_{v,a}$ generate the same algebra over $R$.
\end{lemma}
\begin{proof}
Fix $\mu=\nu+v$, $v=(i,h)$, and put $z=x_v(1+u)$. For
$P=\sum_{a\ge0}u^aP_a$, with $P_a$ symmetric series in the old
variables, define the block from $\nu$ to $\mu$ by
\[
 C(P)=\sum_{a\ge0}(-1)^{l_v}F_{v,a}\,m_{P_a},
\]
where $m$ denotes multiplication. Appending a letter changes the
normalization of the outgoing flag by $(-1)^{l_v}$. A homogeneous
term of total ordinary degree $d$ acts in degree
$1-p_v(\nu)+2d$. The graded free modules have finitely many basis
degrees, so terms of sufficiently large degree vanish modulo each
$t^m$.

For the multiplicative insertion, \eqref{unit} gives
$p_\mu f_{i,r}p_\nu=C(z^r U)$, where $U$ is the product of the
units involving the new slot. This product is symmetric in the old
variables at each vertex. Conversely truncate $u^aU^{-1}$ to any
fixed total order. The result is a polynomial in $z$ with symmetric
old coefficients, since $u=z/x_v-1$. Multiplication by $U$ keeps
the error in the same power of the ideal of positive order.
Applying $C$ and using closure yields $C(u^a)$ in the algebra of
the multiplicative insertions and $D_L$. Summing the finitely many
blocks proves both inclusions.
\end{proof}

\begin{lemma}\label{returnoperators}
With $D_L$ adjoined, the operators $e_{i,r}$ and the operators
$E_{v,a}$ generate the same algebra over $R$.
\end{lemma}
\begin{proof}
Take adjoints for $B^{\rm mult}$ over $K=\C((t))$ of the
\emph{equality of integral algebras} in Lemma~\ref{createoperators}.
The form is nondegenerate over this field, and all elements of
$D_L$ are self-adjoint. By \eqref{modeadj} the adjoint of
$p_\mu f_{i,r}p_\nu$ is $p_\nu e_{i,r}p_\mu$. For the additive
pairing, appending a letter to the bare test flag in
\eqref{flagsign} shows that the adjoint of $(-1)^{l_v}F_{v,a}$
is $E_{v,a}$. Using \eqref{unitform} therefore gives its
multiplicative adjoint as
\[
                         \mathsf u_\nu^{-1} E_{v,a}\mathsf u_\mu .
\]
Here $\mathsf u_\nu$ is the symmetric unit of \eqref{unitform}, distinct
from the cohomology map $J_\nu^{\rm loc}$. Both units and their
inverses act in $D_L$. The adjoints thus preserve $L$ and generate
exactly the claimed integral algebras. This argument applies
adjunction to exact identities before reduction, avoiding any
precision loss from inverting a Gram matrix.
\end{proof}

\begin{proposition}\label{action}
Under \eqref{iso} and Lemma~\ref{compare} the images of $\U$ and
$\mathcal B$ agree on the special fibre. They preserve $W_k$ and
have the same image on $Q_k$.
\end{proposition}
\begin{proof}
Lemmas~\ref{diagoperators}--\ref{returnoperators} identify the
algebras over $R$. Reduction of their actions gives equality on
$L/tL$. Each correspondence acts compatibly on both sides of
\eqref{cost} by naturality and hence preserves divisibility by
$t^k$. Theorem~\ref{integral} identifies the induced filtration
with $W_k$. Restriction to $W_k$ followed by passage to the
quotient by $W_{k+1}$ gives the assertion on $Q_k$.
\end{proof}

\subsection{A common special fibre}

Write $M(\lambda)$ for the special fibre of the shuffle lattice
in direction $\lambda$. The isomorphisms of
Corollary~\ref{formality} and Theorem~\ref{integral} give a
content-preserving linear identification
\begin{equation}\label{commonfibre}
 \bar\iota_\lambda:M(\lambda)\xrightarrow{\sim}
 M_{\rm geom}:=\bigoplus_\nu H^\bullet(i^!\mathcal D_\nu).
\end{equation}
The right side is ordinary cohomology. It is defined before any
choice of a line in the space of framing parameters.

\begin{proposition}\label{fixedfibre}
For all pairwise distinct slopes, the transported $\U$-action on
$M_{\rm geom}$ is independent of $\lambda$. The resulting
identification between any two special fibres is the unique
$\U$-isomorphism preserving the vacuum. It preserves the normalized
order filtration and the grading of \eqref{commonfibre}.
\end{proposition}
\begin{proof}
First consider a block of a negative mode from $\nu$ to $\nu+v$.
The formula $C(z^r U)$ in Lemma~\ref{createoperators} uses only
the local expansion of $z^r$ and the kernels \eqref{unit}. Their
coefficients in the slot variables are independent of the framing
parameters. The sign $(-1)^{l_v}$ is fixed as well. Each summand
acts through a one-step correspondence and tautological Chern
classes. These are defined over $S_T$ and specialize to their
ordinary actions at the origin for every line. Only finitely many
terms survive there, since their degree tends to infinity and the
target has bounded grading. This proves equality of the individual negative modes on
the common special fibre.

The empty flag is the same vacuum for every line. By
Proposition~\ref{wheel} the negative words on it span each
$M(\lambda)$. For two directions the maps from the highest
$\ell$-weight module of weight $\psi$ to $M_{\rm geom}$ therefore
agree on a spanning set, by triangular decomposition. They are
surjective, so their common kernel defines the same quotient
action of the entire loop algebra. Cyclicity also gives uniqueness
of the vacuum-preserving isomorphism. The grading and filtration
claim follows from Theorem~\ref{integral}. No choice of a splitting
of a direct image occurs in this identification.
\end{proof}

\section{Generation of the correspondence action}\label{sec:matrix}

The integral comparison identifies the filtered vector space on
which the quantum loop algebra acts. To determine its submodules
we must also identify the image of the algebra. For example, the
upper triangular matrices act on $\C^2$ through a subalgebra of
$\End_\C(\C^2)$, yet the invariant first coordinate line has no
invariant complement. Thus containment in a semisimple algebra of
operators alone would be insufficient. In the simply-laced setting
of \cite[Thm.~6.2 and Cor.~6.10]{FH}, Nakajima's identification
of the simple modules supplies the required information about the
action. Here we construct the individual matrix units on the
multiplicity spaces in the decomposition of the direct images
before vanishing cycles. We prove that their induced operators
are in the algebra generated by the geometric currents.

Choose a finite box of dimension vectors containing the nonzero
sectors of \eqref{bb}, closed under decreasing any coordinate.
Use a common $X_0$ for the box. Write
\[
 Z_{\mu\nu}=Y_\mu\times_{X_0}Y_\nu,\qquad
 \rho_{\mu\nu}:H_*^{\BM,T}(Z_{\mu\nu})\longrightarrow
                  H_*^{\BM,T}(Y_\mu\times Y_\nu)
\]
for the fibre product and the pushforward by the closed inclusion.
We call $\rho_{\mu\nu}(b)$ the ambient image of $b$.
Theorem~\ref{generate} identifies the image of the correspondences
in \eqref{ext} on the costalk with the algebra of operators generated
by one-step maps, Chern classes and sector projections. The distinction
between a correspondence and its action matters here. The ambient
image forgets the equality of the two maps to $X_0$. We will show
that the action on the costalk factors linearly through this image.

This lets us make three replacements. Purity of the ambient homology
gives a representative of lowest Hodge weight. Stratifying pairs
by their largest common quotient replaces this representative by
classes on incidences with a specified quotient. Finally, the
equal-trace calculation of Proposition~\ref{unframed} replaces the
two kernels by flags, one vertex line at a time. Only the last
representatives give the required convolutions. To specify the order
of these operations, write $\mathcal A_{\mu\nu}(b)$ for the operator
of $b$ on the costalk after restriction to the chosen line. The two
assertions we need are
\[
 \begin{aligned}
  \ker\rho_{\mu\nu}&\subseteq\ker\mathcal A_{\mu\nu},\\
  \im\rho_{\mu\nu}&=\rho_{\mu\nu}(\mathcal C_{\mu\nu}),
 \end{aligned}
\]
where $\mathcal C_{\mu\nu}$ is the $S_T$-span of the decorated
convolutions through a common quotient in \eqref{twotowers}.
The first assertion uses the residue pairing. The second is an
identity over $S_T$ in equivariant Borel--Moore homology, before
applying vanishing cycles. In particular we never have to multiply
two ambient images.

\subsection{Testing an operator by compact flags}

\begin{lemma}\label{test}
Suppose that two classes in \eqref{ext} for $H=T$ have the same
ambient image. After $\Phi_F$ and restriction to a line with pairwise
distinct slopes, they induce the same operator on the costalk
lattice and on each of its Jantzen layers.
\end{lemma}

\begin{proof}
Let $b$ be the difference and take homogeneous components. Choose
a decorated outgoing flag $u_\nu$ from the vacuum and a decorated
returning flag $\ell_\mu$ to the vacuum. In this proof these letters
denote morphisms, with their degree shifts understood. The composite
$\ell_\mu b u_\nu$ lies in $\Ext_T^\bullet(\cK_0,\cK_0)=S_T$.

We compute this composite on the approximation
$B=(\mathbb P^{M-1})^N$ of $BT$. Denote the mixed spaces by a
subscript $B$, put $Y_B=Y_{\mu,B}\times_B Y_{\nu,B}$ and let
$\iota:Z_{\mu\nu,B}\hookrightarrow Y_B$ be the inclusion.
Denote the images of the two proper flag maps by $A_\eta\subseteq
Y_{\eta,B}$ for $\eta=\mu,\nu$. The decorated pushforwards have
Poincar\'e duals
$\alpha_\eta\in H^\bullet_{A_\eta}(Y_{\eta,B})$ by duality
with supports in the smooth mixed spaces. Put
\[
 A=A_\mu\times_B A_\nu,\qquad
 \alpha=\pr_\mu^*\alpha_\mu\smile\pr_\nu^*\alpha_\nu
                    \ \in H^\bullet_A(Y_B).
\]
Both flags are over the zero section of the mixed base for $X_0$.
Thus $A$ lies in $Z_{\mu\nu,B}$ and the projection $p:A\to B$
is proper. We may take reduced supports throughout. In particular,
the map $\iota^{-1}A\to A$ is the identity on these supports.
This is why both intersections can be computed after applying
$\iota_*$, even if this pushforward has a kernel.
To relate convolution to this supported class, let $f_\eta$ be
the proper flag map and $\gamma_\eta$ its decoration. For a smooth
target the diagonal Gysin map applied to the exterior product with
$(f_\eta)_*(\gamma_\eta\cap[\mathrm{Flag}_\eta])$ is cap product
with the pullback of its supported dual $\alpha_\eta$. Indeed the
diagonal Thom class defines both operations, and its pullback to
the flag space commutes with proper pushforward by the projection
formula. In the first intersection the resulting support lies over
$A_\nu$ and in the second it lies over $A_\mu$ as well. Associativity
of cap product therefore gives $b_B\cap\iota^*\alpha$ on $A$.
This calculation uses refined intersections and requires no
transversality of the two flags. The projection formula with supports
now gives the commutative square
\[
\begin{array}{ccc}
 H_d^{\BM}(Z_{\mu\nu,B})&
 \xrightarrow{\ \cap\,\iota^*\alpha\ }&H_{d-c}^{\BM}(A)\\
 \big\downarrow{\scriptstyle\iota_*}&&\big\Vert\\
 H_d^{\BM}(Y_B)&\xrightarrow{\ \cap\,\alpha\ }&H_{d-c}^{\BM}(A),
\end{array}
\qquad c=\deg\alpha .
\]
In particular the class in $H^\bullet(B)$ of the composite is
\begin{equation}\label{vacuumtest}
 \mathrm{PD}_B\,p_*\big((\iota_*b_B)\cap\alpha\big).
\end{equation}
Only the projection of the intersection support is used for
integration. In particular, properness of $Y_B\to B$ is unnecessary.

For a degree check let $j,e,f$ be the morphism degrees of $b,u_\nu,
\ell_\mu$, respectively, and write $b_0=\dim B$. Formula~\eqref{ext}
gives
\[
 d=D_\mu+D_\nu+2b_0-j,\qquad c=(D_\nu+e)+(D_\mu+f).
\]
Thus \eqref{vacuumtest} has degree $2b_0-d+c=j+e+f$. This also
explains why the approximation may be enlarged without changing
the test. The mixed spaces pull back along the inclusions of the
finite bases, and the corresponding Gysin restrictions commute
with the two relative diagonal classes and with proper pushforward.
All the data are locally products over the base, so these base
changes have no excess bundle.

Fix the degrees of $b$ and the two flags. For $M$ in the stable
range, $\iota_*b_B$ represents $\rho_{\mu\nu}(b)=0$ and is zero in
the indicated ambient group. We may also take $M$ so large that
$S_T\to H^\bullet(B)$ is injective in the degree of the composite.
Equation~\eqref{vacuumtest} then gives $\ell_\mu b u_\nu=0$ in $S_T$.

On complexes supported at the origin the nearby cycles vanish,
so $\Phi_F$ is naturally the identity there, also on endomorphisms.
Consequently we may apply $\Phi_F$ to the equality of composites
in the equivariant derived category. By functoriality it becomes
the composite of the three transformed arrows. The outgoing arrow
is adjoint to a class on the costalk, the returning arrow to a
functional on the stalk. Passing between them inserts the natural
map $i^!\to i^*$. Hence after the scalar extension $S_T\to S$ the
same scalar is
\[
  \ell_{\mu,*}\big(J_\mu^{\rm loc}\, b_!\, u_{\nu,!}(1)\big).
\]
By Theorem~\ref{integral} and the duality argument in its proof,
the vectors $u_{\nu,!}(1)$ span
$\mathsf H_{\nu,!}$ and the functionals $\ell_{\mu,*}$ span
$\Hom_S(\mathsf H_{\mu,*},S)$. Hence $J_\mu^{\rm loc} b_!=0$
over $S$. The kernel of $J_\mu^{\rm loc}$ is torsion, since this
map is invertible over $\C(t)$. Its source is free over $S$ by
Corollary~\ref{formality}, so this kernel vanishes. Thus $b_!=0$
on the lattice itself. Naturality of $J^{\rm loc}$ gives the
assertion for the layers.
In particular the proof does not require a map from the homology
of the whole ambient product to the convolution algebra.
\end{proof}

\subsection{Lowest Hodge weights and ambient images}

For an algebraic group $H$ used below, take rational Borel--Moore
homology and then extend scalars to $\C$. With a free open
approximation $E$ in an $H$-representation, put $b=\dim(E/H)$ and use
\begin{equation}\label{boreldegree}
 H_i^{\BM,H}(Z)=H_{i+2b}^{\BM}(E\times^H Z)(-b)
\end{equation}
in the stable range. Our twist $(a)$ lowers weights by $2a$.
To compare two approximations use their product. Over the first
mixed space, the product approximation is open in the associated
bundle for the second representation. For fixed normalized degree,
the complement contributes zero in that degree and the preceding
one once its codimension is large, by the homological dimension
bound. The bundle degree shift and Tate twist then cancel those
of the enlarged approximation. Reversing the two factors gives
the corresponding isomorphism for the other approximation. These maps
respect mixed Hodge structures and proper pushforward.
In ordinary Borel--Moore homology the weights in degree $j$ are
at least $-j$, by duality with compactly supported cohomology.
The right side of \eqref{boreldegree} therefore has weights at
least $-(i+2b)+2b=-i$. Write
\[
 H_i^{\min,H}(Z)=W^{\rm Hdg}_{-i}H_i^{\BM,H}(Z),\qquad
 H_i^{\min}(Z)=H_i^{\min,T}(Z).
\]
The superscript distinguishes the weight filtration of the mixed
Hodge structure from the filtration $W_k$ of the module. For a closed invariant subset
$C\subset Z$, strictness for weights in the localization sequence gives
\begin{equation}\label{weightseq}
 H_i^{\min,H}(C)\longrightarrow H_i^{\min,H}(Z)
 \longrightarrow H_i^{\min,H}(Z\setminus C)\longrightarrow0.
\end{equation}
Indeed the connecting map takes values in a group of weights at
least $1-i$. We use both exactness in the middle and surjectivity
on the right.

\begin{lemma}\label{minmaps}
In degree $i$ the image of $\rho_{\mu\nu}$ is the image of
$H_i^{\min}(Z_{\mu\nu})$.
\end{lemma}

\begin{proof}
On the mixed product $Y_B$ scale all arrows, inputs and outputs by
the same nonzero scalar. This operation commutes with the framing
action and preserves cyclicity. The coordinates in \eqref{invs} have
strictly positive weights $|c|$ and $|\gamma|+2$. The product map
to the mixed space for $X_0^2$ is projective, since the exterior
product of the relatively ample linearized bundles descends to a
relative polarization. Every orbit has a limit at zero by the
valuative criterion applied over the contracting base. The fixed
locus is closed in the preimage of the zero section and hence is
projective over the projective variety $B$.

Thus $Y_B$ is smooth and semiprojective. Its ordinary cohomology
is pure by \cite[Cor.~1.3.2]{HRV}. If $d=\dim Y_B$ and $b=\dim B$,
duality identifies the ambient group in \eqref{boreldegree} with
$H^{2d-i-2b}(Y_B)(d-b)$, of weight $-i$. Strictness of the
proper pushforward now gives
$\rho_{\mu\nu}(W^{\rm Hdg}_{-i})=W^{\rm Hdg}_{-i}\im\rho_{\mu\nu}
=\im\rho_{\mu\nu}$.
\end{proof}

\subsection{Equal cycle traces and the word ideal}

Write $\operatorname{Rep}_\alpha(\Gamma)$ for the affine space of unframed arrow
matrices of dimension vector $\alpha$. Put
\[
 C_{\alpha\beta}=
 \{(X,X')\in\operatorname{Rep}_\alpha(\Gamma)\times\operatorname{Rep}_\beta(\Gamma):
       \tr X_c=\tr X'_c\text{ for every nonempty cycle }c\}.
\]
The common values may be nonzero. Nevertheless flags with zero
traces suffice to compute the entire ambient image.

\begin{proposition}\label{unframed}
For $G_\alpha\times G_\beta$-equivariant Borel--Moore homology,
identify the ambient group by duality and vector bundle invariance
with $R_\alpha\otimes R_\beta$, suppressing the grading shift.
The proper pushforward from $C_{\alpha\beta}$ has image
$\mathfrak I_\alpha\otimes\mathfrak I_\beta$. This image is unchanged
if both sets of cycle traces are required to vanish separately.
\end{proposition}

\begin{proof}
Choose a labelled wheel in the first factor as in Proposition~\ref{wheel}.
Its successive vertices along the vertical string have distinct
spectral indices, and the remaining vertex has a different colour.
Even if some vertex spaces have dimension greater than one, the
labelling selects a single basis line at each of these vertices.
On each arrow of the oriented cycle take the matrix unit carrying
the selected line to the next selected line, and set every other
entry and the entire second representation to zero. The product
around this cycle is a rank-one projection, so its trace is one
in the first representation and zero in the second.

For instance, on the triple edge of $G_2$ choose $d_i=1$, $d_j=3$.
For $c_{ij}=-3$ the marked cycle is
\[
 (i,r)\to(j,r+3)\to(i,r+6)\to(i,r+4)\to(i,r+2)\to(i,r),
\]
whereas the reversed choice of colours gives the three vertices
$(j,r),(i,r+3),(j,r+6)$. In each case it is the trace of the
whole cycle that separates the marked point from $C_{\alpha\beta}$.

The point just constructed is fixed by the subtorus of the diagonal
torus on which exactly the characters of the chosen lines are
identified. A class pushed forward from $C_{\alpha\beta}$ restricts
to zero on the complement, hence at this point for that subtorus.
By equivariant contraction of the ambient vector space, evaluation
at any subtorus-fixed point is the restriction of coefficient rings.
In Chern roots it sets the chosen roots equal and leaves all others
independent. Proposition~\ref{wheel} applied to both factors puts the
image in
\[
 (\mathfrak I_\alpha\otimes R_\beta)\cap(R_\alpha\otimes \mathfrak I_\beta)
                      =\mathfrak I_\alpha\otimes \mathfrak I_\beta .
\]
The intersection identity follows by taking vector space complements.

For the reverse inclusion, write $\mathcal F_{\vb}$ for the
incidence of an unframed representation and a decreasing full flag
of subrepresentations with successive vertex-line quotients ordered
by $\vb=(v_1,\dots,v_b)$. The projection to the representation
space is proper. Since $\Gamma$ has no loops, every arrow acts by
zero on the associated graded and all nonempty cycle traces vanish.
Over the product of vertex flag varieties this incidence is a vector
subbundle of the trivial bundle of arrow matrices. The forbidden
blocks from slot $j$ to slot $i$ with $i<j$ have Euler product
$\prod_{i<j}(u_i-u_j)^{E(v_j,v_i)}$, for line roots $u_i$.
The flag variety has dimension $\sum_{i<j}\delta_{v_i v_j}$.
Consequently, for $\vb$ of content $\alpha$,
\[
 \dim\mathcal F_{\vb}=e(\alpha,\alpha)-\kappa(\vb),\qquad
 \kappa(\vb)=\sum_{i<j}\bigl(E(v_j,v_i)-\delta_{v_i v_j}\bigr).
\]
Flag integration divides by the same-vertex Vandermondes and sums
over labellings, just as in \eqref{flagpoly} without output factors.
A decoration $g$ homogeneous of ordinary degree $d$ therefore gives
$[\vb;g]$ of ordinary degree $d+\kappa(\vb)$ when nonzero.
Decorating by arbitrary monomials in the line classes and taking
linear combinations gives every $[\vb;g]$. Products of two such
proper flag maps factor through $C_{\alpha\beta}$ and their classes
span $\mathfrak I_\alpha\otimes\mathfrak I_\beta$. Both maps already
factor through the locus of separately vanishing traces, which
proves the last assertion as well.
\end{proof}

\subsection{Stratification by a common quotient}

A framed quotient is a surjection of quiver representations taking
the inputs to the specified inputs and through which the outputs
factor. A map between cyclic objects preserving the inputs is unique
when it exists, since its values on all path vectors are prescribed.

\begin{example}\label{commonexample}
Take two input lines at a vertex $v$, no outputs there, and
$\mu=\nu=v$. The objects are quotient lines of $\C^2$ and
$Z_{vv}=\mathbb P^1\times\mathbb P^1$. Distinct kernel lines span
$\C^2$, so off the diagonal the largest common quotient has dimension
zero. On the diagonal it has dimension one. The correspondence
through the zero quotient is the product of the two projective lines
and is a creation after a return. The incidence for a quotient of
dimension one is the diagonal. A class on the open stratum is first
extended to the product, leaving a class supported on the diagonal.
The following construction implements the same subtraction when
several dimension vectors have the same total size.
\end{example}

\begin{lemma}\label{largestquotient}
Each pair in $Z_{\mu\nu}$ has a largest common framed quotient $C$.
Its dimension vector is componentwise upper semicontinuous. On each
stratum $S_\delta=\{\dim C=\delta\}$ the quotient is algebraic in
families. Within $\{|C|=h\}$ the strata of size $h$ are open and
closed, where $|C|$ denotes total dimension.
\end{lemma}

\begin{proof}
Let $\mathcal T$ be the free path representation on the input lines,
using the finite full subquiver on the box. Write the two endpoints
as $U_j=\mathcal T/N_j$. By \eqref{invs} the two composites from
$\mathcal T$ to the output lines agree on every path. They annihilate
$N_1+N_2$, so the outputs descend to
\[
                         C=\mathcal T/(N_1+N_2).
\]
Every common framed quotient factors through this one.

For algebraicity, let $D_a$ be the span in $U_1\oplus U_2$ of
the pairs of values of input paths of length at most $a$.
Adding the arrow images of $D_a$ gives $D_{a+1}$, so equality
at one step implies equality thereafter. The bound
$a=|\mu|+|\nu|$ therefore suffices. The resulting diagonal path
space $D_a$ is the kernel of
\[
 U_1\oplus U_2\longrightarrow C,\qquad
 (x,y)\longmapsto\bar x-\bar y .
\]
Indeed two lifts with the same image in $C$ differ by an element
of $N_1+N_2$ and can be adjusted to one common lift.
Thus at each vertex $C$ is a cokernel of a finite matrix in the
tautological bundles. Rank minors give the asserted semicontinuity.
On a constant-rank stratum these cokernels are vector bundles
commuting with base change. The induced arrows, inputs and outputs
are bundle maps there.

The closure of $S_\delta$ is contained in $\{\dim C\ge\delta\}$.
At fixed size $|\delta|$ the componentwise inequalities imply
equality. Each stratum of that size is consequently closed in the
size locus, and open there since there are finitely many such strata.
\end{proof}

\begin{lemma}\label{propercommon}
Let $p_\delta:\widehat Z_\delta\to Z_{\mu\nu}$ record a common
framed quotient of dimension $\delta$. It is proper and restricts
to an isomorphism above $S_\delta$. Moreover
\begin{equation}\label{commonsum}
 H_i^{\min}(Z_{\mu\nu})=
       \sum_{\delta\le\mu,\nu}(p_\delta)_*
                               H_i^{\min}(\widehat Z_\delta).
\end{equation}
\end{lemma}

\begin{proof}
In the product of the two relative Grassmannians choose graded
kernels $K_1,K_2$ of codimension vector $\delta$. The conditions
that $X_{j,a}(K_{j,v})$ map to zero in $U_{j,w}/K_{j,w}$ for
$a:v\to w$, and that all outputs vanish on $K_j$, are closed
bundle equations. Quotients of cyclic objects remain cyclic,
since their path generators are images of generators. The resulting
two maps to $Y_\delta$ must land on its closed diagonal. This
last condition is sufficient in families. On any chart with a
basis of quotient paths, matching those paths gives the unique
isomorphism, and uniqueness glues the isomorphisms on overlaps.
This realizes the incidence as a closed subspace of the product
of relative Grassmannians. The construction works also over the
whole product $Y_\mu\times Y_\nu$ before imposing trace equality.
We use the reduced structures on these varieties and their locally
closed strata, which suffices for Borel--Moore homology.

Put $Z_{\ge h}=\{|C|\ge h\}$, a closed subset by
Lemma~\ref{largestquotient}. For $|\delta|=h$, $p_\delta$ factors
through $Z_{\ge h}$, since $C$ surjects onto the recorded quotient.
Above $Z_{\ge h}\setminus Z_{\ge h+1}$ this surjection must be an
isomorphism and the image is precisely $S_\delta$. The bundle
construction of $C$ supplies the inverse. In particular
$p_\delta^{-1}(S_\delta)$ is open in $\widehat Z_\delta$.

Start with a class in $H_i^{\min}(Z_{\ge h})$ and restrict to the
disjoint union of the $S_\delta$ of size $h$. Transport each
restriction to the open subset of $\widehat Z_\delta$ just described.
By \eqref{weightseq} it extends to a lowest-weight class on the
whole incidence. Push each extension to $Z_{\ge h}$ and
subtract their sum. Proper pushforward commutes with restriction
to the open size locus, so the difference restricts to zero.
By exactness in \eqref{weightseq} it comes from
$H_i^{\min}(Z_{\ge h+1})$. Starting at $h=0$ and iterating until
the closed set is empty proves \eqref{commonsum}.
\end{proof}

\subsection{The block model and descent}

Fix $\delta$ and set $\alpha=\mu-\delta$, $\beta=\nu-\delta$.
Denote $\widehat Z_\delta$ by $\mathcal Z_0$ and the corresponding
incidence over the whole product by $\mathcal Z_1$.
A common quotient already forces equality of the framed paths,
because these paths can be computed in the quotient. The remaining
conditions defining $\mathcal Z_0$ in $\mathcal Z_1$ are equality
of cycle traces. Let $j:\mathcal Z_0\hookrightarrow\mathcal Z_1$
be the inclusion and $q_\delta:\mathcal Z_1\to Y_\mu\times Y_\nu$
the proper forgetful map. We have
\begin{equation}\label{ambientfactor}
            \rho_{\mu\nu}(p_\delta)_*=(q_\delta)_*j_* .
\end{equation}
It is essential here to keep $\mathcal Z_1$ distinct from a
correspondence over $X_0$.

Choose fixed graded spaces $K_1,K_2,C_\delta$ of dimensions
$\alpha,\beta,\delta$. In splittings $U_j=K_j\oplus C_\delta$
the arrow, input and output matrices are
\begin{equation}\label{extensionblocks}
 X_j=\begin{pmatrix}X_{K_j}&\eta_j\\0&X_{C_\delta}\end{pmatrix},
 \qquad A_j=\binom{\gamma_j}{A_{C_\delta}},\qquad
 B_j=(0\ \ B_{C_\delta}) .
\end{equation}
The formula applies to each compatible block. A product around
a cycle has trace equal to the sum of its two diagonal traces.
Consequently the only constraint distinguishing the two spaces
of matrices is
\[
 d:\ D_0=C_{\alpha\beta}\ \hookrightarrow\
          D_1=\operatorname{Rep}_\alpha(\Gamma)\times\operatorname{Rep}_\beta(\Gamma)
\]
on the kernel arrows. Write $E_\epsilon$ for all data
\eqref{extensionblocks} over $D_\epsilon$ and $E_\epsilon^\circ$
for the open on which both endpoints are cyclic, $\epsilon=0,1$.

The group $\mathsf P$ changing the bases and splittings consists
of pairs of block upper triangular matrices with common lower
diagonal block. Its Levi subgroup and unipotent radical are
\[
 L=G_\alpha\times G_\beta\times G_\delta,\qquad
 N_{\mathsf P}=\bigoplus_{j=1}^2\bigoplus_{v\in\Gamma_0}
                              \Hom(C_{\delta,v},K_{j,v}).
\]
Here $\Gamma_0$ is the vertex set and the radical is a vector group. The maps
$E_\epsilon^\circ\to\mathcal Z_\epsilon$ are principal
$\mathsf P$-bundles, since over an incidence point the choices
consist exactly of frames of the kernels and common quotient
together with two splittings. These choices are locally available
for the tautological exact sequences. For $L$ the maps
$E_\epsilon\to D_\epsilon$ are equivariant vector bundles of rank
\begin{equation}\label{blockrank}
 r=\underbrace{e(\delta,\delta)+(m+l)\cdot\delta}_{\text{quotient data}}
          +\underbrace{e(\delta,\alpha+\beta)+m\cdot(\alpha+\beta)}
                     _{\text{off-diagonal arrows and inputs}} .
\end{equation}
We retain $T$ throughout, and abbreviate
$H_*^{\BM,T\times H}$ by $H_*^{\BM,T,H}$.

\begin{lemma}\label{blockdescent}
Put $g=\dim\mathsf P$ and $n=i+2g-2r$. There are natural maps
\[
 \Theta_\epsilon:
 H_n^{\BM,T,L}(D_\epsilon)(r-g)
          \longrightarrow H_i^{\BM,T}(\mathcal Z_\epsilon)
\]
surjective on weight $-i$, satisfying
$j_*\Theta_0=\Theta_1 d_*$. The same construction commutes with
proper pushforward from the spaces recording flags in the kernels.
\end{lemma}

\begin{proof}
At a common approximation for $T$, the maps are the following
composite, with the convention \eqref{boreldegree} for every group.
\begin{equation}\label{descentchain}
\begin{aligned}
 H_n^{\BM,T,L}(D_\epsilon)(r-g)
 &\xrightarrow{\ \sim\ } H_{i+2g}^{\BM,T,L}(E_\epsilon)(-g)\\
 &\xrightarrow{\ \sim\ } H_{i+2g}^{\BM,T,\mathsf P}(E_\epsilon)(-g)\\
 &\longrightarrow H_{i+2g}^{\BM,T,\mathsf P}(E_\epsilon^\circ)(-g)\\
 &\xrightarrow{\ \sim\ } H_i^{\BM,T}(\mathcal Z_\epsilon).
\end{aligned}
\end{equation}
The normalizations can be checked before considering the four
arrows. The table uses the equivariant degree and records the
additional Tate twist outside the group in \eqref{boreldegree}.
\begin{center}
\small
\renewcommand{\arraystretch}{1.14}
\begin{tabular}{@{}lccc@{}}
\toprule
Space and group & Degree & Twist & Lower weight bound\\
\midrule
$D_\epsilon,\ T\times L$ & $n$ & $r-g$ & $-n-2(r-g)=-i$\\
$E_\epsilon,\ T\times L$ & $n+2r$ & $-g$ & $-n-2r+2g=-i$\\
$E_\epsilon,\ T\times\mathsf P$ & $i+2g$ & $-g$ & $-i-2g+2g=-i$\\
$E_\epsilon^\circ,\ T\times\mathsf P$ & $i+2g$ & $-g$ & $-i$\\
$\mathcal Z_\epsilon,\ T$ & $i$ & $0$ & $-i$\\
\bottomrule
\end{tabular}
\end{center}
Thus the two dimension changes give $n+2r=i+2g$. In particular
the weight used for the open restriction is the lowest weight of
the twisted group.

\smallskip
\noindent\emph{Vector bundle pullback.}
A bundle of rank $r$ induces
$H_n^{\BM}(D)(r)\simeq H_{n+2r}^{\BM}(E)$ by the complex
orientation of its fibres. Applying this to \eqref{blockrank}
gives the first arrow. The source has weights at least
$-n-2(r-g)=-i$.

\smallskip
\noindent\emph{Change of group.}
The second arrow is inverse restriction to $L$. To see that
restriction is invertible, take the product over all vertices
in the box of the spaces of injections
\[
       K_{1,v}\oplus K_{2,v}\oplus C_{\delta,v}\to\C^M .
\]
This is a free open approximation for both groups. The quotient
by $\mathsf P$ remembers the image space and the two disjoint
kernel subspaces. The quotient by $L$ also remembers a complement
to their sum in the image space. Choosing this complement is an
affine bundle of rank $u=\dim N_{\mathsf P}$, locally a space
of splittings. On a mixed space with any $\mathsf P$-variety the
same map is the pullback of this bundle. Its homological change
by $2u$ and twist by $u$ cancel the increase of $b$ by $u$ in
\eqref{boreldegree}. This proves the asserted isomorphism of
mixed Hodge structures, also when $D_0$ is singular.

\smallskip
\noindent\emph{Open restriction and free descent.}
The third arrow is onto on weight $-i$ by \eqref{weightseq}, since
the lowest weight before the twist $(-g)$ is $-i-2g$. For the last
arrow let $V$ be the representation of dimension $a$ used for the
approximation of $\mathsf P$ and $E\subset V$ its free open.
Over $\mathcal Z_\epsilon$ the space
$E\times^{\mathsf P}E_\epsilon^\circ$ is open in the associated
bundle with fibre $V$. The complement has codimension tending to
infinity with $M$. For fixed $i$ its homology in degrees $i+2a$
and $i+2a-1$ vanishes for $M$ large by the dimension bound, with
the corresponding common shift if a $T$-approximation is included.
Localization and vector bundle invariance give, suppressing $T$,
\[
 H_{i+2g}^{\BM,\mathsf P}(E_\epsilon^\circ)(-g)
   =H_{i+2a}^{\BM}(E\times^{\mathsf P}E_\epsilon^\circ)(-a)
   \simeq H_i^{\BM}(\mathcal Z_\epsilon).
\]
Here $b=a-g$ in \eqref{boreldegree}. All intermediate groups
in \eqref{descentchain} thus have the same lower weight bound.

\smallskip
\noindent\emph{Compatibility.}
Pulling \eqref{extensionblocks} back along $d$ replaces $E_1$
by $E_0$, including on the cyclic opens. Each bundle pullback
commutes with the proper pushforward by smooth base change,
and so does its inverse when it is an isomorphism. Open restriction
commutes with proper pushforward in the same Cartesian squares.
The approximation for free descent is pulled back from the
principal bundle, so this argument applies to the last arrow as
well. This proves the identity for $j_*$. Adding kernel flags
amounts to base change along the proper maps which forget those
flags. The action on the kernel flags factors through the kernel
factors of $L$, and the line classes pull back in every square.
For clarity, let $f:\widetilde D_1\to D_1$ forget two such flags,
and let $\widetilde E_1=E_1\times_{D_1}\widetilde D_1$. The map
$E_1\to D_1$ is $\mathsf P$-equivariant for the action on $D_1$
through $L$, although only its $L$-equivariant vector bundle
structure was used in the first arrow. Thus $\widetilde E_1^\circ$
is the pullback of the principal bundle to the flagged incidence
$\widetilde{\mathcal Z}_1$. With $\bar f$ the forgetful map on
incidences, the four squares just considered give
\[
       \Theta_1 f_* =\bar f_*\widetilde\Theta_1.
\]
The ranks $r,g$ are unchanged in $\widetilde\Theta_1$.
On fundamental classes the first arrow takes the total space
of the bundle, the third restricts it to the cyclic open, and
the other two identify the fundamental classes by the normalized
bundle isomorphisms. Hence a decorated fundamental class maps to
the fundamental class of the flagged incidence with the descended
decoration, or to zero for an empty open. This argument requires
no choice of a splitting of the open restriction.
\end{proof}

\subsection{Kernel flags and convolution}

\begin{lemma}\label{kernelconvolution}
For $b\in H_i^{\min}(\widehat Z_\delta)$ the class
$\rho_{\mu\nu}((p_\delta)_*b)$ is a sum over $S_T$ of ambient
images of compositions
\begin{equation}\label{twotowers}
                   F_1 * h * F_2^{\rm tr},
\end{equation}
where $F_1,F_2$ are decorated creation towers from $Y_\delta$ to
$Y_\mu,Y_\nu$, respectively, and $h$ is multiplication by a
tautological Chern polynomial on $Y_\delta$.
\end{lemma}

\begin{proof}
Choose a lift $\widetilde b$ under $\Theta_0$ by
Lemma~\ref{blockdescent}. Equations \eqref{ambientfactor} and
\eqref{descentchain} give
\[
 \rho_{\mu\nu}((p_\delta)_*b)
           =(q_\delta)_*\Theta_1(d_*\widetilde b).
\]
The $T$ and $G_\delta$ factors act trivially on $D_\epsilon$.
By K\"unneth and Proposition~\ref{unframed}, the ambient class
$d_*\widetilde b$, written by duality in the coefficient rings,
belongs to
\[
       S_T\otimes R_\delta\otimes \mathfrak I_\alpha\otimes \mathfrak I_\beta .
\]
Write the last two factors as linear combinations of decorated
kernel flags, taking homogeneous components in the displayed tensor
product. This replacement takes place in $D_1$. Before
pushing to $D_1$ the two kernels can have equal nonzero traces,
and the quotient can then have different invariants from the
endpoints.

By the compatibility in Lemma~\ref{blockdescent}, each flag product
after $\Theta_1$ is the proper pushforward of the corresponding
decorated incidence. Concretely, over $\mathcal Z_1$ it records
two flags of subrepresentations
\[
 K_j=K_j^0\supset K_j^1\supset\cdots\supset K_j^{b_j}=0
                 \qquad (j=1,2)
\]
with vertex-line quotients. The $R_\delta$ factor descends to the
Chern polynomial $h$ on the common quotient. At every stage
$U_j/K_j^a$ is cyclic. Its kernel over $C_\delta$ is
$K_j/K_j^a$, on which all arrows are strictly triangular with
respect to the induced flag. Thus each nonempty cycle has zero
trace on this kernel. The outputs vanish on it, so all framed
paths and cycle traces of the intermediate objects agree with
those of $C_\delta$.

The map $U_j/K_j^{a+1}\twoheadrightarrow U_j/K_j^a$ has kernel
$K_j^a/K_j^{a+1}$ killed by the arrows and outputs. It is a
one-step incidence. Conversely, pulling each successive kernel
back to the final endpoint recovers the flag. The constructions
commute with base change on families of vector bundles, so the
incidence is the fibre product of the two one-step towers over
$Y_\delta$, with the same tautological line classes.

One can check the degree of this identification before convolving.
Put $a_K=e(\alpha,\alpha)+e(\beta,\beta)$. For words $\vb_1,\vb_2$
write $\kappa=\kappa(\vb_1)+\kappa(\vb_2)$ as in the proof of
Proposition~\ref{unframed}. If the total polynomial degree of the
decorations, including $h$ and the $S_T$-coefficient, is $d$, then
the class on $D_1$ has homological degree $n=2(a_K-\kappa-d)$.
The nonempty flagged incidence has dimension $a_K-\kappa+r-g$,
by the bundle construction. Its decorated class has degree
\[
    2(a_K-\kappa+r-g)-2d=n+2r-2g=i,
\]
as required by \eqref{descentchain}.

To compute the refined intersections, each next step projects
smoothly to its lower object by the projective bundle description
in Section~\ref{sec:geom}. Thus at each intermediate diagonal one
map is flat, giving the ordinary fibre-product fundamental class.
Both towers are smooth over $Y_\delta$ by composition, so there
is no excess factor at the common quotient either. The projection
formula carries the line decorations and $h$ through these
intersections. Forgetting the intermediate objects gives precisely
the ambient image of \eqref{twotowers}.
\end{proof}

\begin{theorem}\label{generate}
For pairwise distinct slopes the $S$-algebra of operators on the
costalk lattice induced by $T$-equivariant correspondences in
\eqref{ext} after $\Phi_F$ and restriction to the line equals the
$S$-algebra generated by the one-step maps, tautological
multiplications and sector projections. Their images also agree
on every Jantzen layer.
\end{theorem}

\begin{proof}
Each listed generator is itself a correspondence, using the
decorated diagonal for tautological multiplication and the diagonal
of one sector for its projection. For the reverse inclusion, take
first a lowest-weight class. Apply \eqref{commonsum}, then
Lemma~\ref{kernelconvolution} to each term. The resulting sum of
convolutions has the prescribed ambient image. Lemma~\ref{test}
identifies its action after vanishing cycles with the given action.
For an arbitrary class, Lemma~\ref{minmaps} first supplies a
lowest-weight class with the same ambient image, and
Lemma~\ref{test} again applies. More precisely, for each $b$ we
have constructed $c\in\mathcal C_{\mu\nu}$ with
$\rho_{\mu\nu}(b-c)=0$ over $S_T$. The vanishing of the action
of $b-c$ holds after evaluation $z_s^0\mapsto\lambda_s t$,
and $S$-linearity gives the result for every linear combination
of the evaluated operators. This avoids any flatness assumption
on $S_T\to S$. Commutation with the local map in \eqref{cost}
lets us pass to each layer. The argument proves
equality of actions, without any injectivity assumption on
$\rho_{\mu\nu}$ or on the representation of the convolution algebra.
\end{proof}

\subsection{Perverse summands before taking vanishing cycles}

We choose the decomposition on $X_0$ before applying $\Phi_F$.
In particular, we do not need semisimplicity of the perverse sheaves
obtained by taking vanishing cycles. By the decomposition theorem
and relative hard Lefschetz \cite{BBD,Saito}, there is a
$T\times D$-equivariant splitting
\begin{equation}\label{dec}
 \cK_\nu\simeq\bigoplus_{a,s}\mathcal I_a[-s]\otimes V_{\nu,a,s},
 \qquad V_a=\bigoplus_{\nu,s}V_{\nu,a,s},
\end{equation}
where the $\mathcal I_a$ are pairwise nonisomorphic simple perverse
sheaves over $\C$ and the same indices are used for every sector.

Here are the equivariance details. The linearized relative
polarization defines a degree-two morphism in the equivariant
category. The induced Lefschetz maps between opposite perverse
cohomology objects are isomorphisms after forgetting equivariance,
hence also in the equivariant heart. The Lefschetz splitting
criterion then splits off the shifted perverse cohomology objects.
To split these further, let $H=T\times D$ and take two equivariant
perverse sheaves $P,Q$. The spectral sequence
\[
 H^p(BH,\Ext^q_{X_0}(P,Q))\ \Longrightarrow\ \Ext_H^{p+q}(P,Q)
\]
has constant coefficients because $H$ is connected, and the heart
condition gives $q\ge0$. The only term of total degree zero is
$(0,0)$, with no possible nonzero differentials into or out of it.
Thus the forgetful map on $\Hom$ is an isomorphism compatible
with composition. Apply this first to the endomorphisms of each
perverse cohomology object. Orthogonal idempotents projecting onto
the ordinary simple summands lift to orthogonal idempotents with
sum one. Their images exist in the equivariant heart. A second
application to pairs of these images lifts the isomorphisms between
copies of a given simple sheaf, including copies in different
sectors. This gives \eqref{dec} with a common index $a$.
Finally, the Lefschetz isomorphism from perverse degree $-s$ to
$s$ for $s\ge0$ gives
\begin{equation}\label{relative}
                      \dim V_{\nu,a,s}=\dim V_{\nu,a,-s}.
\end{equation}
When applying $\Phi_F$ we retain $T$-equivariance. The auxiliary
action of $D$ on the family will be used separately.

\begin{corollary}\label{sepoperators}
Fix $a,s,s',\nu,\mu$ in \eqref{dec} and a linear map
$A:V_{\nu,a,s}\to V_{\mu,a,s'}$. For every line with pairwise
distinct slopes the operator induced on the costalk by
$\one_{\mathcal I_a}\otimes A$ in this block and zero elsewhere
belongs to the algebra of Theorem~\ref{generate}. Its degree is
$s'-s$.
\end{corollary}
\begin{proof}
Compose the projection to the indicated source in \eqref{dec}
with $\one_{\mathcal I_a}\otimes A$ and the inclusion of the
target shifted by $[s'-s]$. The two perverse shifts then agree.
Forgetting $D$ gives a $T$-equivariant morphism in \eqref{ext}.
Both $\Phi_F$ and passage to the costalk preserve direct sums and
the projection and inclusion identities. Theorem~\ref{generate}
therefore realizes this single block, even when another simple
perverse summand occurs in the same sector with the same shift.
\end{proof}

\section{Local hard Lefschetz and elementary divisors}\label{sec:lefschetz}

\subsection{The unshifted local map}
In \eqref{dec} two gradings play different roles. Relative hard
Lefschetz pairs the shifts $s$ and $-s$ in $V_a$. The Jantzen index
will be determined by the local map for the \emph{unshifted} perverse
sheaf $\mathcal I_a$ after application of $\Phi_F$.
For the intersection complex of a contracting cone,
\cite[Thm.~5.6]{FH} identifies the cokernel of the local map with
the intersection cohomology of the projectivized cone, shifted by one.
Here $\mathcal P_a=\Phi_F\mathcal I_a$ is perverse, but we have no
identification of it with an intersection complex on its support.
We retain the contraction argument of \cite[Prop.~5.4]{FH} and
compute the cokernel by descending the pair $(\mathcal I_a,F)$
on an open set containing the punctured support. This keeps the
directions transverse to that support in the calculation of
vanishing cycles.

For $\diamond\in\{!,*\}$ and $z_s^0\mapsto\lambda_s t$, set
\[
 \begin{aligned}
 L_{a,\diamond}&=H_T^\bullet(i^\diamond\mathcal P_a),
 & H_{a,\diamond}&=L_{a,\diamond}\otimes_{S_T} S,\\
 J_a&\colon H_{a,!}\longrightarrow H_{a,*},
 & C_a&=\coker J_a.
 \end{aligned}
\]
The map is induced by $i^!\to i^*$. We sometimes write $J_a(\lambda)$
to indicate the specialization. By \eqref{dec} each $L_{a,\diamond}$
is, up to a shift, a graded direct summand of a free module in
Corollary~\ref{formality}. It is graded free. Indeed, lifts of a
homogeneous basis at the origin give a surjection from a graded free
module by graded Nakayama. Projectivity makes the kernel vanish
after reduction, so a second application of graded Nakayama kills
the kernel. Restriction to a cocharacter and to the origin commutes
with the idempotent defining the summand. In particular
\begin{equation}\label{eq:originsigns}
 \begin{aligned}
 (H_{a,!}/tH_{a,!})^j&=H^j(i^!\mathcal P_a)=0 &&(j<0),\\
 (H_{a,*}/tH_{a,*})^j&=H^j(i^*\mathcal P_a)=0 &&(j>0).
 \end{aligned}
\end{equation}
The vanishings follow from perversity, since $\Phi_F$ is normalized
to be perverse exact.

For orientation, let $H=\G$ act with weight $h>0$ on the affine
line and use $\C_{\mathbb A^1}[1]$. The equivariant Thom isomorphism
identifies the map at the origin with
$S\langle 1\rangle\xrightarrow{ht}S\langle-1\rangle$.
The punctured line has quotient a point with stabilizer $\mu_h$.
Its equivariant cohomology with these shifted coefficients has one
generator in degree $-1$. Thus the centre $-1$ in the next statement
already occurs for a smooth curve.

\begin{lemma}\label{localhl}
Among tuples of pairwise distinct slopes, let $\Omega_\psi$ consist
of those for which every $J_a$ is injective with finite-length
cokernel and
\begin{equation}\label{hl}
 t^r:C_a^{-1-r}\xrightarrow{\sim} C_a^{-1+r}
 \qquad (r\ge0).
\end{equation}
Then $\Omega_\psi$ is Zariski open and contains every strictly
increasing integral tuple.
\end{lemma}

We prove the assertion for integral slopes first. After that,
a graded elementary-divisor calculation will give a polynomial
defining the complement of $\Omega_\psi$.

\subsection{The contracting action and the quotient}
Fix integers $\lambda_1<\cdots<\lambda_N$ and use the homomorphism
$H=\G\to T$, $u\mapsto (u^{\lambda_s})_s$. We take equivariant
cohomology for the source $H$, so its degree-two generator is $t$
even if the homomorphism has a finite kernel.
Write $X_0=X_+\oplus X_{\le0}$ for its positive and nonpositive
weight subspaces. By proper direct image for vanishing cycles,
\[
 \supp\mathcal P_a\subseteq\supp\mathcal D_\nu
 \subseteq\pi_\nu(\crit f_\nu)
 \quad\text{if }V_{\nu,a,s}\ne0 .
\]
On the right, all cycle coordinates vanish. A nonzero framed
coordinate $B_\beta X_\gamma A_\alpha$ runs from $a_\alpha$ to $b_\beta^-$ in a single
orbit. At its endpoint \eqref{spectralbound} gives
$k_\beta-d_{i_\beta}\ge k_\alpha+d_{i_\beta}$. In particular $k_\beta>k_\alpha$, whence
$\beta>\alpha$ in the chosen order and its weight $\lambda_\beta-\lambda_\alpha$
is positive. This also explains why ties in the spectral exponents
may be ordered arbitrarily within an orbit. Thus the support lies
in $X_+$.

Write $X^\times=X_0\setminus\{0\}$ and let
$b:X_+\hookrightarrow X_0$ be the closed embedding.
The support condition gives $\mathcal P_a\simeq b_*b^*\mathcal P_a$.
Every $H$-weight on $X_+$ is positive, so
\cite[Prop.~5.4]{FH} applies to $b^*\mathcal P_a$. Hence
\[
 R\Gamma_H(X_0,\mathcal P_a)
 \simeq R\Gamma_H(X_+,b^*\mathcal P_a)
 \simeq R\Gamma_H(\{0\},i^*\mathcal P_a).
\]
The last isomorphism is restriction. The map into this term from
cohomology with support at zero is therefore induced by
$i^!\to i^*$. The localization triangle and
Corollary~\ref{formality} give
\begin{equation}\label{punct}
 \cdots\longrightarrow H_{a,!}^j\xrightarrow{J_a} H_{a,*}^j
 \longrightarrow H_H^j(X^\times,\mathcal P_a)
 \longrightarrow H_{a,!}^{j+1}\longrightarrow\cdots .
\end{equation}
If $X_+=0$, the middle cohomology on the punctured space is zero,
and the assertion for this cocharacter follows. Otherwise put
\[
 U=(X_+\setminus\{0\})\times X_{\le0},\qquad
 Y_U=\pi_\nu^{-1}(U).
\]
The inclusion $U\subset X^\times$ contains the entire punctured
support. It matters that $U$ is open in the ambient space.
For example, on $\mathbb A^2$ with weights $(1,-1)$ let $F=xy$.
The vanishing cycles of $\C_{\mathbb A^2}[2]$ vanish off the
origin, since $dF$ is nonzero there. On the positive axis the
restricted function is zero, so its normalized vanishing cycles
give back the restricted complex, even on the punctured axis.
In our construction $U$ retains every transverse direction while
removing the locus on which a geometric orbit quotient would
present difficulties.

\begin{lemma}\label{lem:coarsequot}
There are geometric quotients $Z=U/H$ and $\overline Y=Y_U/H$,
and the induced map $\bar\pi:\overline Y\to Z$ is projective.
The projection $Z\to\mathbb P_H(X_+)$ to weighted projective
space has a closed zero section. For a positive common multiple
$m_0$ of the positive coordinate weights, the character of weight
$m_0$ gives, up to duality, a line bundle $\mathcal L$ on $Z$ ample
on this section. The auxiliary action of $D$ descends, and $F|_U$
descends to a function $\bar F$ of $D$-weight one.
\end{lemma}
\begin{proof}
Grade $A=\C[X_0]$ by $g(uw)=u^n g(w)$ for $g\in A_n$.
The ring $A_{\ge0}=\bigoplus_{n\ge0}A_n$ is finitely generated,
since it identifies with $(A[v])^H$ by $g\mapsto gv^n$ on $A_n$
when $v$ has weight $-1$. Its degree-zero part is $A^H$.
For every positive coordinate $x$ of weight $h$, let
$S_x=\{x=1\}$ and $T_x=\pi_\nu^{-1}(S_x)$. Taking an $h$th
root of the nonzero coordinate $x$ gives finite \'etale covers
\[
 H\times S_x\longrightarrow U\cap\{x\ne0\},\qquad
 H\times T_x\longrightarrow Y_U\cap\{x\pi_\nu\ne0\},
 \qquad (u,w)\longmapsto uw ,
\]
where $x\pi_\nu$ denotes composition. The deck action is
$(u,w)\mapsto(u\zeta^{-1},\zeta w)$, $\zeta\in\mu_h$.
The orbit derivative of $x\pi_\nu$ at level one is $h$, so
every nonempty $T_x$ is smooth of dimension $D_\nu-1$.

The quotient charts are $S_x/\mu_h$ and $T_x/\mu_h$. For a
second positive coordinate $y$ of weight $h'$, adjoin on the
overlap the roots $v^{h'}=y(w)^{-1}$. The map $w\mapsto vw$
to the slice $y=1$ becomes independent of the root upon passing
to the quotient by $\mu_{h'}$. It therefore descends through
this finite \'etale cover. Replacing $w$ by $\zeta w$ for
$\zeta\in\mu_h$ replaces $v$ by $v\zeta^{-1}$, so we obtain a
morphism of quotient charts. The inverse and the cocycle
condition follow by composing the rescalings. On the base, the
chart ring is
\[
 (A[x^{-1}])_0=((A_{\ge0})[x^{-1}])_0
      \simeq \C[S_x]^{\mu_h}.
\]
Every monomial of positive weight contains a positive coordinate,
and a sufficiently large power remains of nonnegative weight after
division by that coordinate. Thus these charts cover
$Z=\operatorname{Proj}(A_{\ge0})$, separated and projective over
$\operatorname{Spec} A^H$. Projection to $X_+$ gives the map to
$\mathbb P_H(X_+)$. Setting all nonpositive coordinates to zero
cuts out its section on every chart, since taking invariants under
$\mu_h$ is exact.

On each chart $T_x\to S_x$ is projective by base change.
Its finite quotient is proper over $S_x/\mu_h$. Indeed the composite
$T_x\to S_x/\mu_h$ is proper, and the finite surjection
$T_x\to T_x/\mu_h$ gives universal closedness after any base
change. The finite group quotient of a quasi-projective variety
is separated and of finite type. To obtain a global relative
polarization, take the $m_0$th power of the linearized determinant
polarization on $Y_U$. A stabilizer on this chart is a subgroup of
$\mu_h$, so it acts trivially on every fibre of that power.
The quotient stack is locally noetherian and its coarse map is a
good moduli space map. Indeed locally the pushforward is the exact
invariant functor for a finite group on an affine cover pulled back
from the quotient, and the invariant structure sheaf is the
structure sheaf of the quotient. Thus \cite[Thm.~10.3]{Alper}
descends the power, with its commuting $D$-linearization by full
faithfulness. Over each affine base chart its pullback to $T_x$
is ample. Both spaces are proper over the chart, so ampleness
descends by \cite[Tag~0B5V]{Stacks}. This proves projectivity.

The powers $x^{m_0/h}$ give local frames for the pullback
$\mathcal L$ of $\mathcal O(m_0)$ on $\mathbb P_H(X_+)$ and
identify its pullback to $[U/H]$ with the indicated character
line, up to the convention for duals. For coordinate weights
$h_1,\ldots,h_d$, the finite surjection
$\mathbb P^{d-1}\to\mathbb P_H(X_+)$, $[u_i]\mapsto[u_i^{h_i}]$,
pulls $\mathcal O(m_0)$ back to $\mathcal O_{\mathbb P^{d-1}}(m_0)$.
This proves ampleness on the section. Finally $D$ commutes with
$H$ and preserves the weight subspaces. The $H$-invariant function
$F$ lies in $A_0$ and retains its $D$-weight on the quotient.
\end{proof}

\subsection{Descent of the sheaf and the function}
For an $H$-equivariant complex $K$ on $U$ write $\mathfrak d K$
for the derived direct image from $[U/H]$ to $Z$, shifted by $[-1]$.
Here the complex on the stack is normalized to pull back to $K$
on the atlas without a shift. For $c_x:S_x\to S_x/\mu_h$ this
definition reads
\begin{equation}\label{eq:localslice}
 (\mathfrak d K)|_{S_x/\mu_h}
   =\big(Rc_{x*}(K|_{S_x}[-1])\big)^{\mu_h}.
\end{equation}
Use $\mathfrak d_Y$ for the corresponding functor on $Y_U$.
These constructions use rational or complex coefficients.

\begin{proposition}\label{prop:vandescent}
The two descent functors are perverse exact. There are natural
isomorphisms
\begin{align*}
 \mathfrak d\, R(\pi_\nu|_{Y_U})_* &\simeq R\bar\pi_*\mathfrak d_Y,\\
 \mathfrak d\,\Phi_{F|_U}&\simeq\Phi_{\bar F}\,\mathfrak d,\\
 \mathfrak d_Y(\Q_{Y_U}[D_\nu])&\simeq\IC_{\overline Y}(\Q).
\end{align*}
In particular, the first two comparisons intertwine the action of
every equivariant endomorphism, including complex idempotents.
\end{proposition}
\begin{proof}
On the cover $H\times S_x$ the equivariant complex pulls back
from $S_x$. Smooth pullback of relative dimension one is perverse
exact with shift $[1]$, and the cover of the original open set is
\'etale and surjective. Thus $K|_{S_x}[-1]$ is perverse whenever
$K$ is perverse, and the same calculation gives exactness on
both halves of the perverse $t$-structure. Finite pushforward
and the averaging idempotent preserve this property. The argument
on $T_x$ is identical.

For the first comparison, compose the maps from $[Y_U/H]$ to $Z$
in the two orders. Explicitly, let $p_x:T_x\to S_x$ and
$\bar p_x:T_x/\mu_h\to S_x/\mu_h$ be the two projective maps
and $d_x:T_x\to T_x/\mu_h$ the finite quotient. For an equivariant
complex $K$ on $Y_U$ put $K'_x=K|_{T_x}[-1]$. Proper base change
along the slice and $c_x p_x=\bar p_x d_x$ give
\[
 \begin{aligned}
 \big(Rc_{x*}((R\pi_{\nu *}K)|_{S_x}[-1])\big)^{\mu_h}
 &\simeq (Rc_{x*}Rp_{x*}K'_x)^{\mu_h}\\
 &\simeq R\bar p_{x*}\big((Rd_{x*}K'_x)^{\mu_h}\big),
 \end{aligned}
\]
where $\pi_\nu$ is restricted to $Y_U$. The last equality uses
the splitting of the averaging idempotent. Both sides remove
one orbit dimension, so the comparison has degree zero.

For the second comparison, use the natural morphism from vanishing
cycles of a direct image to the direct image of vanishing cycles.
On the zero fibre, with inclusion $i_0$, the normalized functor
is $i_0^*R\underline\Gamma_{\{\mathrm{Re}\,\bar F\le0\}}$
\cite[\S2.3, (2.16)--(2.20)]{Kinjo}. The localization triangle
identifies sections
with support after pushforward with pushforward of sections
supported in the inverse image. Restriction to the zero fibre
then gives the base change morphism. On \eqref{eq:localslice}
this is proper base change for the finite map $c_x$ followed by
exact invariants. The pullback from the slice to its product with
$H$ commutes with vanishing cycles by smooth base change.
In particular, putting $K_x=K|_{S_x}[-1]$ and writing $F_x$
for the restriction of $F$, the chart comparison reads
\[
 \Phi_{\bar F}\big((Rc_{x*}K_x)^{\mu_h}\big)
 \simeq \big(Rc_{x*}\Phi_{F_x}K_x\big)^{\mu_h}
 \simeq (\mathfrak d\,\Phi_{F|_U}K)|_{S_x/\mu_h}.
\]
Here the averaging projector commutes with the comparison because
the latter is natural for the deck transformations. The morphism
is therefore an isomorphism on every chart. Its construction
before passage to charts gives compatibility on overlaps and
functoriality in $K$.

Finally $T_x$ is smooth, and $T_x\to T_x/\mu_h$ is finite, hence
small. Its direct image of $\Q_{T_x}[D_\nu-1]$ is the middle
extension of the permutation local system on a dense smooth
open of constant orbit type. Each fibre is a single orbit, so the
invariant part of this local system is canonically constant of
rank one, even with a nontrivial generic stabilizer. The middle
extension respects direct summands. The resulting invariant
intersection complexes agree on overlaps by the constant
section on the dense open.
\end{proof}

Fix $a$, and choose $\nu,s$ with $V_{\nu,a,s}\ne0$.
Write $\cK_{\nu,\Q}$ for the rational direct image defining
$\cK_\nu$. By Proposition~\ref{prop:vandescent},
\begin{equation}\label{eq:Md}
 \mathcal M=\pH^s R\bar\pi_*\IC_{\overline Y}(\Q)
  \simeq\mathfrak d\big((\pH^s\cK_{\nu,\Q})|_U\big).
\end{equation}
If $Y_U$ is empty the descended complex is zero. Otherwise
the finite charts show that every component of $\overline Y$
has dimension $D_\nu-1$. Its rational intersection complex underlies
a polarizable pure Hodge module of this weight. By projectivity
of $\bar\pi$ and the direct image theorem \cite{Saito}, the left
side of \eqref{eq:Md} therefore underlies a polarizable pure
Hodge module of weight $D_\nu-1+s$. We will apply the Hodge
theorem to this entire rational object. The projection $e_a$
onto one copy of $\mathcal I_a$ in
$\pH^s\cK_\nu$ need only exist over $\C$.

For $P=(\pH^s\cK_{\nu,\Q})|_U$ the definition of descent gives
\[
 R\Gamma_H(U,\Phi_{F|_U}P)
   \simeq R\Gamma(Z,\mathfrak d(\Phi_{F|_U}P))[1]
   \simeq R\Gamma(Z,\Phi_{\bar F}\mathcal M)[1].
\]
The complement of $U$ in $X^\times$ misses the closed support,
so restriction to $U$ computes the punctured cohomology. Taking
the image of the idempotent after extension of scalars gives
\begin{equation}\label{shift}
 H_H^j(X^\times,\mathcal P_a)
   \simeq e_a H^{j+1}(Z,\Phi_{\bar F}\mathcal M\otimes_\Q\C).
\end{equation}
The shift is the dimension of the orbit removed in
\eqref{eq:localslice}. To identify the operator, let
$\rho:[U/H]\to Z$ be the coarse map and $p:[U/H]\to BH$ the
structural map. The character calculation in
Lemma~\ref{lem:coarsequot} gives
\[
 \rho^*c_1(\mathcal L)=\pm m_0 p^*t
          \quad\text{in }H^2([U/H],\Q).
\]
By the projection formula for $\rho$, cup product by the left
side induces cup product by $c_1(\mathcal L)$ on the descended
cohomology. This formula is natural in the coefficient complex.
It persists under the comparison in Proposition~\ref{prop:vandescent}
and under projection by $e_a$, so it identifies the $t$-action
in \eqref{shift} up to the indicated nonzero scalar.

The right side of \eqref{shift} has finite total dimension, so
inverting $t$ kills the punctured term in \eqref{punct}.
The kernel of $J_a$ is therefore torsion in the free $S$-module
$H_{a,!}$ and vanishes. The long exact sequence now identifies
$C_a^j$ with \eqref{shift} in every degree.

\subsection{Hard Lefschetz on the projective support}
We specify the form of the theorem of Davison, Maulik,
Sch\"urmann and Szendr\H{o}i used below
\cite[\S2, Thm.~3.1 and Rems.~3.3--3.4]{DMSS}. Let $Z'$ be
quasi-projective, $f':Z'\to\mathbb A^1$ proper, and
$\mathcal M'$ a pure complex of mixed Hodge modules of weight $w$.
Suppose that the ordinary cohomology sheaves of
$Rf'_*\operatorname{rat}(\mathcal M')$ are locally constant on
$\C^\times$, where $\operatorname{rat}$ denotes rational realization.
Use the perverse-exact convention for $\Phi$, as in \eqref{cost}.
For the unipotent part $(\star=1)$ and its complement
(indexed by $\ne 1$), the degree-$j$ cohomology of
$\Phi_{f',\star}\mathcal M'$ on the zero fibre is pure of weight
$w+j+\epsilon_\star$, with $\epsilon_1=0$ and $\epsilon_{\ne1}=-1$.
If $\mathcal M'[n]$ is a pure Hodge module in the heart, $B$ is a
projective union of connected components of the support of the
rational vanishing cycles, and $L$ is ample on $B$, then for $r\ge0$
one has
\[
 c_1(L)^r:
 H^{n-r}(B,\Phi_{f',\star}\mathcal M'|_B)
    \xrightarrow{\sim}
 H^{n+r}(B,\Phi_{f',\star}\mathcal M'|_B)(r).
\]
There is no smoothness requirement on $Z'$ or strict-support
requirement on $\mathcal M'$. The action of $D$ below verifies
local constancy. The two monodromy parts have the same Lefschetz
centre, and we use the isomorphism for each. In particular, the
argument assumes neither purity of the vanishing-cycle sheaf nor
any identity of refined characters.

\begin{lemma}\label{lem:complexlefschetz}
Suppose cup product by $c^r$ gives an isomorphism
$A_r:H^{-r}(Z,\mathcal E)\to H^r(Z,\mathcal E)$ for a complex
$\mathcal E$ of sheaves of $\C$-vector spaces and $c\in H^2(Z,\C)$.
For any degree-zero idempotent $e:\mathcal E\to\mathcal E$, this isomorphism restricts to the images of $e$ in
the two degrees.
\end{lemma}
\begin{proof}
Write $e^j$ for the induced endomorphism in degree $j$.
Functoriality gives $A_re^{-r}=e^r A_r$. Consequently
$A_r^{-1}e^r=e^{-r}A_r^{-1}$, so the restrictions are inverse
to each other. This argument takes place after extending scalars
and requires no rational Hodge structure on the individual image.
\end{proof}

\begin{proof}[Proof of Lemma~\ref{localhl} for integral slopes]
The following table records the data for this application.
\begin{center}
\small
\renewcommand{\arraystretch}{1.12}
\begin{tabular}{@{}>{\raggedright\arraybackslash}p{.34\linewidth}>{\raggedright\arraybackslash}p{\dimexpr.66\linewidth-2\tabcolsep\relax}@{}}
\toprule
Hypothesis of \cite[Thm.~3.1]{DMSS} & Geometric input\\
\midrule
Proper morphism & Projection of the graph closure in
$\mathbb P^M\times\mathbb A^1$\\
Pure Hodge module in the heart & Middle extension of the whole
rational object in \eqref{eq:Md}, so $n=0$\\
Locally constant direct images over $\C^\times$ & Product decomposition
from the weight-one action of $D$\\
Projective union of components & Support inside the weighted projective
zero section, open and closed in the extended support\\
Ample line on that union & Restriction of $\mathcal L$ from
Lemma~\ref{lem:coarsequot}\\
\bottomrule
\end{tabular}
\end{center}

\noindent\emph{Support and ample line.}
Let $B=\supp\Phi_{\bar F}\mathcal M$, with reduced structure.
By \eqref{dec} the vanishing cycles of the entire
$\pH^s\cK_\nu$ are supported on $X_+$. The description on the
finite charts therefore places $B$ in the closed zero section
of $Z\to\mathbb P_H(X_+)$. Lemma~\ref{lem:coarsequot} shows
that $B$ is projective and that $\mathcal L|_B$ is ample.
If $B$ is empty then $C_a=0$ and there is nothing to prove.

\smallskip
\noindent\emph{Proper family and extension.}
Choose a $D$-equivariant locally closed embedding $Z\hookrightarrow
\mathbb P^M$. Concretely, choose $D$-eigenvector generators of
$A_0$ and of the degree-one part of a sufficiently divisible
Veronese of $A_{\ge0}$ generated in degree one over $A_0$.
The resulting embedding in a product of affine and projective
spaces gives the desired embedding by homogenization and the
Segre map. Take the closure $Z'$ of the graph of $\bar F$ in
$\mathbb P^M\times\mathbb A^1$. The projection $f'$ is projective,
and the graph is an invariant open $j:Z\hookrightarrow Z'$.
The middle extension $\mathcal M'=j_{!*}\mathcal M$ is pure of
the same weight by the extension theorem for pure Hodge modules
\cite{Saito}. Its underlying perverse sheaf is $D$-equivariant,
since \eqref{eq:Md} is equivariant and smooth pullbacks with the
dimension shift commute with middle extension.

\smallskip
\noindent\emph{Nonzero fibres and boundary.}
With the weight-one action on the base, the map
\[
 D\times (f')^{-1}(1)\longrightarrow (f')^{-1}(\C^\times),
 \qquad (u,w)\longmapsto uw
\]
has inverse $z\mapsto(f'(z),f'(z)^{-1}z)$. Equivariance identifies
the underlying complex on this product with the pullback of its
restriction to the second factor. Consequently the cohomology
sheaves of $Rf'_*\mathcal M'$ are locally constant over
$\C^\times$. Vanishing cycles restrict to those of $\bar F$
on the open graph, so $B$ is open in $\supp\Phi_{f'}\mathcal M'$.
Projectivity of $B$ and separatedness of $Z'$ make it closed
there as well. It is therefore a union of connected components
as required. No extension of $\mathcal L$ to the boundary is
needed.

\smallskip
\noindent\emph{Passage to the complex summand.}
Apply the quoted theorem, forget the Tate twists and sum the two
monodromy parts. Because $B$ supports the whole complex on $Z$,
we get isomorphisms
\[
 c_1(\mathcal L)^r:
 H^{-r}(Z,\Phi_{\bar F}\mathcal M\otimes_\Q\C)
   \xrightarrow{\sim}
 H^{r}(Z,\Phi_{\bar F}\mathcal M\otimes_\Q\C).
\]
By Lemma~\ref{lem:complexlefschetz} we may restrict the sum
to the image of $e_a$ on $Z$ without extending $e_a$ to $Z'$.
Write $\mathcal E=\Phi_{\bar F}\mathcal M\otimes_\Q\C$ and choose
$\sigma\in\{1,-1\}$ so that $\sigma m_0t$ corresponds to
$c_1(\mathcal L)$. The shift and the projection formula in
\eqref{shift} give the commutative square
\[
\begin{array}{ccc}
 C_a^{-1-r} &\xrightarrow{\ (\sigma m_0t)^r\ }& C_a^{-1+r}\\
 \big\downarrow{\scriptstyle\sim} &&\big\downarrow{\scriptstyle\sim}\\
 e_a H^{-r}(Z,\mathcal E)&\xrightarrow{\ c_1(\mathcal L)^r\ }&
 e_a H^r(Z,\mathcal E).
\end{array}
\]
The lower arrow is an isomorphism. Dividing the upper arrow by
$(\sigma m_0)^r$ proves \eqref{hl}. The centre $-1$ comes from
the orbit dimension and is independent of the perverse shift $s$.
\end{proof}

\subsection{A graded elementary-divisor criterion}
The following equivalence isolates the algebraic consequence of
the shift in \eqref{shift}. The graded string decomposition also
underlies \cite[Lemmas~5.2--5.3]{FH}. We use it to recover the
map between the two free modules, including the summands invisible
in its cokernel. Write $S\langle k\rangle$ for the free module
on one vector of degree $k$, with $\deg t=2$.

\begin{theorem}\label{smith}
Let $J:L\to L'$ be a homogeneous injection of degree zero between
finite graded free $S$-modules, with finite-length cokernel $C$.
Assume that the generator degrees of $L$ are nonnegative and
those of $L'$ are nonpositive. Then
$t^r:C^{-1-r}\to C^{-1+r}$ is an isomorphism for every $r\ge0$
if and only if $J$ has homogeneous bases in which it is a direct
sum of blocks
\begin{equation}\label{smith1}
 S\langle k\rangle\xrightarrow{\ t^k\ } S\langle-k\rangle,
 \qquad k\ge0.
\end{equation}
The multiplicity of the block with exponent $k$ is
$\dim (L/tL)^k=\dim (L'/tL')^{-k}$.
\end{theorem}
\begin{proof}
For $k>0$ the cokernel of \eqref{smith1} has a string with degrees
$-k,-k+2,\ldots,k-2$, symmetric about $-1$. The $k=0$ block has
zero cokernel. This proves one direction.

Conversely a nonzero entry modulo $t$ can occur only between
generators of the same degree, necessarily zero. Split off the
corresponding identity block by taking the image of the source
generator as a target basis vector and clearing its row. These
operations preserve degrees. After repetition the remaining
map has image in $tL'$, and $L'/tL'\simeq C/tC$ for the remaining
target.

For $r\ge0$ put $P_r=\ker(t^{r+1}:C^{-1-r}\to C^{1+r})$.
The isomorphism $t^{r+2}:C^{-3-r}\to C^{1+r}$ gives
\[
 C^{-1-r}=P_r\oplus t C^{-3-r}.
\]
Indeed, for $x\in C^{-1-r}$ there is a unique $y\in C^{-3-r}$
with $t^{r+2}y=t^{r+1}x$, and $x-ty\in P_r$.
Iterating the decomposition gives a basis in degrees $\le-1$.
Applying the Lefschetz isomorphisms to these bases gives bases
above $-1$. A basis vector of $P_r$ thus starts a string of
length $r+1$, since $t^r$ is injective on $C^{-1-r}$ and
$t^{r+1}P_r=0$.

Lift the initial vectors to homogeneous vectors $b_i\in L'$
of degrees $-k_i$, where $k_i$ are their string lengths.
They give a basis modulo $t$ and hence a graded free basis of
$L'$. The string decomposition identifies the kernel of $L'\to C$
with $\bigoplus_i S t^{k_i}b_i$. Its basis pulls back under $J$
to a basis of $L$ of degrees $k_i$. Restoring the identity blocks
proves the assertion, including the multiplicities.
\end{proof}

\subsection{A determinant for the set of slopes}
We give an explicit test for \eqref{hl} requiring only the
equivariant matrices of the local maps. It uses square submatrices
of the matrices before specialization. The full determinant alone
detects only invertibility over $\C(t)$.

\begin{proof}[Completion of the proof of Lemma~\ref{localhl}]
Choose homogeneous $S_T$-bases for each $L_{a,!}$ and $L_{a,*}$.
Applying Theorem~\ref{smith} at one strictly increasing integral
tuple, with \eqref{eq:originsigns}, shows that the two lists of
generator degrees can be arranged as
$k_1',\ldots,k_b'$ and $-k_1',\ldots,-k_b'$ for some $k_i'\ge0$.
These lists are independent of the slope tuple because reduction
modulo $t$ is specialization at the origin. Write
$B_a(\lambda)=J_a(\lambda)|_{t=1}$ in the chosen bases. Homogeneity
gives
\begin{equation}\label{eq:Jentries}
 J_a(\lambda)_{ij}=
 \begin{cases}
 B_a(\lambda)_{ij}\,t^{(k_i'+k_j')/2},
      &k_i'\equiv k_j'\pmod 2,\\
 0,&\text{otherwise}.
 \end{cases}
\end{equation}
Each nonzero $B_a(\lambda)_{ij}$ is a homogeneous polynomial of
ordinary degree $(k_i'+k_j')/2$.

For $d\ge0$ put $I_a(d)=\{i:k_i'\le d,\ k_i'\equiv d\pmod2\}$
and define $D_{a,d}=\det B_a(\lambda)_{I_a(d),I_a(d)}$, with
empty determinant one. We claim that
\begin{equation}\label{eq:detopen}
 \Omega_\psi=\{\lambda:\mathfrak D_\psi(\lambda)\ne0\},\qquad
 \mathfrak D_\psi(\lambda)=
 \prod_{b<c}(\lambda_c-\lambda_b)
 \prod_a\ \prod_{d\in\{k_i'\}_a}D_{a,d}(\lambda),
\end{equation}
where the inner product uses distinct generator degrees for $a$.
Proposition~\ref{attract} gives finitely many nonzero sectors,
and \eqref{dec} gives finitely many summands in each, so this
product is finite. Every term of $D_{a,d}$ has degree
$\sum_{i\in I_a(d)} k_i'$ when nonzero, by summing the row and
column contributions in \eqref{eq:Jentries}.

Fix $a$ and abbreviate $H_{a,!},H_{a,*}$ to $L,L'$. For $r=d+1$ we have
\[
 C_a^d/t^{d+1}C_a^{-d-2}
   \simeq (L')^d\big/\big(J_a L^d+t^{d+1}(L')^{-d-2}\big).
\]
Thus surjectivity of $t^r:C_a^{-1-r}\to C_a^{-1+r}$ is equivalent
to that of
\begin{equation}\label{eq:truncJ}
 L^d\xrightarrow{\ J_a\ } (L')^d/t^{d+1}(L')^{-d-2}.
\end{equation}
In the source the basis consists of $t^{(d-k_j')/2}$ times
generator $j$ for $j\in I_a(d)$. In the target the vector for
index $i$ has power $(d+k_i')/2$ and survives precisely when
this power is integral and at most $d$. This is the condition
$i\in I_a(d)$. Formula~\eqref{eq:Jentries} gives exactly the
square submatrix defining $D_{a,d}$. For each parity the index
set changes only at a generator degree. Thus \eqref{hl} forces
all the specified determinants to be nonzero.

Conversely the largest generator degree of each occurring parity
tests its entire parity block. Their determinants give $\det B_a$
up to sign. By \eqref{eq:Jentries},
$\det J_a(\lambda)=t^{\sum_i k_i'}\det B_a(\lambda)$.
Nonvanishing therefore implies injectivity and finite length.
For any such injection,
$\dim C_a^j=\dim (L')^j-\dim L^j$ is independent of the tuple.
The integral case gives symmetry about $-1$. Surjectivity from
\eqref{eq:truncJ} now gives the desired isomorphisms for $r\ge1$,
and $r=0$ is automatic. This proves \eqref{eq:detopen}.
The integral argument shows that every strictly increasing
integral tuple passes all tests simultaneously. For example,
$\mathfrak D_\psi(1,2,\ldots,N)\ne0$, which proves nonemptiness.
\end{proof}

In fact each $D_{a,d}$ is well defined up to a nonzero scalar
for the given local map. To see this, use the coefficient ring
$R_0=\C[\lambda_1,\ldots,\lambda_N]$ in degree zero and specialize
$z_s^0\mapsto\lambda_s t$ over $R_0[t]$. The two spaces in
\eqref{eq:truncJ} are then free $R_0$-modules on the displayed
bases. Any change of homogeneous $S_T$-bases induces invertible
changes of both $R_0$-bases, whose determinants lie in
$R_0^\times=\C^\times$. This proves the assertion. On the
distinct-slope locus the determinants test the local Lefschetz
conditions. We will relate their vanishing to purity in
Section~\ref{sec:chars}.

\begin{lemma}\label{lem:affineslopes}
The set $\Omega_\psi$ is stable under $\lambda'_s=A\lambda_s+B$
for $A\in\C^\times$ and $B\in\C$. For distinct slopes this change
identifies the special fibres with both their order and their
divisibility filtrations.
\end{lemma}
\begin{proof}
The diagonal torus acts trivially on $X_0$ and acts on the framed
representations by a simultaneous scalar change of bases in $V$.
Split $T$ as the product of the diagonal torus and the subtorus
with first coordinate one. The perverse sheaves in \eqref{dec}
are inflated from the second factor. Indeed one may restrict to
that factor and inflate again, and the underlying identity lifts
uniquely by the equivariant Hom calculation following \eqref{dec}.
Taking vanishing cycles and the local map commutes with this
inflation. The equivariant modules and map are consequently
obtained by extension of scalars from the differences
$z_s^0-z_1^0$. Indeed the Borel construction for the trivially
acting factor is a product with its classifying space, and the
K\"unneth isomorphism is natural for the map $i^!\to i^*$.
The differences specialize to $A(\lambda_s-\lambda_1)t$ for
$\lambda'$. The graded automorphism $t\mapsto At$ preserves
injectivity, length and \eqref{hl}. In bases extended from the
second factor the matrices depend only on the slope differences.
By the preceding basis-independence argument and homogeneity,
\[
 D_{a,d}(\lambda')=
 A^{\sum_{i\in I_a(d)} k_i'}D_{a,d}(\lambda)
\]
in any fixed homogeneous bases.

For the multiplicative lattice make the substitutions
\[
 t'=\frac{At}{1+Bt},\qquad z_i'=\frac{z_i}{1+Bt},\qquad
 1+\lambda_s't=(1+Bt)(1+\lambda_s t').
\]
The first substitution is an isomorphism of complete local rings.
Ratios in the kernels and logarithmic measures are preserved.
A mode of exponent $h$ changes by a factor $(1+Bt)^{\pm h}$
which specializes to one. The tests therefore correspond, as do
their common kernels and the divisibility conditions. In a slot
$z_i=c_i(1+u_i)$ one has $u_i'=(u_i-Bt)/(1+Bt)$, so the powers
of the labelled maximal ideals also correspond. Reduction modulo
$t$ gives the asserted identification of modules and filtrations.
\end{proof}

\begin{corollary}\label{two-slopes}
For $N=2$ one has $\Omega_\psi=\{\lambda_1\ne\lambda_2\}$ in
every finite type. For $N=1$ every slope belongs to $\Omega_\psi$.
\end{corollary}
\begin{proof}
The affine transformation with $A=\lambda_2-\lambda_1$ and
$B=\lambda_1$ carries $(0,1)$ to the given distinct pair.
Translations suffice for $N=1$.
\end{proof}

\subsection{The degrees in a Jantzen layer}
For $\lambda\in\Omega_\psi$ apply Theorem~\ref{smith} to $J_a$
and put
\[
 U_{a,k}=(H_{a,!}/tH_{a,!})^k=H^k(i^!\mathcal P_a).
\]
The blocks in \eqref{smith1} remain blocks after completion
$S\to R$. Their reductions modulo $t$ agree before and after
completion. On a block with exponent $r$ the inverse image of
$t^k S\langle-r\rangle$ is
$t^{\max(0,k-r)} S\langle r\rangle$, with the same formula over
$R$. The source generator
therefore survives in the $k$th divisibility subspace precisely
for $r\ge k$, and in the associated layer precisely for $r=k$.
Thus the image of the divisibility subspace in the ordinary costalk
is precisely the degree truncation
\begin{equation}\label{eq:intrinsictrunc}
 \im\big(J_a^{-1}(t^kH_{a,*})\longrightarrow H_{a,!}/tH_{a,!}\big)
  =\bigoplus_{r\ge k} H^r(i^!\mathcal P_a).
\end{equation}
Indeed each degree-$r$ generator survives or disappears together
with every other generator of that degree. The identity holds in
the fixed ordinary costalk by Corollary~\ref{formality}, independently
of the homogeneous bases and of $\lambda\in\Omega_\psi$.

Naturality of $i^!\to i^*$ in \eqref{dec} and the integral
comparison of Theorem~\ref{integral} give
\begin{align}
 (W_k)_\nu&=\bigoplus_{a,s}V_{\nu,a,s}\otimes
                         \bigoplus_{r\ge k}U_{a,r},\label{Wdecomp}\\
 Q_{k,\nu}&=\bigoplus_{a,s}V_{\nu,a,s}\otimes U_{a,k}.\label{Qdecomp}
\end{align}
The respective degrees are $s+r$ and $s+k$. For each $a,\nu$
the symmetry \eqref{relative} pairs the degrees $k+s$ and $k-s$
in the layer. In particular the multiplicity factor $U_{a,k}$
is concentrated in the single degree $k$, independently of
the dimension of this factor.

\section{Structure of Jantzen layers and composition series}\label{sec:finish}

\subsection{A Lefschetz criterion for semisimplicity}
We first separate the role of the local maps from that of the
operators. This also explains why the same simple type can be
recognized in different layers. Use $S=\C[t]$ with $\deg t=2$.
For a map $J:L\to L'$ of free $S$-modules put
\[
 W_k(J)=\im\bigl(J^{-1}(t^kL')
                   \longrightarrow L/tL\bigr).
\]

\begin{proposition}\label{abstractcriterion}
Consider a finite direct sum of maps
\[
 J=\bigoplus_{a,s}\one_{V_{a,s}}\otimes J_a,\qquad
 J_a:L_a\longrightarrow L'_a,
\]
where $V_{a,s}$ has degree $s$ and $J_a$ satisfies the hypotheses
and the Lefschetz isomorphisms of Theorem~\ref{smith}. Set
$V_a=\bigoplus_s V_{a,s}$, $U_a=L_a/tL_a$ and $U_{a,k}=U_a^k$.
Let an algebra $A$ act on $\bigoplus_a V_a\otimes U_a$.
Assume the following two properties.
\begin{enumerate}
\item Every operator is a sum of blocks $B\otimes f$ from
$(a,s)$ to $(b,s')$, where $f:U_a\to U_b$ is homogeneous of
nonnegative degree. For degree zero only $a=b$ is allowed and
$f$ is a scalar multiple of the identity of $U_a$.
\item Each elementary matrix on $V_a$, tensored with
$\one_{U_a}$ and extended by zero on the other summands, occurs
in the image, possibly up to terms of positive degree on $U$.
\end{enumerate}
Then the $W_k(J)$ are stable and the image on their associated
graded space is
\[
  \bigoplus_{a:\,U_a\ne0}\End_\C(V_a)\otimes\one_{U_a}.
\]
In particular every layer is semisimple. All its submodules are
graded for the total degree $s+k$.
\end{proposition}
\begin{proof}
In a block $S\langle d\rangle\xrightarrow{t^d}S\langle-d\rangle$
the image of the inverse divisibility condition modulo $t$ is
the whole source fibre for $k\le d$ and zero for $k>d$. Hence
\[
 W_k(J)=\bigoplus_a V_a\otimes U_a^{\ge k},\qquad
 W_k(J)/W_{k+1}(J)=\bigoplus_a V_a\otimes U_{a,k}.
\]
Operators of positive degree on the second factor raise this
filtration index strictly. They form an ideal among the allowed
operators, so taking degree zero on that factor respects sums and
composition. The first hypothesis bounds the image on all layers
simultaneously and the second realizes its matrix units.
Within a layer the submodules are sums of $V_a\otimes U'_a$ by
these matrix units. Every subspace $U'_a$ of $U_{a,k}$ is
homogeneous.
\end{proof}

\subsection{The image and its commutant}
Fix $\lambda\in\Omega_\psi$. In \eqref{dec} omit indices with
$U_a=\bigoplus_k U_{a,k}=0$. The remaining $V_a$ are nonzero.

\begin{theorem}\label{fullimage}
On $\bigoplus_k Q_k$ the image of $\U$ is
$\bigoplus_a\End_\C(V_a)\otimes\one_{U_a}$. In particular its
image in $\End_\C(Q_k)$ is
\begin{equation}\label{matrices}
       \bigoplus_{a:\,U_{a,k}\ne0}
                 \End_\C(V_a)\otimes\one_{U_{a,k}} .
\end{equation}
Each $Q_k$ is semisimple. The same $V_a$ carries the same simple
action wherever it occurs, and distinct indices give
nonisomorphic simple modules even across different layers.
\end{theorem}
\begin{proof}
Use the decomposition \eqref{dec} throughout, including for the
source and target of a correspondence. Applying $\Phi_F$ and then
the natural transformation $i^!\to i^*$ gives a direct sum of local
maps with $V_{a,s}=\bigoplus_\nu V_{\nu,a,s}$. By
Theorem~\ref{integral}, Lemma~\ref{localhl} and
\eqref{eq:originsigns}, the hypotheses on the maps in
Proposition~\ref{abstractcriterion} hold. We check the two
operator hypotheses on the common special fibre.

A correspondence of total degree $j$ is a morphism
$\cK_\nu\to\cK_\mu[j]$. Its block from $(a,s)$ to $(b,s')$ lies in
\[
 \Ext_T^{\,j+s-s'}(\mathcal I_a,\mathcal I_b)
 \otimes\Hom_\C(V_{\nu,a,s},V_{\mu,b,s'}).
\]
Write $r=j+s-s'$. For $r<0$ the first factor vanishes by the
perverse $t$-structure. For $r>0$ its action on ordinary costalks
after $\Phi_F$ sends $U_{a,k}$ to $U_{b,k+r}$. The latter lies
in $W_{k+1}$ by \eqref{Wdecomp}, independently of the target
shift $s'$. For $r=0$ Schur's lemma gives zero for distinct
simple sheaves and a scalar on a common simple sheaf. That scalar
acts on every degree of $U_a$. Restriction to the deformation
line and reduction at the origin commute with the projections
and inclusions of the fixed splitting. In particular no negative
power of $t$ enters the reduction. Proposition~\ref{action} gives
equality of the two images on the whole special fibre, so this
upper bound applies simultaneously to the loop operators.

For the other inclusion, choose a matrix unit from $V_{\nu,a,s}$
to $V_{\mu,a,s'}$. Its tensor product with $\one_{\mathcal I_a}$,
zero on all other blocks, has total degree $s'-s$ and unshifted
degree zero. Corollary~\ref{sepoperators} realizes its action by
one-step and diagonal operators. Proposition~\ref{action} therefore
realizes it by a single loop algebra element on the special fibre,
hence on every layer at once. This verifies the second hypothesis.
The central idempotents of the resulting product of matrix
algebras separate the different $a$ and the column modules are
simple. This proves the assertion.
\end{proof}

\begin{corollary}\label{doublecentralizer}
Writing $A_k$ for the image in \eqref{matrices}, one has
\[
 A_k'=\End_{\U}(Q_k)
  =\bigoplus_{a:\,U_{a,k}\ne0}\one_{V_a}\otimes\End_\C(U_{a,k}),
 \qquad (A_k')'=A_k .
\]
\end{corollary}
\begin{proof}
The central projections force a commuting endomorphism to
preserve each block. In a block the diagonal matrix units force it
to preserve every row $e_i\otimes U_{a,k}$, and the off-diagonal
units identify its actions on those rows. This proves the first
equality of algebras. Interchanging the two tensor factors gives
the second commutant.
\end{proof}

\subsection{Intermediate submodules}
\begin{proposition}\label{submodulevariety}
Every submodule $W_{k+1}\subseteq P\subseteq W_k$ is graded for
\eqref{norm}. For unique subspaces $U'_a\subseteq U_{a,k}$ one has
\begin{equation}\label{arbitraryquotient}
 \begin{aligned}
 P/W_{k+1}&=\bigoplus_a V_a\otimes U'_a,\\
 W_k/P&=\bigoplus_a V_a\otimes (U_{a,k}/U'_a).
 \end{aligned}
\end{equation}
For fixed multiplicities $m_a=\dim U'_a$, the variety of these
submodules, viewed inside the Grassmannian of the layer, is
isomorphic to
\[
 \prod_a\Gr(m_a,U_{a,k}),\qquad
 \dim=\sum_a m_a(\dim U_{a,k}-m_a).
\]
\end{proposition}
\begin{proof}
On the $a$-block and in a basis $(e_i)$ of $V_a$ the matrix units
give $E_{ji}(\sum_l e_l\otimes u_l)=e_j\otimes u_i$.
The space of coefficients so obtained is independent of the row
and is exactly $U'_a$. Conversely all the displayed sums are
stable under \eqref{matrices}. Since $U_{a,k}$ is concentrated in
degree $k$, every subspace of it is graded. The summands $V_a$
carry their shift gradings, and \eqref{Wdecomp} shows that the
preimage in $W_k$ of a graded subspace of $Q_k$ is graded.

For the assertion about varieties take the direct sum of the
tensor products of the tautological bundles with the fixed $V_a$.
It gives a morphism from the product of Grassmannians to the stated
submodule locus. In the other direction apply the central projection
for $a$ and then $E_{11}$ to the universal subbundle on this locus.
The resulting idempotent has constant rank $m_a$ and its image is
a subbundle of $e_1\otimes U_{a,k}$. These morphisms are inverse
by the matrix-unit calculation. The dimension formula follows
from the dimensions of the Grassmannians.
\end{proof}

\begin{remark}
The degree condition on $U_{a,k}$ is essential. Let a matrix
algebra act on $V\otimes(\C e_0\oplus\C e_1)$ through its natural
action on $V$, with $V$ in degree zero and $\deg e_i=i$. This
module is semisimple, yet $V\otimes\C(e_0+e_1)$ contains neither
homogeneous component of $v\otimes(e_0+e_1)$ for $v\ne0$.
Local hard Lefschetz excludes exactly this ambiguity within a
multiplicity space of a fixed layer.
\end{remark}

\subsection{The best representative of a fixed class}
\begin{lemma}\label{anyprefix}
Let $0\ne\xi=\sum_h\xi_h\in(W_k/P)_y$ be the decomposition into
homogeneous components. Then
\begin{equation}\label{homlift}
              2d_P(\xi)-\tau(\psi)_y=\min\{h:\xi_h\ne0\}.
\end{equation}
\end{lemma}
\begin{proof}
The content projections are in the quantum image by
Proposition~\ref{action}. They preserve the submodule and the
grading. By Lemma~\ref{compare} and Proposition~\ref{submodulevariety},
\begin{equation}\label{cosetfil}
 \pi_P(W_k\cap M_y^{\ge d})
     =\bigoplus_{h\ge 2d-\tau(\psi)_y}(W_k/P)_y^h .
\end{equation}
For the reverse inclusion, lift each component separately to the
same degree in $W_k\cap M_y$ and add the lifts. Let $h_0$ be the
least occurring degree. Since this degree occurs in $M_y$,
$d_*=(\tau(\psi)_y+h_0)/2$ is a nonnegative integer. The right
side of \eqref{cosetfil} contains $\xi$ at $d_*$ and excludes it
at $d_*+1$. This proves both attainment and maximality.
\end{proof}

\subsection{Highest vectors and extremal generators}
\begin{mainthm}\label{main}
For \eqref{weights}, including products in several orbits, take the
open set $\Omega_\psi$ of \eqref{eq:detopen}. It contains every
tuple $(A n_s+B)_s$ with $n_1<\cdots<n_N$ integers, $A\ne0$ and
$B\in\C$. For $\lambda\in\Omega_\psi$ the layers $Q_k$ are
semisimple. Fix $k\ge0$ and $W_{k+1}\subseteq P\subseteq W_k$.
For every nonzero highest $\ell$-weight vector $\xi\in(W_k/P)_y$,
\begin{equation}\label{goal}
                    2d_P(\xi)-\tau(\psi)_y=k .
\end{equation}
In particular, for $k>0$ there is a composition series
\[
 W_{k+1}=V_0\subset V_1\subset\cdots\subset V_m=W_k
\]
in which, after $V_{j-1}$ is fixed, one chooses a highest vector
of greatest content size in $W_k/V_{j-1}$ and lifts it with maximal
order in its coset. Its normalized order is $k$ at every step.
The same conclusion holds if one maximizes content size among
all single-content generators of simple submodules.
\end{mainthm}
\begin{proof}
The assertion on slopes is Lemmas~\ref{localhl} and
\ref{lem:affineslopes}. Apply Theorem~\ref{fullimage} and
\eqref{arbitraryquotient}. Every nonzero projection of $\xi$ onto
a simple copy is a Cartan eigenvector of the same $\ell$-weight
and is annihilated by all $e_{i,h}$. It generates that simple copy.
By the classification of simple highest $\ell$-weight modules
\cite[\S2.4]{N}, all nonzero projections belong to a single
isomorphism type, indexed by $a$.

Let $\Lambda$ be the finite weight of its highest $\ell$-weight
vector. The triangular decomposition exhibits the simple module
as the span of negative words applied to that vector. A nonempty
word lowers the finite weight by a nonzero sum of simple roots.
Hence the \emph{entire} weight space at $\Lambda$ is one-dimensional.
This argument makes no assertion about the number of finite-type
singular vectors at smaller weights. The top line has content $y$.
By the content decomposition and \eqref{relative},
\[
       \sum_s\dim V_{y,a,s}=1,\qquad
                    \dim V_{y,a,s}=\dim V_{y,a,-s}.
\]
The unique shift must therefore be zero. For a generator $v_+$ of
this line, $\xi=v_+\otimes\bar u$ with
$0\ne\bar u\in U_{a,k}/U'_a$. It generates
$V_a\otimes\C\bar u$ and has degree $k$ by \eqref{Qdecomp}.
Lemma~\ref{anyprefix} proves \eqref{goal}. The inverse image
of this simple submodule supplies the next term in the series.
Repeating with a highest vector of greatest content size terminates
because the dimension of the remaining quotient strictly decreases.

For the other choice of generators let $w_0$ be the longest element
of the finite Weyl group. Finite-dimensional type~$1$ integrability
gives Weyl symmetry of weight multiplicities, by the simple-root
strings. Thus $w_0\Lambda$ has multiplicity one and every weight
lies in $w_0\Lambda+\sum_i\N\alpha_i$, by applying $w_0$ to the top
weight bound. At finite weight $\mu$ the size of a content is
$\operatorname{ht}(\wt\psi-\mu)$, where $\wt\psi$ denotes the finite
weight of the vacuum. A generator of maximal size must project
onto a lowest line in each copy where its projection is nonzero.
Otherwise the lowest line of that copy, a single Cartan content by
one-dimensionality, would itself generate a simple submodule of
strictly greater size. The same relative symmetry puts these
lines in shift zero. Their sum is homogeneous of degree $k$, so
\eqref{homlift} applies. This gives the second series.
\end{proof}

\subsection{Independence of the embedded filtration}
\begin{corollary}\label{independence}
For $\lambda,\lambda'\in\Omega_\psi$, the unique isomorphism
$M(\lambda)\to M(\lambda')$ preserving the vacuum identifies
$W_k(\lambda)$ with $W_k(\lambda')$ for every $k$. It induces
isomorphisms of the layers preserving the grading at each content.
In particular $[Q_k:L(\eta)]$ is independent of the direction
in $\Omega_\psi$.
\end{corollary}
\begin{proof}
Use the common special fibre of Proposition~\ref{fixedfibre}.
Choose \eqref{dec} once over the framing torus, before restricting
to either line. After applying $\Phi_F$ and taking ordinary
costalks we have a single decomposition of $M_{\rm geom}$. In
that decomposition \eqref{Wdecomp} gives
\[
 \bar\iota_\lambda W_k(\lambda)
   =\bigoplus_{\nu,a,s}V_{\nu,a,s}\otimes
                    \bigoplus_{j\ge k}H^j(i^!\mathcal P_a)
   =\bar\iota_{\lambda'} W_k(\lambda').
\]
The equality holds for subspaces by \eqref{eq:intrinsictrunc}, since homogeneous Smith
reduction selects the entire degree truncation of each unshifted
costalk. No choice of a basis within a degree is involved. Changing
the splitting leaves the subspace on either side equal to the
intrinsically defined image of $W_k$ for the same fixed direction.
Transporting back via \eqref{commonfibre} proves the claim.
This comparison takes place on the special fibre. It does not
identify the two pairings over $R$.
\end{proof}

\section{Purity and canonical characters}\label{sec:chars}

For a filtered subquotient $X$ of $M$ put
\[
 S_X(v)=\sum_{x,h}v^{-h}\dim\gr_{\Fil}^h X_x\,\psi B(x),\qquad
 \gr_{\Fil}^h X_x=\Fil^h X_x/\Fil^{h+1}X_x .
\]
Write $S_\eta$ for the series of $L(\eta)$ with its intrinsic
order filtration. We use the partial order $\eta\le\psi$ if
$\eta=\psi B(y)$ for some content $y$. The coefficient of $\eta$
in $S_\eta$ is one, and every other monomial is strictly smaller.
All series in this section have finite support. At an intermediate
step the filtration on a simple factor comes from $M$ and need
not a priori agree with its intrinsic one.

\subsection{The order of a shuffle product}
Take a factor $X=V_j/V_{j-1}$ in the highest-vector series of
Main Theorem~\ref{main}, with $y=y_j$, $\eta=\psi B(y)$.
Let $F_j$ represent its chosen generator, of greatest possible
order. The based isomorphism
\[
 \theta:L(\eta)\longrightarrow X,\qquad
              E\longmapsto E*F_j\bmod V_{j-1}
\]
is well defined because both modules are simple with the same
highest $\ell$-weight. The expression on the right means the action
of a negative shuffle representative of $E$. We write
$\tau^\psi_\nu$ for the reduced correction from \eqref{tau} with
the indicated highest weight, and use the same symbol for a
content and its dimension vector.

\begin{lemma}\label{productorder}
For any content $\alpha$ and integer $b$,
\[
       \theta(\Fil^b L(\eta)_\alpha)
                    \subseteq\Fil^{b+k}X_{y+\alpha}.
\]
\end{lemma}
\begin{proof}
The signed pole vector changes by
$p^\eta_v-p^\psi_v=e(y,v)-e(v,y)$. The two expansions are
\begin{align*}
 \tau^\psi_{y+\alpha}-\tau^\psi_y
   &=\tau^\psi_\alpha+e(y,\alpha)+e(\alpha,y)-2\alpha\cdot y,\\
 \tau^\eta_\alpha
   &=\tau^\psi_\alpha+e(y,\alpha)-e(\alpha,y).
\end{align*}
Consequently
\begin{equation}\label{crossdegree}
 \tau^\psi_{y+\alpha}=\tau^\psi_y+\tau^\eta_\alpha+2\delta,
 \qquad \delta=e(\alpha,y)-\alpha\cdot y .
\end{equation}
The order of the arguments in $e(\alpha,y)$ is forced by the
application order. The slots of $F_j$ precede those of $E$.

By \eqref{norm} and \eqref{goal} the reduced representatives can
be chosen to have orders at least
\[
 d_E=\max\{0,\lceil(\tau^\eta_\alpha+b)/2\rceil\},\qquad
 d_F=(\tau^\psi_y+k)/2 .
\]
We first isolate the prescribed configurations. Include in the
interpolation sets every content of the relevant colour degree
in each module and every splitting of $y+\alpha$ of these degrees.
Choose an integer $D$ large enough to determine each special-fibre
class by Lemmas~\ref{jet} and~\ref{compare}, and so large that
\[
        D>d_E+d_F+|\delta|+\sum_v\binom{(y+\alpha)_v}{2}.
\]
Multiply each representative by a symmetric polynomial congruent
to one to order $D$ at its own content and to zero to order $D$
at the other configurations. These polynomials exist by averaging
the labelled Chinese remainder interpolants. The multiplications
do not change either class or decrease its required order. In
particular changing the representative of $E$ still gives the
same action on the chosen highest vector in $X$.

To estimate a rational summand, replace every local variable $u_a$
by $s u_a$ and use the valuation in $s$ over $\C(\ub)$. For a
regular germ this is its ordinary order. For a splitting of the
required contents the cross factors, up to units, are
\[
 \prod_{a\in F_j,\ c\in E}
 (u_a-u_c)^{E(v_c,v_a)-\delta_{v_cv_a}} .
\]
They have valuation exactly $\delta$, including when $\delta<0$.
The valuation of this summand is at least $d_E+d_F+\delta$.
For any other splitting one factor has order at least $D$ and
the possible loss is bounded by the total number of same-vertex
pairs. The same lower bound therefore holds for every summand.
Valuation cannot decrease on summing. The resulting shuffle
polynomial is regular by alternation, and removing the common
orthogonal factors is legitimate by Lemma~\ref{orthored}.
Here the reduced cross kernels have already been used, so no
further correction is subtracted.

Finally the normalized order is bounded below by
\[
 2(d_E+d_F+\delta)-\tau^\psi_{y+\alpha}
   =(2d_E-\tau^\eta_\alpha)+(2d_F-\tau^\psi_y)\ge b+k .
\]
A negative lower bound for ordinary order presents no problem,
since the order filtration is the whole space at such a threshold.
Passing to the image in $X$ proves the inclusion.
\end{proof}

\subsection{From inclusion to equality}
\begin{lemma}\label{strictness}
Suppose that $D=\bigoplus D^h$ and $E=\bigoplus E^h$ are
finite-dimensional graded spaces whose graded dimensions are
symmetric about zero. If an isomorphism of vector spaces
$\theta:D\to E$ sends $D^{\ge b}$ into $E^{\ge b}$ for every $b$,
then all these inclusions are equalities.
\end{lemma}
\begin{proof}
Let $d_b=\dim D^{\ge b}$ and $e_b=\dim E^{\ge b}$. We have
$d_b\le e_b$ and $d_{1-b}\le e_{1-b}$. Symmetry gives
\[
             d_b+d_{1-b}=\dim D=\dim E=e_b+e_{1-b}.
\]
Both inequalities must be equalities. Injectivity then gives
the result at the level of subspaces.
\end{proof}

\begin{proposition}\label{factorfil}
With the intrinsic filtration on $L(\eta)$ and the induced one
on $X$, the isomorphism above satisfies
\[
       \theta(\Fil^b L(\eta)_\alpha)=\Fil^{b+k}X_{y+\alpha}.
\]
In particular $S_X(v)=v^{-k}S_\eta(v)$.
\end{proposition}
\begin{proof}
On the intrinsic simple module the specialized additive pairing of
Lemma~\ref{compare} is perfect. Since a nonzero constant pairing
requires the two ordinary degrees to add to $\tau^\eta_\alpha$,
it pairs opposite normalized degrees perfectly. In $X$ the
dimensions in degrees $k+s$ and $k-s$ agree by \eqref{relative},
\eqref{Qdecomp} and \eqref{arbitraryquotient}. Regrade the target
by giving its degree $k+s$ the new degree $s$. Lemmas~\ref{productorder}
and~\ref{strictness} now apply to the corresponding content spaces.
Undoing the shift contributes $v^{-k}$ to the character.
\end{proof}

\begin{theorem}\label{charactermain}
For $\lambda\in\Omega_\psi$ and $k\ge0$ one has
\begin{equation}\label{layerformula}
        S_{Q_k}(v)=v^{-k}\sum_{\eta\le\psi}[Q_k:L(\eta)]S_\eta(v).
\end{equation}
In particular for every dominant $\eta<\psi$ the coefficient in
\eqref{introtransition} is
\begin{equation}\label{purityformula}
 P_{\vphi,\eta}(v,r)=\sum_{k>0}[Q_k:L(\eta)](rv^{-1})^k .
\end{equation}
\end{theorem}
\begin{proof}
An inclusion equipped with the intersection filtration and its
quotient equipped with the image filtration form a short exact
sequence at every threshold. Subtracting the dimensions at
successive thresholds proves additivity of the graded character.
For $k>0$ add Proposition~\ref{factorfil} along the composition
series. For $k=0$, $W_1$ is the radical of the specialization
of $B_R$, so $Q_0$ is $L(\psi)$ with its intrinsic order filtration
by Lemma~\ref{compare}. This proves \eqref{layerformula}.
The vacuum pairs to one, so its content is absent from the
positive layers. Triangularity of the $S_\eta$ permits coefficient
comparison and gives \eqref{purityformula}.
\end{proof}

\begin{corollary}\label{weighted}
For $\lambda\in\Omega_\psi$ and $\eta<\psi$, put
$m_\eta(z)=P_{\vphi,\eta}(1,z)$. Then
\[
 \begin{aligned}
 m_\eta(z)&=\sum_{k>0}\dim\Hom_{\U}(L(\eta),Q_k)\,z^k,\\
 m_\eta(1)&=[M:L(\eta)],&
 m_\eta'(1)&=\sum_{j\ge1}[W_j:L(\eta)] .
 \end{aligned}
\]
If $V_a\simeq L(\eta)$, the polynomial is
$\sum_{k>0}\dim H^k(i^!\mathcal P_a)z^k$.
\end{corollary}
\begin{proof}
Apply Theorems~\ref{fullimage} and~\ref{charactermain}.
The head has no copy of $L(\eta)$. A copy in $Q_k$ contributes
once to $[W_j:L(\eta)]$ for $1\le j\le k$, which proves the
derivative formula.
\end{proof}

\subsection{Canonical normalization}
We spell out the characterization used in the last step. Use the
notation $Y_{i,k}^{\circ}=Y_{i,q^k}$ and
$A_{i,k}^{\circ}=A_{i,q^k}$ in one orbit, inserting its representative
if necessary. The deformed product of \cite[\S6.12, (224)]{N} on Laurent
monomials is
\[
 m*_v m'=v^{\Gamma(m,m')}mm',\qquad
 \Gamma(Y_{i,k}^{\circ},(A_{j,l}^{\circ})^{-1})
        =\delta_{ij}(\delta_{k,l+d_i}-\delta_{k,l-d_i}).
\]
Here $\Gamma$ is biadditive and skew-symmetric, zero between
different orbits. Only differences from the exponent of the
highest monomial enter the normalized product. Thus the displayed
rule suffices for all computations below. Write $\psi^s=Y_{i_s,c_s}$.
For a family $C_\eta(v)$ with highest monomial $\eta$ of coefficient
one and remaining monomials strictly below it, put
\[
 \mathcal E_\psi(C)=v^{-\sum_{s<r}\Gamma(\psi^s,\psi^r)}
                 C_{\psi^1}*_v\cdots *_v C_{\psi^N}.
\]

We use the uniqueness characterization of the refined characters
of Hernandez \cite[Thm.~6.13]{Hernandez} in the conventions of
\cite[\S1.1, (5)--(9)]{N}. With $C_1=1$ the canonical family is determined
by the following three requirements for all dominant $\psi$.
\begin{enumerate}
\item $C_\psi(v^{-1})=C_\psi(v)$, with the monomials fixed.
\item For each $j$, $C_\psi$ belongs to the span over
$\Z[v^{\pm1},Y_{i,c}^{\pm1}:i\ne j]$ of the simple rank-one
$(q_j,v)$-characters for colour $j$. In this span one writes each
rank-one character as its highest monomial times a polynomial in
inverse simple roots and substitutes $Y_{j,c}$ and the full
$A_{j,c}^{-1}$ for the rank-one symbols. Products over distinct
$q_j^{2\Z}$-orbits are ordinary products, as in \cite[(114)]{N}.
\item For every ordered factorization as in Section~\ref{sec:main},
\[
 \mathcal E_\psi(C)-C_\psi
           \in\sum_{\eta<\psi} v^{-1}\Z[v^{-1}]\,C_\eta .
\]
\end{enumerate}

\begin{lemma}\label{uniquecharacter}
There is at most one family of finite Laurent polynomials with
the specified leading terms satisfying these three conditions.
\end{lemma}
\begin{proof}
First, any maximal monomial in a nonzero polynomial satisfying
condition~(2) is dominant. For a fixed colour $j$, expand the
polynomial in the indicated rank-one characters, distributing
the Laurent monomials in the other colours. Combine terms with
the same leading monomial. This is possible because its $j$-part
determines the rank-one highest weight and the other variables
determine the multiplier. The maximal leading monomials survive,
and every other term is below one of them. Thus any maximal
monomial is $j$-dominant. Apply this argument to each $j$.

For a fundamental $Y_{i,c}$ there is no strictly lower dominant
monomial. In fact, in an orbit meeting a nonempty content $x$,
consider the largest $p+d_j$ and smallest $p-d_j$ among its
vertices $(j,p)$. At each of these two distinct indices
$B(x)$ has an uncancelled negative factor. The neighbour terms
of $A_{j,q^p}^{-1}$ at colour $h$ have indices between
$p-|b_{jh}|+d_h$ and $p+|b_{jh}|-d_h$, strictly inside
$(p-d_j,p+d_j)$ by $|b_{jh}|<d_j+d_h$. One fundamental factor
cannot cancel both extremes. Consequently the difference of two
candidates for a fundamental character would have a maximal
monomial that is at once dominant and strictly lower, which is
impossible.

The normalized standard products are now fixed. Induct on the
nonnegative integer $\langle\wt\psi,2\rho^\vee\rangle$, where
$\rho^\vee$ is the half-sum of positive coroots. It decreases
strictly on passing to a lower dominant monomial. By condition~(3)
the difference of two candidates at $\psi$ is a finite sum of
common lower characters with coefficients in $v^{-1}\Z[v^{-1}]$.
The characters are linearly independent by their leading terms.
Condition~(1) therefore makes each coefficient invariant under
$v\mapsto v^{-1}$, forcing it to vanish.
\end{proof}

\begin{lemma}\label{gammashift}
For $m_s=\psi^s B(\nu^s)$ with $\sum_s\nu^s=\nu$ one has
\[
 \sum_{s<r}\bigl(\Gamma(m_s,m_r)-\Gamma(\psi^s,\psi^r)\bigr)
                         =-\Delta(\nu^\bullet).
\]
In particular, $S_M(v)=\mathcal E_\psi(S)$, where $S$ in
$\mathcal E_\psi(S)$ denotes the family of intrinsic shuffle
characters.
\end{lemma}
\begin{proof}
On one orbit the two Kronecker symbols pair a fundamental
monomial with a zero and a pole, respectively. Thus
$\Gamma(\psi^s,B(\nu^r))=-p^{(s)}\cdot\nu^r$. For $B(\nu^s)$
the signed pole vector at $w$ is $e(\nu^s,w)-e(w,\nu^s)$
by \eqref{tau}. Biadditivity and skew-symmetry give
\[
 \begin{aligned}
 \Gamma(m_s,m_r)-\Gamma(\psi^s,\psi^r)
  &=-p^{(s)}\cdot\nu^r+p^{(r)}\cdot\nu^s-e_{sr}+e_{rs},\\
 \tau_\nu-\sum_s\tau_{\nu^s}^{(s)}
  &=\sum_{s<r}\bigl(p^{(s)}\cdot\nu^r+p^{(r)}\cdot\nu^s
                +e_{sr}+e_{rs}-2\nu^s\cdot\nu^r\bigr).
 \end{aligned}
\]
Subtract $2\sigma(\nu^\bullet)$ in the second line. The dot
products between different $\nu^s$ cancel and the first identity
of the lemma follows from \eqref{delta}. The calculation uses
reduced degrees, justified by Lemma~\ref{orthored}. Distinct
orbits have no cross terms. The constant exponent on pairs of
highest monomials disappears under normalization.

Formula \eqref{bb} shifts the summand indexed by $\nu^\bullet$
by $\Delta(\nu^\bullet)$ and hence multiplies its character by
$v^{-\Delta(\nu^\bullet)}$. Proposition~\ref{fundamental}
identifies its one-line factors, and Theorem~\ref{integral}
identifies the left side with the order grading of $M$.
Summing gives the asserted product.
\end{proof}

\begin{theorem}\label{canonical}
For every dominant $\psi$ in finite type and every $q$ of infinite order,
\[
 S_\psi(v)=\chi_{q,v}(L(\psi)),\qquad
         \left.\chi_{q,v}(L(\psi))\right|_{v=1}=\chi_q(L(\psi)).
\]
\end{theorem}
\begin{proof}
The first two requirements for $S_\psi$ are
\cite[Thm.~1.4]{N}, which applies to all finite types.
For each ordered product choose a direction in $\Omega_\psi$.
By Lemma~\ref{gammashift}, additivity along $W_\bullet$ and
\eqref{layerformula},
\[
 \mathcal E_\psi(S)-S_\psi
  =\sum_{\eta<\psi}\left(\sum_{k>0}[Q_k:L(\eta)]v^{-k}\right)S_\eta .
\]
This verifies the third requirement. Lemma~\ref{uniquecharacter}
identifies the family with the canonical characters. At $v=1$
the dimensions in each content add to $\dim L(\psi)_x$, proving
the specialization. Both identities are independent of the
auxiliary direction.
\end{proof}

\subsection{A purity criterion for distinct slopes}
For the remainder of this section assume only that the slopes are
pairwise distinct. We will keep track of the unshifted degree even
when the local Lefschetz maps are not invertible. This gives a
converse to the purity implication without a semisimplicity
assumption on $Q_k$.

In the notation of Section~\ref{sec:lefschetz}, let
$H_a=H_{a,!}/tH_{a,!}$. Define the graded spaces
\begin{align*}
 \mathcal F_{a,k}&=\im\bigl(\{z\in H_{a,!}: J_a z\in t^k H_{a,*}\}
                    \longrightarrow H_a\bigr),\\
 T_{a,k}&=\mathcal F_{a,k}/\mathcal F_{a,k+1}.
\end{align*}
The $\mathcal F_{a,k}$ are graded because $J_a$ is homogeneous. For distinct
slopes Theorem~\ref{integral} and \eqref{split} show that
$J_\nu^{\rm loc}$ is invertible over $\C(t)$ in every sector.
The same holds for every $J_a$ by the direct sum splitting, so
the descending filtration of $H_a$ terminates. Without invoking
\eqref{hl}, naturality gives
\begin{equation}\label{unshiftedpieces}
  Q_{k,\nu}=\bigoplus_{a,s,d}V_{\nu,a,s}\otimes T_{a,k}^{d},
                  \qquad \deg=s+d .
\end{equation}
Here $d$ denotes the unshifted cohomological degree, which is
nonnegative by \eqref{eq:originsigns}. In the generic case
$T_{a,k}^d$ vanishes unless $d=k$.

\begin{lemma}\label{secondary}
The sum $R_k^{\ge p}$ of the terms in \eqref{unshiftedpieces}
with $d\ge p$, over all $\nu$, is a graded submodule of $Q_k$.
On $R_k^{\ge p}/R_k^{\ge p+1}$ the loop image is
\[
       \bigoplus_{a:\,T_{a,k}^p\ne0}
                   \End_\C(V_a)\otimes\one_{T_{a,k}^{p}} .
\]
Each simple copy in this quotient, with its induced order
filtration, has character $v^{-p}S_\eta(v)$ for its highest
$\ell$-weight $\eta$.
\end{lemma}
\begin{proof}
In the block calculation of Theorem~\ref{fullimage}, the
unshifted Ext degree $r$ is nonnegative for every nonzero block.
The maps on the two sides of the natural transformation
$i^!\to i^*$ commute with $J_a,J_b$, so such a block preserves
the divisibility index in the sense of mapping $\mathcal F_{a,k}$ into
$\mathcal F_{b,k}$. On their associated quotients its unshifted degree
is still $r$. Hence it carries $T_{a,k}^d$ into $T_{b,k}^{d+r}$.
This proves stability by Proposition~\ref{action}. Only $r=0$
survives on the indicated quotient. The elementary matrices in
the proof of Theorem~\ref{fullimage} are
available for all distinct slopes by Corollary~\ref{sepoperators}.
This proves the image assertion.

Choose a flag of subspaces in each $T_{a,k}^p$. Its associated
simple factors lift to a series of graded submodules between
$W_{k+1}$ and $W_k$ by successively taking inverse images, starting
at the largest $p$. The grading here is the total degree in
\eqref{unshiftedpieces}. In any one factor the top finite weight
line has shift $s=0$ by \eqref{relative} and the argument of
Main Theorem~\ref{main}. Its normalized degree is $p$. The
intersection and projection formula \eqref{cosetfil} applies to
these graded preimages, so a highest vector has a representative
of normalized order $p$. In Lemma~\ref{productorder} the index $k$
enters only through the order of this representative. Replacing it
there by $p$ gives the corresponding inclusion with shift $p$.
The symmetry in the factor is about $p$ by \eqref{relative}.
The argument of Proposition~\ref{factorfil} gives the claimed
character. This argument applies to every choice of a line in a
multiplicity space.
\end{proof}

\begin{theorem}\label{puritycriterion}
For pairwise distinct slopes the expansion \eqref{introtransition}
exists with nonnegative Laurent coefficients. The following
conditions are equivalent.
\begin{enumerate}
\item All the lower coefficients belong to $\N[rv^{-1}]$.
\item $T_{a,k}^d=0$ whenever $d\ne k$, for every $a,k$.
\item $\mathfrak D_\psi(\lambda)\ne0$ in \eqref{eq:detopen}.
\end{enumerate}
\end{theorem}
\begin{proof}
Let $n_{k,d}(\eta)$ count copies of $L(\eta)$ in
$R_k^{\ge d}/R_k^{\ge d+1}$. By Lemma~\ref{secondary} and
additivity,
\[
 \sum_{k\ge0} r^k S_{Q_k}(v)
   =\sum_{\eta,k,d} n_{k,d}(\eta)\,r^k v^{-d}S_\eta(v).
\]
The head $Q_0=L(\psi)$ is simple with its intrinsic order
filtration, and the vacuum has degree zero. Hence the only head
term is $(\eta,k,d)=(\psi,0,0)$. No positive layer contains
$L(\psi)$. Since there is no cancellation and every nonzero
$T_{a,k}^d$ contributes a simple factor, triangular uniqueness
proves the equivalence of the first two conditions.
Theorem~\ref{smith} gives the implication from the third to the second.

Suppose now that the second condition holds. Fix $a$ and arrange
the degrees of the source generators as $k_1'\le\cdots\le k_b'$
as in \eqref{eq:Jentries}, pairing the target degrees with their
negatives. Ordinary Smith reduction over $\C[[t]]$ shows that the
number of exponents equal to $k$ is $\dim T_{a,k}$.
By the second condition this is $\dim H_a^k$, since the filtration
on the degree-$k$ subspace has only one nonzero layer. Thus the
ordered Smith exponents are precisely $k_1',\ldots,k_b'$.

For a generator degree $d$ put $h=\#\{i:k_i'\le d\}$. The least
valuation of an $h\times h$ minor is $\sum_{i\le h}k_i'$ by Smith
reduction. For row and column sets $I,J$ of size $h$, homogeneity
in \eqref{eq:Jentries} gives every nonzero such minor valuation
\[
             \frac12\left(\sum_{i\in I}k_i'+\sum_{j\in J}k_j'\right).
\]
Since the first $h$ indices include every occurrence of degree $d$, equality with the
least valuation forces $I=J=\{1,\ldots,h\}$. In particular the
leading submatrix of $B_a(\lambda)$ through degree $d$ is invertible.
It splits by parity. The determinant of its parity-$d$ block is
$D_{a,d}$, which is therefore nonzero. Running through every $d$
and $a$ proves the third condition.
\end{proof}

Theorem~\ref{puritycriterion} describes purity on the distinct-slope
locus. The proof uses the semisimple quotients of a second filtration
on a possibly nonsemisimple layer. It gives no converse from
semisimplicity alone to the determinant condition.

\section{Exceptional hypersurfaces and nonsemisimple Jantzen layers}\label{sec:examples}

Write $Y_{i,p}^{\circ}=Y_{i,q^p}$ and label a vertex
by $(i,p)$. In rank one we suppress the colour and write $Y_p$ for
$Y_{1,q^p}$. Throughout this section the slopes are pairwise distinct.
We first illustrate the shifts and signs in two small examples.
We then determine the full purity locus for $Y_0^nY_2^m$ and
construct exceptional components of unbounded degree.

\subsection{Two factors in type \texorpdfstring{$A_1$}{A1}}
Take $\psi=Y_0Y_2$ and slopes $a,b$. The two input vertices are
$x=1$ and $z=3$, with one arrow $z\to x$. The outputs are at $-1$
and $x$. A single fundamental module has the two contents given by
the vacuum and its input vertex. Thus \eqref{bb} gives precisely
the four rows below, all of rank one. The displayed pairing is on
the word decorated by one, with the listed application order.
\begin{center}
\begin{tabular}{@{}ccccc@{}}
\toprule
Word & Monomial & $\tau_\nu$ & $B_\nu(1,1)$ & Layer\\
\midrule
$\varnothing$ & $Y_0Y_2$ & $0$ & $1$ & $0$\\
$x$ & $1$ & $-1$ & $(a-b)t$ & $1$\\
$z$ & $Y_0Y_4^{-1}$ & $0$ & $1$ & $0$\\
$z,x$ & $Y_2^{-1}Y_4^{-1}$ & $0$ & $1$ & $0$\\
\bottomrule
\end{tabular}
\end{center}
Indeed the single-slot test at $x$ is
$[u^{-1}](u-bt)/(u-at)=(a-b)t$. At $z$ it is
$[w^{-1}](w-bt)^{-1}=1$. For the last row \eqref{res} gives
\[
 [w^{-1}u^{-1}]\frac{u-bt}{(w-bt)(u-at)(u-w)}=1
                   \qquad (|t|\ll|w|\ll|u|).
\]
The residue at $w=bt$ cancels $u-bt$. These words are integral
generators. For the only nonunit test, at $x$, the module is
$S[u]/(u-at)$ by evaluation. The other three unit tests already
force primitivity in a rank-one lattice.

Geometrically $Y_x=\mathbb A^1$. Normalize its nonzero input to
one. The remaining coordinate is the output to the second line,
of weight $b-a$ on restriction, and the potential is zero.
The compact flag is the origin. The costalk and stalk are
$S\langle1\rangle$ and $S\langle-1\rangle$, and the natural map
is multiplication by the equivariant Euler class $(b-a)t$.
The sign $(-1)^{l\cdot x}$ in \eqref{flagsign} gives the test in
the table. The integral interpretation with a torus is literal
for integer weights and extends by substitution for complex slopes.

The vacuum and $Y_z$ are points. In the last row fix the input
at $z$. The input at $x$ and the arrow $z\to x$ give a nonzero
pair modulo simultaneous scaling. The output supplies the fibre
coordinate of $\mathcal O_{\mathbb P^1}(-1)$. The potential is
the product of this coordinate with the arrow in the chart where
the input at $x$ is one. It has one nondegenerate critical point,
on the zero section at the vanishing arrow. Thus the normalized
vanishing cycles there have a single degree-zero generator,
in agreement with the unit test. The vacuum and the two nontrivial
monomials in layer zero give
\[
 S_\psi=Y_0Y_2+Y_0Y_4^{-1}+Y_2^{-1}Y_4^{-1},\qquad
 \sum_k r^k S_{Q_k}=S_\psi+rv^{-1}.
\]
In this example $\Omega_\psi=\{a\ne b\}$ by
Corollary~\ref{two-slopes}.

\subsection{Six spectral vertices in type \texorpdfstring{$B_2$}{B2}}
Use the Cartan matrix of Example~\ref{wheelB}. Take
$\psi=Y_{1,0}^{\circ}Y_{1,6}^{\circ}$ and slopes $a,b$.
The two strings of vertices are
\[
 \begin{aligned}
 x_1&=(1,1), & x_2&=(2,3), & x_3&=(1,5),\\
 z_1&=(1,7), & z_2&=(2,9), & z_3&=(1,11).
 \end{aligned}
\]
Write $X_i$ and $Z_j$ for the first $i$ and $j$ vertices of
these strings, allowing the empty prefix.

We verify the one-line input explicitly. For $Y_{1,0}^{\circ}$
each $X_i$ gives a nonzero class. On the prefix the internal arrows
are precisely $x_1\to x_2\to x_3$, truncated at $i$, and the test
in this order extracts first at $u_1=at$ and then at
$u_h=u_{h-1}$. Its value is one. The four monomials, in order,
are
\[
 Y_{1,0}^{\circ},\qquad
 \frac{Y_{2,1}^{\circ}}{Y_{1,2}^{\circ}},\qquad
 \frac{Y_{1,4}^{\circ}}{Y_{2,5}^{\circ}},\qquad
 (Y_{1,6}^{\circ})^{-1}.
\]
To check exhaustiveness, any finite-type dominant constituent
has highest weight $\omega_1-n_1\alpha_1-n_2\alpha_2$ for
$n_i\ge0$. Its fundamental-weight coefficients are
$1-2n_1+2n_2$ and $n_1-2n_2$. Nonnegativity forces $n_1=n_2=0$.
The top has multiplicity one. The Weyl dimension formula gives
$2\cdot1\cdot(3/2)\cdot(4/3)=4$, so the list is complete.
Translation by six gives the second list. This proves from
\eqref{bb} that all sixteen contents $X_i+Z_j$ have rank one
and that there are no others.

The only additional arrow on their union is $z_1\to x_3$.
It is vertical of colour one. There is an output at $x_3$ for
the second line. Take the word $Z_j$ followed by $X_i$, each in
increasing order, so that every present arrow goes forward.
Its word polynomial is one. For $i<3$ both chain residues are
independent and give one. For $i=3$ the output gives $u_3-bt$.
If $j>0$, the mixed denominator $u_3-w_1$ cancels it after
$w_1=bt$. If $j=0$, the last residue evaluates it at $u_3=at$.
Thus the complete matrix of scalar tests, with rows $i=0,1,2,3$
and columns $j=0,1,2,3$, is
\[
 \left(B_{X_i+Z_j}(1,1)\right)_{i,j}
   =\begin{pmatrix}
   1&1&1&1\\1&1&1&1\\1&1&1&1\\(a-b)t&1&1&1
   \end{pmatrix}.
\]
The exceptional entry has valuation one, so its word cannot be
divisible by $t$ in an integral lattice with integral pairing.
All entries are therefore computed in generators at $t=0$.
Equivalently the global form has fifteen unit elementary divisors
and one divisor of order one. For clarity, writing $\mathbf 1_C$ for the indicator of a
condition $C$, the correction is
\[
 \begin{aligned}
 \tau_{X_i+Z_j}
 &=\mathbf 1_{i>0}+\mathbf 1_{j>0}-\mathbf 1_{i=3}
   +\max(i-1,0)+\max(j-1,0)\\
 &\qquad+\mathbf 1_{i=3,\,j>0}-i-j
  =-\mathbf 1_{i=3,\,j=0}.
 \end{aligned}
\]
The last arrow contributes $\mathbf 1_{i=3,\,j>0}$, which cancels
the output contribution exactly when the second prefix is nonempty.

For $X_3$ alone, cyclicity forces the first input and both
horizontal arrows to be nonzero. Set them to one by the three
changes of basis. The remaining output gives $Y_{X_3}=\mathbb A^1$
with $f_{X_3}=0$ and compact flag at zero. For $X_3+Z_1$ there
are two incoming scalars at $x_3$, from $x_2$ and $z_1$. After
normalizing the other nonzero data these scalars are homogeneous
coordinates on $\mathbb P^1$. The output gives the fibre of
$\mathcal O(-1)$ and its product with the second scalar is the
potential. The horizontal part of the potential vanishes since
there is no oriented cycle on these vertices. The unique critical
point is again nondegenerate. This accounts geometrically for
the change from an order-one divisor to a unit.

In particular $Q_1=L(1)$ and $\dim Q_0=15$. Writing $m_i$
for the four monomials above and $m'_j$ for their translates, we have
\[
 \sum_{k\ge0}r^kS_{Q_k}(v)
   =\sum_{\substack{0\le i,j\le3\\(i,j)\ne(3,0)}}m_i m'_j
      +rv^{-1}.
\]
Here $m_3m'_0=1$ and it is the only pair with product one. The admissible set is again $a\ne b$.

\subsection{Two adjacent spectral parameters in type \texorpdfstring{$A_1$}{A1}}

Take $\psi=Y_0^nY_2^m$ with $n,m\ge1$. Put $h=\min(n,m)$ and
$l=\max(n,m)$. Write $a_1,\ldots,a_h$ for the slopes of the
shorter list of factors, taking the $Y_0$ list in case of a tie,
and $c_1,\ldots,c_l$ for the other slopes. Define
\begin{equation}\label{eq:rankmoments}
 \begin{aligned}
 P_c(X)&=\prod_{j=1}^l(X-c_j),&
 \mu_s&=\sum_{p=1}^h
      \frac{a_p^s P_c(a_p)}{\prod_{q\ne p}(a_p-a_q)}
                    &&(s\ge0),\\
 \Delta_0&=1,&
 \Delta_d&=\det(\mu_{i+j})_{0\le i,j<d}
                    &&(1\le d\le h).
 \end{aligned}
\end{equation}

\begin{theorem}\label{twostring}
For $\psi=Y_0^nY_2^m$ and pairwise distinct slopes, the following
conditions are equivalent.
\begin{enumerate}
\item All lower coefficients in \eqref{introtransition} are pure.
\item Every Jantzen layer is semisimple.
\item $\Delta_1\cdots\Delta_h\ne0$.
\end{enumerate}
If any determinant vanishes, a positive layer fails to be
semisimple already on testing the Cartan action one root below
the highest weight.
\end{theorem}

\begin{proof}
\emph{Reduction to matrices.}
Write $E=\C^n$, $W=\C^m$ for the two framing spaces. By
\eqref{verticalzero} and cyclicity only the vertices $x=1$ and
$z=3$ can occur on the critical locus. Write $X=V_x$, $Z=V_z$,
$r=\dim X$, $s=\dim Z$. The data are
\[
 A:E\to X,\qquad D:W\to Z,\qquad
 \theta:Z\to X,\qquad B:X\to W,\qquad
 f=\tr(DB\theta).
\]
Cyclicity says that $D$ and $(A,\theta)$ are onto. Varying $B$
and $\theta$ gives $\theta D=0$ and $DB=0$, so $\theta=0$ and
$A$ is onto at every critical point. These conditions suffice.
In particular $r\le n$ and $s\le m$.

Near this locus take $A,D$ as the universal quotients on the
product of the two quotient Grassmannians. Locally split $D$.
Then $B$ has a component in $\Hom(X,\ker D)$ and a component
$DB$ dual to $\theta$ under the trace. The normal function is
the sum of $rs$ products of paired coordinates. Its vanishing
cohomology has rank one, with the normalized shift removing
$2rs$ from the ambient dimension. The resulting local system is
constant since the critical locus is a vector bundle on a product
of Grassmannians, hence simply connected. It is also equivariantly constant since $T$ is connected.
The same formula holds
for $rs=0$ by $\Phi_0=\mathrm{id}$. Thus $\mathcal D_\nu$ is the
proper direct image of the shifted constant sheaf on
\[
 C_{r,s}=\{(E\twoheadrightarrow X,\ W\twoheadrightarrow Z,\
                         B:X\to\ker D)\}
 \xrightarrow{\ \rho\ }\Hom(E,W),\qquad \rho=BA ,
\]
where quotients are taken up to isomorphism. Indeed the remaining
framed paths vanish there. We include the entries of $BA$ among
the coordinates of $X_0$ and use the closed embedding of
$\Hom(E,W)$ given by setting the remaining coordinates to zero.
Extension along this embedding preserves the stalk and costalk
at the origin. The shift is $\dim C_{r,s}$.
The map is projective since it forgets a pair of subspaces
$\ker A\subseteq\ker(BA)$ and $\ker D\supseteq\im(BA)$
of prescribed dimensions.

Let $\mathcal J_d$ be the perverse intersection complex of the
matrices of rank at most $d$, extended by zero. The map $\rho$ is
$\GL(E)\times\GL(W)$-equivariant. The orbits are the rank strata
and their stabilizers are connected, as is seen by choosing bases
of the kernel and image and extending them. In these bases the
stabilizer is an extension of a product of general linear groups
by a unipotent group. Thus the equivariant local systems on the
strata are constant. The decomposition theorem gives only the
$\mathcal J_d$ in each perverse cohomology of $\mathcal D_\nu$.
These splittings hold $T$-equivariantly by the Hom argument
following \eqref{dec}.

We explain the relation with the summands used in
\eqref{eq:detopen}. Perverse exactness of normalized vanishing
cycles gives
\[
 \pH^j\mathcal D_\nu
    \simeq\Phi_F(\pH^j\cK_\nu)
    \simeq\bigoplus_a \mathcal P_a\otimes V_{\nu,a,j}.
\]
Consequently each relevant $\mathcal P_a$ is a sum of
\emph{unshifted} $\mathcal J_d$. Conversely each $\mathcal J_d$
occurs, as the resolutions below show. The local map and the
Lefschetz test commute with direct sums, so it suffices to test
exactly these $h+1$ intersection complexes.

\smallskip
\noindent\emph{Small resolutions.}
When $n\le m$ take $(r,s)=(d,0)$. The map $\rho$ records a
$d$-dimensional quotient of $E$ through which the matrix factors.
When $n>m$ take $(r,s)=(n,m-d)$, recording a $d$-plane in $W$
containing the image. Transposition in the second case replaces
the source and target by $W^*$ and $E^*$. In either description
the source has dimension $h$ and the target dimension $l$.
The fibre at rank $j<d$ has dimension $(d-j)(h-d)$, whereas
the codimension of the stratum is $(d-j)(h+l-d-j)$, strictly
greater than twice this dimension. The map is an isomorphism
over rank $d$, hence is small and realizes $\mathcal J_d$.
For $d=0$ the map is the identity of a point.

\smallskip
\noindent\emph{Exterior powers over the deformation ring.}
For $d>0$ let $G$ be the Grassmannian of $d$-dimensional
quotients of the smaller source, $U$ its universal quotient and
$W'$ the larger target. The resolution is the total space of
$U^*\otimes W'$ over $G$. By the Thom isomorphism and duality
the local pairing at the vertex is
\[
       (f,g)\longmapsto\int_G f g\,e_T(U^*\otimes W').
\]
Let $y_1,\ldots,y_d$ be the roots of $U$, and set $\epsilon=1$
for $n\le m$ and $\epsilon=-1$ for the transposed case. The roots
at a fixed point indexed by a $d$-subset $P$ are $\epsilon a_p t$
for $p\in P$. For $I=(0\le i_1<\cdots<i_d<h)$ use the polynomials
\[
 f_I=\frac{\det((\epsilon y_p)^{i_j})_{p,j=1}^d}
             {\det((\epsilon y_p)^{j-1})_{p,j=1}^d}.
\]
They form an integral $S$-basis after restriction to the line.
Indeed their evaluation matrix at the fixed points is a row
rescaling of the $d$th compound matrix of a Vandermonde matrix,
so they are independent over $\C(t)$. Their ordinary polynomial
degrees $\sum_j(i_j-j+1)$ are the dimensions of the Schubert
cells. The even cell decomposition gives a free module with
these generator degrees doubled, so the determinant of the
inclusion is a nonzero constant by homogeneity. In the costalk
the shift adds $dl-d(h-d)$, giving degrees
\[
                 \sum_{i\in I}(l-h+1+2i).
\]
In particular these are the exterior-power degrees. Take the
Thom images of $f_I$ as costalk basis and the dual basis for the
stalk. Equivariant integration on $G$ gives a perfect pairing
over $S$ by Poincar\'e duality modulo $t$ and graded Nakayama.
The following Gram matrix thus represents the local map, with
opposite degrees for corresponding source and target generators.

Set $b=l-h+1$ and $H_{ij}=\mu_{i+j}t^{b+i+j}$ for
$0\le i,j<h$. In the displayed bases the pairing is
$\bigwedge^d H$ up to a common sign. To see this, apply
equivariant localization before substituting the slopes. At $P$
the Euler class of the fibre divided by that of the tangent space
is, up to a sign depending only on the dimensions and $\epsilon$,
\[
 t^{dl-d(h-d)}
 \frac{\prod_{p\in P}P_c(a_p)}
      {\prod_{p\in P,\,q\notin P}(a_p-a_q)} .
\]
The two Vandermonde denominators of $f_I f_J$ supply the missing
internal differences up to a sign. With
$w_p=P_c(a_p)/\prod_{q\ne p}(a_p-a_q)$ the sum is therefore,
up to that common sign,
\[
 t^{db+\sum_{i\in I}i+\sum_{j\in J}j}
 \sum_{|P|=d}\det(a_p^i)_{p\in P,i\in I}
              \det(a_p^j)_{p\in P,j\in J}\prod_{p\in P}w_p
       =\det H_{I,J}
\]
by Cauchy--Binet. This equality holds over $S$, since both
sides are polynomial in $t$. If $\Delta_1,\ldots,\Delta_h$
are nonzero, the test \eqref{eq:detopen} for $\mathcal J_1$
holds. Theorem~\ref{smith} and exterior powers of its homogeneous
bases give the symmetric blocks for every $\mathcal J_d$.
Conversely the test for $\mathcal J_1$ requires precisely these
leading minors. This proves the equivalence of (1) and (3)
by Theorem~\ref{puritycriterion}, and Theorem~\ref{fullimage}
gives (3) $\Rightarrow$ (2).

\smallskip
\noindent\emph{A repeated exponent.}
Suppose $\Delta_{e+1}$ is the first vanishing determinant.
Since $\Delta_h$ is a squared Vandermonde times $\prod_p w_p$,
we have $e+1<h$. Define $L(X^j)=\mu_j$ by linearity.
There is a unique monic polynomial $p$ of degree $e$ with
$L(pX^j)=0$ for $j<e$. Elimination gives
$L(pX^e)=\Delta_{e+1}/\Delta_e=0$. Let $f>e$ be the first
index with $L(pX^f)\ne0$. It exists with $f<h$ by invertibility.
For $e\le i\le f$ put $p_i=X^{i-e}p$. These polynomials are
orthogonal to degrees below $e$, and
\[
 L(p_i p_j)=
 \begin{cases}
  0&i+j<e+f,\\
  L(pX^f)&i+j=e+f.
 \end{cases}
\]
For $i>f$ subtract from $X^i$ its orthogonal projection onto
degrees below $e$. Each monic change of basis of degree $i$
lifts integrally by multiplying its coefficient in degree $j$
by $t^{i-j}$. This splits off the first $e$ rows and columns
of $H$. The remaining block is divisible by $t^{b+e+f}$.
After division its reduction has an invertible anti-diagonal
block on $e,\ldots,f$, with all other entries zero. Thus
$k=b+e+f>0$ is a Smith exponent of multiplicity at least two.

In the one-slot sector $x$ the resolution $C_{1,0}$ is an
isomorphism over rank one even for $n>m$. Hence it contributes
one unshifted $\mathcal J_1$ and possibly shifted point
summands, whose local maps are identities. It follows that
$\dim Q_{k,x}\ge2$. The one-slot lattice is the quotient by
$\prod_{i=1}^n(u-\alpha_i t)$, where $\alpha_i$ are the actual
$Y_0$ slopes. Indeed monic division and the nonzero residue
weights at the distinct input points identify the kernel of
all tests. Its special fibre is $\C[u]/(u^n)$. Multiplication
by $u$ is a Cartan operator by Lemma~\ref{diagoperators}.
The spaces $(W_j)_x$ are therefore ideals, so $u$ acts
nontrivially on their subquotient $Q_{k,x}$.

Every raising generator $e_{1,j}$, $j\in\Z$, kills this sector in $Q_k$ since the vacuum
occurs only in $Q_0$. In a simple quotient a nonzero image of
the sector lies in the top finite weight line. Indeed it is
Cartan stable, so contains a common eigenvector, which generates
the simple quotient as a highest vector. The nilpotent Cartan
operator $u$ must act by zero on that line. Hence
$0\ne u Q_{k,x}\subseteq\rad Q_k$, proving (2) $\Rightarrow$ (3).
\end{proof}

\begin{corollary}\label{realseparated}
For the products in Theorem~\ref{twostring}, suppose that all
slopes are real and pairwise distinct and that the intervals
spanned by the two lists are disjoint. Then $\lambda\in\Omega_\psi$.
In particular every strictly increasing real tuple works for this
family.
\end{corollary}
\begin{proof}
By Lemma~\ref{lem:affineslopes} we may arrange that $a_p>0>c_j$
for all $p,j$. Put $b=l-h+1$ and define $H_u$ by
\[
 \sum_{u\ge0} H_u z^u=\frac{\prod_{j=1}^{l}(1-c_jz)}
                            {\prod_{p=1}^{h}(1-a_pz)},\qquad
 H_u=0\quad(u<0).
\]
The polynomial part in the partial fraction expansion has degree
$l-h$. The coefficient of $(1-a_pz)^{-1}$ is
$a_p^{-b}P_c(a_p)/\prod_{q\ne p}(a_p-a_q)$. Thus
$\mu_s=H_{b+s}$ for $s\ge0$. Reversing the rows gives
\[
 (-1)^{d(d-1)/2}\Delta_d
   =\det(H_{M+j-i})_{1\le i,j\le d},\qquad M=l-h+d .
\]

Let $N$ be the upper shift matrix of size $M+d$. The determinant
is the minor on rows $1,\dots,d$ and columns $M+1,\dots,M+d$ of
\[
 (H_{j-i})_{1\le i,j\le M+d}
       =\prod_{p=1}^h(1-a_pN)^{-1}\prod_{j=1}^l(1-c_jN).
\]
Every minor of a bidiagonal factor is nonnegative. Positive
diagonal rescaling turns each inverse factor into
$(\mathbf1_{i\le j})$, whose minors are zero or one by successive
row differences. Cauchy--Binet therefore expresses our minor as a
sum of nonnegative terms. In the first $d$ inverse factors move
the indices $d,d-1,\ldots,1$ successively to $d+M,d-1+M,\ldots,1+M$,
one index at each step. Keep all indices fixed in the remaining
factors. Each selected minor is upper triangular with positive
diagonal. This gives a strictly positive term since $d\le h$.
All the required determinants are nonzero.
\end{proof}

\begin{example}\label{threethree}
For $n=m=3$ let $A_j$ and $C_j$ denote elementary symmetric
functions of the two lists of slopes. Expanding the generating
function in Corollary~\ref{realseparated} gives
\[
 \mu_0=A_1-C_1,\qquad
 \mu_1=A_1\mu_0-A_2+C_2,\qquad
 \mu_2=A_1\mu_1-A_2\mu_0+A_3-C_3 .
\]
Since $\Delta_3=-\prod_p P_c(a_p)\ne0$, the two tests are
$\mu_0\ne0$ and $\mu_0\mu_2-\mu_1^2\ne0$. In the one-slot
sector the complete list of Smith exponents is
\[
\begin{array}{c|cc}
 & \Delta_2\ne0 & \Delta_2=0\\ \hline
 \Delta_1\ne0 & (1,3,5)&(1,4,4)\\
 \Delta_1=0 & (2,2,5)&(3,3,3).
\end{array}
\]
Indeed the full determinant has order nine. If just the first
test fails, the first nonzero moment is $\mu_1$, giving two
exponents equal to two. If just the second fails, splitting off
the first row and column leaves two exponents equal to four by
the argument in Theorem~\ref{twostring}. If both fail, then
$\mu_0=\mu_1=0$ and $\mu_2\ne0$, so division by $t^3$ gives an
invertible matrix modulo $t$. For instance the distinct lists
$(0,4,7)$ and $(1,2,9)$ give $(\mu_0,\mu_1,\mu_2)=(-1,-10,-100)$.
Here only the second test fails, and $Q_4$ has nonzero radical.
\end{example}

\begin{samepage}
\subsection{Irreducible exceptional hypersurfaces of every degree}

The two-input case has just one nontrivial leading minor. We
compute its zero locus and the precise change in the transition
coefficient.

\begin{theorem}\label{ranktwo}
Let $m\ge2$ and $\psi=Y_0^2Y_2^m$. Assign slopes $a,b$ to the
two factors $Y_0$ and slopes $c_1,\ldots,c_m$ to the factors $Y_2$, all distinct.
Put
\[
       P_c(X)=\prod_{j=1}^m(X-c_j),\qquad
       D_m=\frac{P_c(a)-P_c(b)}{a-b}.
\]
On the distinct-slope locus the failure of purity, equivalently
the failure of semisimplicity of some layer, is exactly the
intersection with the irreducible hypersurface $D_m=0$ of
degree $m-1$. In the one-slot sector $x=\{(1,q)\}$ the two Smith exponents are
\[
 \begin{cases}
 (m-1,m+1),&D_m\ne0,\\
 (m,m),&D_m=0 .
 \end{cases}
\]
The hypersurface is smooth at every point with distinct slopes.
At such a point $Q_m$ is nonsemisimple and contains a highest
vector of normalized order $m+1$. For $\eta=Y_0Y_2^{m-1}$ the
transition coefficient is
\begin{equation}\label{badpolynomial}
 P_{\vphi,\eta}(v,r)=
 \begin{cases}
 (rv^{-1})^{m-1}+(rv^{-1})^{m+1},&D_m\ne0,\\
 r^m\bigl(v^{-(m-1)}+v^{-(m+1)}\bigr),&D_m=0 .
 \end{cases}
\end{equation}
\end{theorem}
\end{samepage}
\begin{proof}
\emph{The defining equation.}
In \eqref{eq:rankmoments}, $\Delta_1=D_m$ and
$\Delta_2=-P_c(a)P_c(b)\ne0$. Thus Theorem~\ref{twostring}
identifies the full exceptional set. To see irreducibility, let
$P(X)=\prod_{j<m}(X-c_j)$ and set
\[
 A=\frac{aP(a)-bP(b)}{a-b},\qquad
 D_{m-1}=\frac{P(a)-P(b)}{a-b}.
\]
Then $D_m=A-c_mD_{m-1}$. The identities
\[
 A-aD_{m-1}=P(b),\qquad A-bD_{m-1}=P(a)
\]
show that $A,D_{m-1}$ are coprime in
$\C[a,b,c_1,\ldots,c_{m-1}]$, since the two products on the
right have no common linear factor. As a primitive polynomial
linear in $c_m$, $D_m$ is irreducible by Gauss's lemma.
It is homogeneous of degree $m-1$ with coefficient one at
$a^{m-1}$. For $m>2$ it cannot divide any slope difference.
For $m=2$ its equation is $a+b=c_1+c_2$, again distinct from
each collision equation. Removing all collisions therefore
leaves a nonempty dense open subset of the hypersurface.
More explicitly, take
\[
 a=0,\quad b=1,\quad c_j=j+1\ (1\le j<m),\quad c_m=-1/(m-1).
\]
The slopes are distinct and
$P_c(0)=P_c(1)=(-1)^{m-1}m!/(m-1)$. At any distinct tuple
with $D_m=0$, differentiating the divided difference gives
\[
 \frac{\partial D_m}{\partial c_j}
 =\frac{1}{a-b}\left(\frac{P_c(b)}{b-c_j}
                      -\frac{P_c(a)}{a-c_j}\right)
 =\frac{P_c(a)}{(a-c_j)(b-c_j)}\ne0 .
\]
This proves smoothness on the stated open set.

\smallskip
\noindent\emph{The pairing.}
At $x$ put $M(u)=(u-at)(u-bt)$ and $L(u)=\prod_j(u-c_jt)$.
The test is the coefficient of $u^{-1}$ in $G(u)g(u)L(u)/M(u)$.
Every multiple of $M$ pairs to zero. Over $\C(t)$ the two residue
weights at $at,bt$ are nonzero, so the quotient has rank two.
Monic division shows that its integral basis is $1,u$.
Define $h_s$ by
\[
 \sum_{s\ge0} h_s z^s
             =\frac{\prod_j(1-c_jz)}{(1-az)(1-bz)} .
\]
For $i,j\in\{0,1\}$ the coefficient at $u^{-1}$ equals
$h_{m-1+i+j}t^{m-1+i+j}$. Alternatively the two finite residues
give, for $d=0,1,2$,
\[
 h_{m-1+d}=\frac{a^dP_c(a)-b^dP_c(b)}{a-b}.
\]
Consequently
\begin{equation}\label{badgram}
 B_x=
 \begin{pmatrix}
  D_mt^{m-1}&h_mt^m\\
  h_mt^m&h_{m+1}t^{m+1}
 \end{pmatrix},
 \qquad \det B_x=-P_c(a)P_c(b)t^{2m}.
\end{equation}
The determinant coefficient is nonzero. The least entry valuation
is $m-1$ if $D_m\ne0$ and $m$ otherwise, since then
$h_m=P_c(a)=P_c(b)\ne0$. Subtracting the smaller exponent from
$2m$ gives the other exponent. In terms of the local map of
Theorem~\ref{intA}, this calculation reads
\[
 \dim_\C\coker\bigl(J_x^{\rm loc}\bmod t^m\bigr)
  =\begin{cases}2m-1,&D_m\ne0,\\2m,&D_m=0.\end{cases}
\]
Here $J_x^{\rm loc}$ denotes the map for the dimension vector of
$x$. Thus the two maps can already be distinguished modulo $t^m$
even though their determinants have the same valuation.

\smallskip
\noindent\emph{The radical and the order.}
On $D_m=0$ we have $Q_{m,x}=M_x=\C[u]/(u^2)$ and
$(W_{m+1})_x=0$. The argument at the end of
Theorem~\ref{twostring} can be seen directly on this basis.
Every raising generator kills this sector since the vacuum
is absent in positive layers. The Cartan algebra contains
multiplication by $u$, which sends $1$ to $u$ and $u$ to zero.
In any simple quotient the image of this sector is either zero
or a highest $\ell$-weight line, on which this nilpotent operator
acts by zero. Hence every simple quotient kills $u$, proving
$0\ne u\in\rad Q_m$. The Cartan modes act by multiplication, so
$\C u$ is a common eigenline and $u$ is a highest vector. The image of the order-two
ideal $(u,t)^2$ in the special fibre is zero. Hence $u$
has maximal order one modulo $W_{m+1}$. Since
$\tau(\psi)_x=1-m$, its normalized order is $m+1$.

\smallskip
\noindent\emph{The character coefficient.}
The monomial $\eta=\psi A_{1,q}^{-1}$ lies one simple root below
the vacuum. A simple character with highest monomial at most
$\psi$ can contribute to this monomial only if its highest
monomial is $\psi$ or $\eta$. The former character is absent
from all positive layers. We can therefore read the coefficient
of $S_\eta(v)$ directly from the positive layers at $x$.

If $D_m\ne0$, the integral basis $1,u-(h_m/D_m)t$ diagonalizes
\eqref{badgram}. The two diagonal entries are
\[
 D_mt^{m-1},\qquad
       -\frac{P_c(a)P_c(b)}{D_m}t^{m+1}.
\]
The basis reduces to $1,u$. In the special fibre the order-one
subspace is $\C u$ and the order-two subspace is zero. Thus
the two classes occur in $Q_{m-1}$ and $Q_{m+1}$ with normalized
orders $m-1$ and $m+1$, respectively. If $D_m=0$, both classes
occur in $Q_m$ and their normalized orders are unchanged.
This proves \eqref{badpolynomial} by triangularity, using
Theorem~\ref{puritycriterion} for the existence of the expansion.
The two expressions coincide at $r=1$. Only the second has two
different powers of $v$ in a single layer.
\end{proof}

\begin{example}\label{hyperplane}
For $m=2$, writing $c_1=c,c_2=d$, the equation is the hyperplane
$a+b=c+d$. At $(a,b,c,d)=(1,4,2,3)$ the matrix is
\[
             B_x=t^2\begin{pmatrix}0&2\\2&10t\end{pmatrix}.
\]
The generic exponents $1,3$ have coalesced at $2$. Accordingly,
$rv^{-1}+r^3v^{-3}$ becomes $r^2(v^{-1}+v^{-3})$.
The latter polynomial is symmetric in the sense of
\cite[(25)]{N} and fails the purity condition.
\end{example}

\begin{example}
For $m=3$ the equation is
\[
 a^2+ab+b^2-(a+b)(c_1+c_2+c_3)
                   +c_1c_2+c_1c_3+c_2c_3=0 .
\]
This irreducible quadric contains the distinct tuple
$(1,0,2,3,-1/2)$.
\end{example}

\begin{corollary}\label{nonlinear}
Even in type $A_1$, the degrees of the closures of irreducible
components of the exceptional loci for Jantzen purity are
unbounded. The same holds for the failure of semisimplicity.
\end{corollary}
\begin{proof}
For any $d\ge1$ take $m=d+1$ in Theorem~\ref{ranktwo}.
The closure of either exceptional locus for this product is
the irreducible hypersurface $D_{d+1}=0$ of degree $d$.
\end{proof}

\section*{Declarations}

\noindent\textit{Competing interests.}
The authors declare that they have no competing interests.

\smallskip
\noindent\textit{Data availability.}
No datasets were generated or analysed in this study.

\smallskip
\noindent\textit{Use of AI.}
The authors used ChatGPT (OpenAI) to discuss mathematical arguments,
to help draft and edit the text, including the presentation of proofs,
and to assist with \LaTeX{} formatting. The authors take responsibility
for the mathematical content and the final text.

\end{document}